%% file: buchi.tex
\documentclass[11pt,a4paper]{article}
\usepackage[T1]{fontenc}
\usepackage{lmodern}
\let\mathscr\mathcal
\usepackage{amsmath,amssymb,amsthm,graphicx}
\usepackage[margin=27mm,headheight=15pt]{geometry}
\usepackage{mathtools,booktabs,array,xcolor}
\definecolor{ink}{RGB}{21,56,84}
\usepackage[colorlinks=true,linkcolor=ink,citecolor=ink,urlcolor=ink,pdftitle={An Explicit Height Bound for Integer Buchi Quintuples},pdfauthor={Zhaorui Wu}]{hyperref}
\newtheorem{theorem}{Theorem}
\newtheorem{corollary}{Corollary}
\newtheorem{lemma}{Lemma}[section]
\newtheorem{proposition}[lemma]{Proposition}

\newcommand{\Q}{\mathbb Q}
\newcommand{\Z}{\mathbb Z}
\newcommand{\PP}{\mathbb P}
\newcommand{\cL}{\mathcal L}
\newcommand{\cD}{\mathcal D}
\newcommand{\cA}{\mathcal A}
\newcommand{\wt}{\operatorname{wt}}
\newcommand{\ord}{\operatorname{ord}}
\newcommand{\F}{\mathbb F}
\newcommand{\Gal}{\operatorname{Gal}}
\newcommand{\disc}{\operatorname{disc}}
\newcommand{\diag}{\operatorname{diag}}
\newcommand{\ai}{The mathematical proof presented in this paper was developed by OpenAI's GPT Astra models through a coordinated multi-agent research process, including the discovery of the proof strategy, mathematical derivations, intermediate lemmas, and explicit constant calculations. Additional AI agents independently reviewed the arguments. AI agents also formalized and verified the main integer results in Lean. The human author defined the research objectives, provided strategic direction, determined which research avenues to prioritize, and coordinated the overall research process.}
\allowdisplaybreaks
\begin{document}
\begin{center}
{\small\scshape Number theory \quad / \quad Version 2}\par
\vspace{12mm}
{\LARGE\bfseries An Explicit Height Bound for\\[4pt] Integer B\"uchi Quintuples\par}
\vspace{6mm}
{\large Zhaorui Wu\par}
\end{center}
\thispagestyle{plain}
\begin{abstract}
Let $Y_0,\ldots,Y_4$ be integers whose squares have constant second
difference two. We prove that unless $Y_i^2=(v+i)^2$ for some integer
$v$ and all $i$, we have $\max_i |Y_i|<U$, where $U=2^{2^{2^{216}}}$.
Together with Hensley's four-term family, this gives $M_f(\mathbb{Z})=5$:
five is the least length for which there are only finitely many
nontrivial integer sequences. The bound does not rule out exceptions
at length five, but it implies triviality for all lengths $n\ge 2U+1$.
Over $\mathbb{Q}[t]$ and $\mathbb{Z}[t]$, five is the least length forcing
triviality for sequences with at least one nonconstant entry.
The integer proof uses finite jets to construct small plane models and
weighted interpolation to bound the number of distinct values of a
projection of a common zero set. We formalize the integer height bound,
effective finiteness and the sufficient length bound in Lean 4.35.0.
A separate appendix examines two arguments in Xiao's version~3.
\end{abstract}
\section{Introduction}
How many consecutive square values force a monic quadratic to be a square?
Four do not suffice. The squares of $6,23,32,39$ have first differences
$493,495,497$, yet they are not the squares of consecutive integers.
The five-squares conjecture says that one further square value always
forces the polynomial to be a square. Our aim is to bound the size of
any exception at precisely this length.

\paragraph{The logical question.}
B\"uchi's original problem asks for \emph{some} finite length at which
this rigidity holds over the integers. Its motivation comes from
Hilbert's tenth problem: how far can one restrict the form of a system
of Diophantine equations without recovering decidability?
The reduction described by Lipshitz \cite{lip,ppv} explains why even
systems of diagonal quadratic equations suffice if such a length exists.
Indeed, for a fixed sufficient length $m$, introduce square variables
$z_i^2$ and impose
\[
 z_i^2=y+2ix+i^2\qquad(0\le i<m).
\]
Rigidity forces $y=x^2$ by comparison of coefficients, and conversely
$z_i=x+i$ works when $y=x^2$. Thus one can express squaring with
addition and a predicate for squares. The identity
$2xy=(x+y)^2-x^2-y^2$ then expresses multiplication. To pass to
diagonal equations, represent each integer variable as a difference
of two sums of four squares and each square by a single square.
The reduction needs a fixed length, not a small one.
\vfill
{\footnotesize\noindent\rule{.24\linewidth}{.4pt}\par\smallskip\noindent\textbf{AI contribution disclosure.} \ai\par}
\clearpage

\paragraph{Length and height.}
An integer B\"uchi sequence is a list of integer roots $Y_i$ whose
squares have constant second difference two. Summing twice gives
\[
 Y_i^2=f(i),\qquad f(X)=X^2+SX+T,\quad
 T=Y_0^2,\quad S=Y_1^2-Y_0^2-1.
\]
The sequence is trivial if $f(X)=(X+v)^2$ for some $v\in\Z$.
The original problem allows more tests; the five-squares conjecture
allows no exceptions at length five. Even a sharp result at six would
miss quintuples for which $f(5)$ is not a square. We keep the five tests
fixed and bound the height $\max_i|Y_i|$ instead.

\paragraph{Earlier work over number fields.}
Vojta \cite{vojta} deduced a conditional answer to the length question
from Bombieri--Lang non-density. Under the same conjecture, Pasten
\cite[Theorem~3.7]{pasten} proved finiteness of the exceptions at any
eight distinct inputs. Ryan \cite{ryan} obtained computable sufficient
lengths in bounded degree under an effective Vojta inequality.
Xiao \cite{xiao} addresses the stronger assertion of no integer
exceptions at five. Appendix~\ref{xia} examines two steps in version~3,
distinguishing the cofactor argument from the issue noted by Ryan.
We use neither Xiao's argument nor the alternative reported in \cite{xiaomo}.

\paragraph{Polynomial families.}
If a monic quadratic in $\Q(t)[X]$ takes square values at eight distinct
rational inputs, it has constant coefficients or is itself a square
\cite[Theorem~3.9]{pasten}. For seven consecutive inputs,
Ryan \cite[Theorem~A]{ryan} rules out all curves of geometric genus at
most one on the corresponding surface except the sign lines.
Five consecutive inputs suffice in Theorem~\ref{thm:poly} because the
square roots lie in $\Q[t]$ and can have poles only at infinity.
Hensley's family \eqref{hensley} rules out four even over $\Z[t]$.
The five-input result does not address general rational functions.

\paragraph{Arithmetic inputs.}
We use the plane-curve bound, the rational $abc$ inequality and a
prime-vanishing theorem from the work of Alp\"oge, Anonymous and Claude
\cite{aac11}. Section~\ref{inputs} records the source and applications
of these results. All three are linked to proofs in the formalization.

\subsection{Main result}
Write $T_0(t)=t$ and $T_{j+1}(t)=2^{T_j(t)}$. A window is consecutive if its squares are $(v+i)^2$ for a single $v\in\Z$, $0\le i\le4$. This definition allows any signs on the roots.
\begin{theorem}\label{thm}
Suppose $Y_0,\ldots,Y_4\in\Z$ satisfy
\[
Y_{i+2}^2-2Y_{i+1}^2+Y_i^2=2\qquad(0\le i\le2).
\]
If the window is not consecutive, then
\[
\boxed{\displaystyle H=\max_{0\le i\le4}|Y_i|<T_3(216)=2^{2^{2^{216}}}.}
\]
\end{theorem}
No distinctness, positivity, monotonicity or extension hypothesis is imposed. The theorem concerns integer roots, not rational ones.

\subsection{Two sharp thresholds}
Following Vidaux \cite[pp.~210--211]{vid}, distinguish the least length
$M_f$ with finitely many nontrivial sequences from the least length $M$
with none. We consider lengths at least three. For a polynomial ring,
write $M_{\rm nc}$ for the latter threshold restricted to sequences with
at least one nonconstant entry. This restriction avoids importing
the entire constant-field problem into the polynomial question.

\paragraph{Why four terms do not suffice.}
Consider Hensley's polynomial family as recorded by Vidaux
\cite[p.~211]{vid}:
\begin{equation}\label{hensley}
\begin{pmatrix}z_0\\ z_1\\ z_2\\ z_3\end{pmatrix}
=\begin{pmatrix}
2t^3+12t^2+19t+6\\
2t^3+14t^2+31t+23\\
2t^3+16t^2+41t+32\\
2t^3+18t^2+49t+39
\end{pmatrix}.
\end{equation}
Expansion gives $z_2^2-2z_1^2+z_0^2=z_3^2-2z_2^2+z_1^2=2$.
For each integer $t\ge0$ the roots are positive, with successive gaps
larger than one. Even the first two absolute values therefore cannot
come from consecutive integers. As $z_0$ increases strictly with $t$,
this gives infinitely many different exceptions of length four and,
by truncation, of length three.

\begin{corollary}[Effective finiteness and the exact threshold]\label{cor:mf}
The set of nontrivial integer B\"uchi quintuples is effectively finite.
In particular, $M_f(\Z)=5$.
\end{corollary}
\begin{proof}
Put $U=T_3(216)$. Enumerate the integers $Y_0,Y_1$ with
$|Y_0|,|Y_1|<U$. They determine $f$ uniquely. Discard $f$ if
$S^2=4T$ (then $S$ is even and $f$ is a square). Test whether
$f(2),f(3),f(4)$ are nonnegative perfect squares smaller than $U^2$,
and list all choices of their integer roots when they are. Every
output is nontrivial, and Theorem~\ref{thm} ensures that none is missed.
The family \eqref{hensley} proves minimality.
\end{proof}

\begin{corollary}[An effective B\"uchi length bound]
Every integer B\"uchi sequence of length at least
$M=2T_3(216)+1$ is trivial.
\end{corollary}
\begin{proof}
Again write $U=T_3(216)$. If any five consecutive terms are trivial,
then $f$ agrees with a translated square at five arguments and hence
is that square identically. Otherwise every term belongs to a
nontrivial five-term window, so $|Y_i|<U$ throughout. But
\[
 Y_0^2+Y_{2U}^2=2Y_U^2+2U^2\ge 2U^2,
\]
contradicting the strict bounds at the two endpoints.
\end{proof}
The second corollary connects the height bound to the logical
question; it is not an attempt to optimize the length. The first
gives a terminating search, not a feasible one. In particular,
neither corollary asserts that the exceptional set at length five
is empty.

\begin{theorem}[Polynomial sequences]\label{thm:poly}
Let $A=\Q[t]$ or $\Z[t]$. Suppose $z_0,\ldots,z_4\in A$ satisfy
$z_{i+2}^2-2z_{i+1}^2+z_i^2=2$ for $0\le i\le2$, and not all $z_i$
are constant. Then there is $P\in A$ such that
$z_i^2=(P+i)^2$ for $0\le i\le4$. In particular,
\[
 M_{\rm nc}(\Q[t])=M_{\rm nc}(\Z[t])=5.
\]
\end{theorem}
\begin{proof}
Work over $\Q$. The polynomials define a nonconstant map from the
affine line to the affine five-square surface. The projective closure
of its image is a geometrically integral curve. The map to its smooth
projective model extends to a surjection from $\PP^1$; a point above
the boundary can have preimages only at infinity. Thus there is just
one boundary image and it is rational. By the four-coordinate
argument of Proposition~\ref{prop:fourboundary} the curve is a sign
line. Its translating parameter pulls back to $z_0$ or $-z_0$, hence
belongs to $A$ in either case. Conversely, a translated square over
$\Q[t]$ in \eqref{hensley} would remain one at $t=0$, where its
first root would force the translation to be $6$ or $-6$. This is
incompatible with the second square $23^2$. The same example works
over $\Z[t]$.
\end{proof}
This proof does not use Theorem~\ref{thm}. For longer lists, the first
two squares determine the entire quadratic, so a nonconstant list
cannot have a constant initial window.

\clearpage
\tableofcontents

\subsection*{Proof strategy for Theorem~\ref{thm}}
The equations determine $Y_i^2=T+iS+i^2$, where $T=Y_0^2$ and $S=Y_1^2-Y_0^2-1$. Convexity places a maximum at an endpoint. Reverse the window if necessary and take absolute values so that $Y_4=H$. Put $h=\log H$ with natural logarithms. Throughout the proof assume a nonconsecutive window with $H\ge T_3(216)$.

\paragraph{If there is a short relation.}
A polynomial of controlled degree and height through $(T,S)$ cuts out
a curve. A Runge estimate and a four-coordinate boundary test restrict
its geometry. In genus zero we construct a small rational parameter.
In genus one we adjoin two radicals and descend a small plane equation
for a curve of higher genus. Both constructions need bounds on only
finitely many local coefficients. We obtain them by differentiation
and a resultant, even at a zero of the derivative in the fibre.
This proves Proposition~\ref{shortprop}.

\paragraph{If there is no short relation.}
A cyclic shift produces an invertible moment matrix before a single
prime is fixed. A discrete count of five orders of contact and a
change of coordinates give ordinary relations at the first level of
prime vanishing. A common factor must lift at its generic point.
The key is to bound its degree in one coordinate, not its total degree.
For this, Theorem~\ref{thm:weighted-jets} separates fibres by simultaneous
interpolation, without requiring an isolated zero in each fibre.
The next level uses a moment row to remove the factor. The last forces
a nonzero value to vanish.

\clearpage
\subsection*{Results that can be used separately}

\paragraph{Two routes to the threshold five.}
Corollary~\ref{cor:mf} combines the integer height bound with the
known four-term family. Theorem~\ref{thm:poly} imposes no degree bound.
The boundary test in Section~\ref{boundary} uses an auxiliary estimate
$H(P)<105$, but not the external results of Section~\ref{inputs}.
The polynomial conclusion
also follows from the single-boundary-point obstruction in
\href{https://arxiv.org/pdf/2612.33538v1\#page=8}{version~1, Section~2.4};
here we give a different proof of that obstruction.

\paragraph{Weighted projection.}
Suppose the projection of a common zero set onto one coordinate
takes only finitely many values. A fibre can still have positive
dimension. Choose one point from each fibre. Under the coordinate
and weight hypotheses of Theorem~\ref{thm:weighted-jets}, equations
of weighted degree at most $D_0$ and weighted order at least $s_0$
at the selected points give
\[
 \#\{\text{projection values}\}\ \le\
 \left(\frac{D_0}{s_0}\right)^n\prod_{i=0}^{n-1}\frac{c_i}{b_i}.
\]
Here $b$ measures global degree and $c$ local order. Over an
algebraically closed field the finiteness assumption supplies an
eliminant. Over any field one may instead assume such an eliminant
in the ideal and count selected rational points with distinct values.
If the eliminant has degree $d\ge1$ and the projection has $b$-degree $t$,
the additive degree cost is at most $(d-1)t$ for every jet order.

\paragraph{From local data to a small model.}
Lemma~\ref{lem:finitejets} bounds coefficients even when the
specialized polynomial has a multiple root. Lemma~\ref{lem:rrmatrix}
turns those estimates into bounds for bases of spaces of functions
with prescribed poles. In genus one the two radicals in
Proposition~\ref{prop:tworadicals} raise the genus while retaining
a rational point. Lemma~\ref{lem:boundedcover} bounds the geometric
degree by $4\cdot8$, independently of the number of conjugates of
the chosen pole.

\paragraph{Independent appendix.}
Appendix~\ref{xia} examines the matrix arguments in Xiao's public
version~3. The proof of Theorem~\ref{thm} does not use these calculations.

\paragraph{Where to enter the formal proof.}
Paths below are relative to the
\href{https://github.com/Zhaorui-Wu/buchi-five-squares/tree/58fff7483d929c93237007d250a62405af099713/lean}{Lean source directory}
at revision \texttt{58fff74}.
For build instructions and the axiom audit, see page~\pageref{repro}.
\begin{center}
\small
\renewcommand{\arraystretch}{1.09}
\begin{tabular}{@{}ll@{}}
\toprule
Argument & Selected source file\\\midrule
Separation of boundary orbits & \texttt{s2/RungeMain.lean}\\
Four-coordinate test & \texttt{s2/FourBoundary.lean}\\
Rational parameter & \texttt{s3/ParamIntegerKernel.lean}\\
Finite jets and descent & \texttt{s4/JetResFinal.lean}, \texttt{s4/WindowRatios.lean}\\
Shift and coefficient budget & \texttt{s5/ShiftKernelBound.lean}\\
Lattice tail and first null space & \texttt{s6/LatticeTail.lean}, \texttt{s7/ContactToNull.lean}\\
Elimination and thickening & \texttt{s8/Eliminate06.lean}, \texttt{s9/Thicken.lean}\\
Weighted interpolation & \texttt{s10/Interpolation.lean}\\
Last numerical comparison & \texttt{s11/NumericalBound.lean}\\
\bottomrule
\end{tabular}
\end{center}

\clearpage
\subsection{Arithmetic dependencies and verification boundary}\label{inputs}
We use Project~11 from
\href{https://github.com/AndrewVSutherland/alpoge-anon-claude}{\texttt{AndrewVSutherland/alpoge-anon-claude}}:
\begin{center}\small\texttt{91ea0fd91b5fa65ae27c3b5a743ea0b3a856fb14}.\end{center}
\newcommand{\aacbase}{https://github.com/AndrewVSutherland/alpoge-anon-claude/blob/91ea0fd91b5fa65ae27c3b5a743ea0b3a856fb14/projects}
\newcommand{\elevenfile}[2]{\href{\aacbase/11-abc-roth-subspace-class-groups/src/Statements/#1.lean}{\texttt{#2}}}
\newcommand{\pfile}[2]{\href{\aacbase/11-abc-roth-subspace-class-groups/src/P/AbcPolynomialMethod/#1.lean}{\texttt{#2}}}
\newcommand{\elimfile}[2]{\pfile{DerivativeIdealElimination/#1}{#2}}
\begin{center}
\small
\renewcommand{\arraystretch}{1.22}
\begin{tabular}{@{}p{.425\linewidth}@{\hspace{.03\linewidth}}p{.545\linewidth}@{}}
\hline
\textbf{Input and source declaration} & \textbf{Use and parameter choices in this paper}\\
\hline
Plane curves\par
\elevenfile{MordellPlaneCurves}{MordellPlaneCurves.Statement}
& Sections 2--4, \eqref{mordell}, over $\Q$. Use $(b,\eta)=(B,\cL-1)$ in Section 2, $(B,B^{49}\ell)$ in Section 3 and $(32B,B^{93}\cL)$ for the descended model in Section 4.\\
Rational $abc$\par
\elevenfile{AbcInequalityRationals}{AbcInequalityRationals.}\par\texttt{Statement}
& Section 3. Divide the cubic identity by the common gcd. Use $n=10$, $\varepsilon=1/11$, exponent $12/11$ and $K=T_3(210)$.\\
Prime vanishing\par
\pfile{AbcOverRationals/RationalAbcTheorem}{cardConditionArithmetic\_2}
& Sections 5 and 11. Take $s=3$, $n=22$, $a'=71+4D$, $k=R^{100}/c$, $J=16M_1h$; use $J_0=Q=F(a',s,n,k)$.\\
Slot removal\par
\elimfile{FactorialConditionMonicCondition}{PrimeIsAlgClosedCondition\_5}
& Section 8, used in Section 9. Remove 42 slots with $(\gamma,\delta,e)=(4A,A/2^{40},2^{43})$. The complement size before the last removal is 41.\\
Supported power\par
\elimfile{FactorialConditionMonicCondition}{PrimeInfiniteCondition\_4}
& Section 8. Now $d=42$ and $(\gamma,\delta,e)=(4A,A/2^{15},2^{18})$. This step uses a new value of $\delta$.\\
Contraction\par
\elimfile{ArithmeticCondition}{PrimeIsAlgClosedCondition\_6}
& Section 8. There are $3n=66$ scalar variables before dehomogenization, giving the factor $3n+2=68$.\\
\hline
\end{tabular}
\end{center}
\paragraph{Project 11.}
The directory \texttt{projects/11-abc-roth-subspace-class-groups/} contains
the targets under \texttt{src/Statements/}. The corresponding
\texttt{Proved.lean} files supply the proofs:
\begin{quote}\small
\elevenfile{MordellPlaneCurvesProved}{MordellPlaneCurvesProof.theoremProved}\\
\elevenfile{AbcInequalityRationalsProved}{AbcInequalityRationalsProof.theoremProved}
\end{quote}
The
\href{https://math.mit.edu/~drew/alpoge-anon-claude/projects/11-abc-roth-subspace-class-groups/}{readable-edition report}
identifies tree \texttt{c59dd96eff422c720546b70d35812fba382bbbe2}.
See also the \href{https://math.mit.edu/~drew/alpoge-anon-claude/release/project-11/index.html}{release report}
for the independent statement comparisons and kernel replays.

\paragraph{Intermediate results.}
The prime criterion is in \texttt{Arithmetic.AbcPolynomialMethod}.
The cap $71+4D$ accommodates $51+4D$ labels and $27+2D$ equations.
The last three rows name proposition types, not additional hypotheses.
The files \texttt{s8/Proofs06.lean} and
\texttt{s8/Contraction06.lean} provide \texttt{removeSlot},
\texttt{supportedPower} and \texttt{contraction}, using the
Project~11 imports despite the historical file suffix.
For the vertical step in Section~9 the dimension is $21$ and the
parameters are $(100R,1,100R+1)$ after division of the weights by $p$.

\paragraph{Scope of the checks.}
The upstream reports concern the arithmetic input. The present proof
uses a source port of Project~11 to Lean 4.35.0, compiled together
with the reduction from the five squares. No separate Project~06
checkout is needed. The final audited statements and the limits of
the check are described on page~\pageref{repro}.

\input{s2}
\input{s3}
\input{s4}

\input{s4b}
\input{s5}

\input{s6}
\input{s7}
\input{s8}
\input{s9}
\input{s10}
\input{s11}
\input{xiao}
\input{verification}

\end{document}

%% file: s2.tex
\clearpage
\section{The short-relation alternative}\label{short}
Set
\[
\begin{aligned}
 M&=1500817361548655254536905144482021033383991463864258455627,\\
 B_s&=2^{194},\quad B=256 M,\quad
 K_0=252\lceil\log_2 B\rceil+2\cdot10^9\lceil\log_2(24000B)\rceil,\\
 C_0&=12+4\cdot194+K_0=426000050684,\quad c=2^{-C_0}.
\end{aligned}
\]
\begin{proposition}\label{shortprop}
For a nontrivial integer quintuple with $H\ge T_3(216)$, there is no nonzero $P\in\Z[T,S]$ of total degree at most $8M$ vanishing at our point with log maximum coefficient at most $B_s^4(1+4ch)$.
\end{proposition}
The argument occupies the present section and the next two. The small coefficient of $h$ matters: none of the curve estimates will be used merely as a finiteness theorem. We use the four strict lower bounds on $\log_2 h$ given by
\[
\begin{gathered}
 K_0+\max(3\lceil\log_2(16M)\rceil,4\cdot194+3)+14,\\
 4\cdot10^{16}\lceil\log_2(24000 B)\rceil+10,\\
 (4\cdot10^{16}+10)\lceil\log_2(15B)\rceil,\\
 2^{210}+\lceil\log_2(24 B)\rceil+10 .
\end{gathered}
\]
Indeed $\log_2 h\ge 2^{216}+\log_2(\log 2)>2^{216}-1$. Also $32B_s^4c\,2^{K_0}=1/128$. For later use put $R=2^{2048}$ and $k=R^{100}/c$, so $ch>R^{200}$.

In particular $T\ne4$ follows from Proposition~\ref{shortprop} by
taking $P=T-4$.
\subsection{Projection with controlled height}
Assume such a relation exists. Through the projection and eliminant estimates, let $R'=8M$, $B'=B_s^4(1+4ch)$ and $m=2R'$. Write $D'=16m=B$. We distinguish the degree ceiling $B$ from the degree of an actual plane component.
Replace the roots by their absolute values. Write $X=Y_0$ and $Y=Y_1$. For a relation $P$ in Proposition~\ref{shortprop}, form
\[
 A(X,Y)=P(X^2,Y^2-X^2-1).
\]
The substitution is injective. First make an invertible affine change of the two variables, then substitute their squares. With $m=2R'$ one has
\[
 \deg A\le m,\qquad
 \log\|A\|_1\le B'+2\log(R'+1)+R'\log 3\le B'+3m,
\]
where $\|\cdot\|_1$ is the sum of absolute coefficients.

Use the degree-eight surface defined by the window equations in projective coordinates $[w:Y_0:\cdots:Y_4]$, given by the three second differences of the squares equal to $2w^2$. On $w=1$ the map to $(X,Y)$ is finite and dominant, with the other three roots satisfying
\[
 Y_i^2=f_i=(1-i)X^2+iY^2+i(i-1),\qquad i=2,3,4.
\]
The equations are monic in the three other roots, so the preimage of $A=0$ has curve components, and $A$ does not vanish identically on the surface. Choose a reduced irreducible curve over $\mathbb Q$ through our point in this section and denote its projective closure by $C$. Its degree $d$ is at most $8m$ by B\'ezout. It cannot be a signed consecutive line since its given point is nonconsecutive.

Call the geometric points on the normalization above $w=0$ the
boundary branches, and their images in the five root coordinates the
boundary images. The divisor of $w$ has degree $d$. At a boundary
image the five squares are in arithmetic progression, not all zero;
thus at most one root vanishes. Choose $x=X$ or $Y$ nonzero at one
such image; $x/w$ has a pole there and is therefore nonconstant. Write
$y$ for the other coordinate, interchanging the arguments in $A,f_i$
if necessary. We write affine functions without their denominator $w$.
Put
\[
 U=8(8m)^2+10,\qquad C_*=U^4,\qquad Z=\sum_{i=0}^4 t^i Y_i.
\]

We may choose $1\le t\le U$ integral so that $x,Z$ generate $\Q(C)$,
$Z$ is nonzero at every boundary image, and $x/Z$ separates all
distinct boundary images with $x\ne0$. In fact $[\Q(C):\Q(x)]\le d$
by hyperplane intersection. For every pair of distinct embeddings over
$\Q(x)$ the equality of the two values of $Z$ excludes at most four $t$,
as the five root functions generate the field. A boundary image
excludes at most four more, and a pair with $x\ne0$ excludes at most
four by normalizing both coordinate vectors at $x$. The total is at
most $4(2\binom d2+d)<U$. Consequently $[w:x:Z]$ defines a finite
birational projection onto its image. At the integral point
$|x|\le H\le Z$ by nonnegativity.

\subsection{Coefficient estimate}

Let $V(x,y,Z)$ be the product of the eight expressions
\[
 Z-X-tY-\sum_{i=2}^4 t^i\epsilon_i\sqrt{f_i}
\]
over the independent signs, reducing even powers by the equations. This is monic in $Z$ and has total degree at most eight. Each $f_i$ has coefficient sum at most 19, so charging each radical a factor 5 gives $\|V\|_1\le(1+17 C_*)^8$. The eliminant $J=\operatorname{Res}_y(A,V)$ is nonzero, since over $\mathbb Q(x)$ the roots of $A$ are algebraic and $V$ remains monic in the independent variable $Z$. The polynomial $A$ depends on $y$ because $x$ is nonconstant on $C$.

In the Sylvester matrix there are at most eight rows from $A$ and at most $m$ from $V$. In particular, putting $D'=16m$,
\[
 \deg J\le D',\qquad
 \|J\|_1\le W=(m+8)!\exp(8B'+24m)(1+17 C_*)^{8m}. \tag{P}
\]
The coefficient of $B'$ in $\log W$ is independent of $m$. The primitive irreducible equation $F(x,Z)$ of the projected curve divides $J$ over the integers by Gauss's lemma. The substitution $(x,Z)=(v,v^{D'+1})$ preserves its individual coefficients. The univariate degree is at most $(D'+1)^2$, the Mahler measure is at most $W$ by multiplicativity and the specialized complementary factor having measure at least one, and the binomial coefficient bound gives
\[
 \log\max|\operatorname{coeff} F|\le L=(D'+1)^2\log2+\log W.
\]
Here and below the maximum concerns all coefficients of $F$. For $m\ge2^{21}$,
\[
 U\le513m^2,\quad \log(1+17 C_*)\le40\log m,\quad
 \log((m+8)!)\le4m\log m,\quad (D'+1)^2\log2\le201m^2 .
\]

Since $201m^2+324m^2+24m+1+3(16m)^2\le m^3$, we obtain, with a
reserve for an additional linear change of coordinates,
\begin{equation}\label{eq:projection-room}
 1+\log\|F\|_\infty+3B^2\le \cL:=(16M)^3+8B_s^4+32B_s^4ch.
\end{equation}
The bounds on $\log_2 h$ give
\[
 B^{45}(\cL+1)<h,\qquad
 (15B)^{2\cdot10^9}\cL+(15B)^{4\cdot10^{16}}<h:
\]
indeed $2^{K_0}\cL<h/64$ by the first bound and the slope $1/128$,
and $(24000 B)^{4\cdot10^{16}}<h/1024$ by the second.

\subsection{Regularity and genus}
The coordinate $Z$ has a pole, so $F$ depends on $x$. If $F_x$
vanishes at our point, its $Z$-coordinate is a root of
$\operatorname{Res}_x(F,F_x)\ne0$, by irreducibility in characteristic
zero. Its Sylvester matrix has size at most $2B$, with entry coefficient
sums at most $B(B+1)e^{\cL}$. Expanding the determinant and using the
integer polynomial root bound gives $\log Z\le B^{10}(\cL+1)$, a
contradiction. Thus the integral point is smooth and lifts uniquely to
the normalization. Also $F$ is absolutely irreducible: otherwise all
its conjugate components would contain this rational point, making it
singular.

For geometric genus at least two we use the following result of \cite{aac11}: for an absolutely irreducible plane polynomial over $\Q$ of degree at most $b$ whose geometric function field has genus at least two, a rational affine zero satisfies
\begin{equation}\label{mordell}
\max(h_{\rm abs}(x),h_{\rm abs}(y))\le (15b)^{2\cdot10^9}(1+\eta)+(15b)^{4\cdot10^{16}},
\end{equation}
where $\eta$ bounds the absolute logarithmic heights of its individual coefficients. Here the distinguished first function is transcendental and the two coordinates generate the field. Take the coordinates $(x,Z)$, $b=B$ and $\eta=\cL-1$.
The left side is at least $\log Z\ge h$, which rules out this case.
Hence the normalization has genus zero or one.

\subsection{An integral Runge estimate}
Here is the quantitative separation argument we use. It works on the
original projection and does not require expansions of its branches.

\begin{lemma}[One orbit at large height]\label{lem:runge}
Let $B\ge100$, $\ell\ge1$, and let $F\in\Z[x,Z]$ be irreducible
of total degree $a\le B$ with $\deg_x F>0$ and
$1+\log\|F\|_\infty\le\ell$. If $F$ has an integral zero with
$|x|\le Z$ and $\log Z>B^{45}\ell$, all projective zeros of its
leading form belong to a single Galois orbit.
\end{lemma}
\begin{proof}
Otherwise partition the irreducible factors of the leading form, keeping
all copies of each together, to write it as $GJ$ for coprime integral
binary forms of positive degrees $g,j$. Each of $G,J,F$ has coefficient
sum at most $\exp(B^5\ell)$: for the factors use the substitution and
Mahler bound above on the leading form, then sum over its monomials.

The linear map $(P,Q)\mapsto PG+QJ$ from forms of degrees $j-1,g-1$
to forms of degree $a-1$ is an isomorphism over $\Q$ by coprimality.
Its adjugate therefore expresses a nonzero integer multiple of $Z^{a-1}$
in this way, with each coefficient at most
$a!\exp(aB^5\ell)$ in absolute value. Evaluating and using $|x|\le Z$,
after interchange we have
\[
 |J(x,Z)|\ge Z^j\exp(-B^{10}\ell).
\]

Put $m_0=a^2$ and $r=m_0+1$. We seek $U,V\in\Q[x,Z]$ with
\[
 F\nmid U,\qquad \deg U\le m_0,\qquad
 \deg V\le m_0+rj,\qquad \deg(J^rU-FV)<rj .
\]
Start with $E_0=U$ of degree at most $m_0$. If $\deg E_i\le
k_i=m_0+i(j-1)$, impose that its degree-$k_i$ part be $G W_i$.
This costs at most $g$ linear conditions; $W_i$ is then linear in
the surviving parameters. Take $E_{i+1}=JE_i-FW_i$ of degree at most
$k_{i+1}$. After $r$ steps $k_r=rj-1$ and the stated bound on $V$
follows by expanding the recursion. Since
\[
 \binom{m_0+2}{2}-rg>\binom{m_0-a+2}{2},
\]
the surviving $U$ cannot all be multiples of $F$.

For integral size control, return to the single system in the
coefficients of $U,V$ given by killing all terms of degree at least $rj$
in $J^rU-FV$. There are at most $B^{11}$ unknowns, with entries bounded
by $\exp((r+1)B^5\ell)$. Choose a nonsingular minor of maximal rank
$q$, and successively set one free coordinate to its determinant and the
others to zero. Cramer's rule yields a spanning family over $\Q$
of integral solutions with coefficient sums at most
$B^{11}q!\exp(q(r+1)B^5\ell)\le\exp(B^{30}\ell)$.
At least one has $F\nmid U$. Evaluating its error polynomial gives
\[
 |U(x,Z)|\le
 \frac{(\|J\|_1^r\|U\|_1+\|F\|_1\|V\|_1)Z^{rj-1}}
      {Z^{rj}\exp(-rB^{10}\ell)}
 \le \frac{\exp(B^{31}\ell)}{Z}<1.
\]
Hence $U(x,Z)=0$. Yet $\operatorname{Res}_x(F,U)$ is a nonzero
integer polynomial in $Z$ by Gauss's lemma. Its coefficient sum is
at most $(a+m_0)!\exp((a+m_0)B^{30}\ell)$ by determinant expansion.
The root bound contradicts $\log Z>B^{45}\ell$.
\end{proof}

Apply the lemma with $\ell=\cL$. Every zero at infinity is hit by the
normalization, since the projection is proper and onto. Its coordinates
are $[x:Z]$ with $Z\ne0$, and at least one has $x\ne0$. By conjugacy
all do. Our choice of projection now identifies the set of boundary
images equivariantly with this single orbit. We will need its cardinality,
not the number of branches counted with multiplicity.

\subsection{The four-coordinate boundary test}\label{boundary}
\begin{proposition}\label{prop:fourboundary}
Let $C$ be a geometrically integral curve over $\Q$ on the projective
five-square surface, not contained in $w=0$ and not a signed line
$Y_i=s_i(v+iw)$, $s_i=\pm1$. If its boundary images form one
Galois orbit, that orbit contains at least three points.
\end{proposition}

We prove the proposition in the remainder of this section. The test
uses four coordinates at a time, but the last contradiction will
require two different omissions. Count geometric points throughout.
We work with the normalization of $C$ and
pull back its basepoint-free coordinates $[w:y_0:\ldots:y_4]$. Their
common line bundle has positive degree $d$. The squares have the form
$y_i^2=u+i v+i^2 w^2$. The curve is not a sign line. For any four-index
set $I$, the selected $w,y_i$ remain basepoint-free (at infinity at most
one entry vanishes). They cannot lie on a sign line: the missing square
would then force the remaining coordinate too.

\paragraph{Contacts with signed lines.}
For four or five indices and a sign assignment $s$, put $b_i=s_i y_i-iw$.
Let $h_s$ be the degree of the common zero divisor of $b_j-b_i$, i.e.
sum the minimum orders over the curve. Use a local trivialization at
each point. No pair difference vanishes identically: equality for two
indices determines $u,v$ and forces all the other signed roots. For
any fixed pair of signs one has
\begin{equation}\label{eq:four1}
                  \sum_{s\ {\rm extending\ the\ pair}} h_s=d.
\end{equation}
Indeed, at a zero of $b_j-b_i$ of order $n>0$, put $b=b_i$. Then
\[
 y_k^2-(b+kw)^2=\frac{k-i}{j-i}(b_j-b_i)(s_j y_j+b+jw).
\]
At most one predicted root $b+kw$ vanishes in the residue field (otherwise
all coordinates would vanish). For each remaining nonvanishing root there
is a unique matching sign to order at least $n$. If a remaining root
vanishes, the other factor on the right is a unit, and the orders of its
two sign choices sum to $n$. This proves \eqref{eq:four1}, including intersections.
The identical argument shows that four-index counts are sums of the two
extensions to five: use a pair attaining the minimum order. If that
minimum is zero the claim is immediate.

Fix four indices $I$ and a reference sign $s$. Write $N(s)$ for the
four single flips and the full reversal of signs $-s$. Then
\begin{equation}\label{eq:four2}
             3h_s+\sum_{t\in N(s)}h_t=2d.
\end{equation}
Indeed take twice the sum of the six pair identities matching $s$,
plus the six matching $-s$, minus three times the total $\sum h_t=4d$.
The result is three times the claimed identity.

\paragraph{Projecting a quartet to a cubic.}
Let $E_I$ be the smooth projective four-root curve at infinity
($y_i^2=u+i v$). It has genus one: two independent square relations have
Jacobian rank two, and over the ratio of $u,v$ the three square classes
$(u+jv)/(u+iv)$ are independent by their distinct simple zeros. The degree
eight map has four branch values with four points of index two each; or
use the genus of a smooth intersection of two quadrics. Temporarily write $H$ for
its degree-four hyperplane class and $P_t$ for the sign point ($P_t=P_{-t}$).

For the projection take $i\in I$, write $r_j=j-i$,
$u_i=s_i y_i$, and put $z_j=(s_j y_j-u_i)/r_j-w$ for $j\ne i$.
These three coordinates project the curve to the plane after their
common divisor is removed; that divisor has degree $h_s$. On $E_I$ this
is the complete plane embedding $|H-P_s|$: three independent sections
after removing the simple base point, degree three on a genus-one curve.
Thus its image is a smooth cubic. The following calculation accounts for
the extra intersection points, without computing an intersection matrix.

Subtracting the square equations shows that for $b=v+2iw^2-2u_i w$ we have
\[
        b-2z_j u_i-2r_j z_j w=r_j z_j^2 .
\]
Locally in this argument put $Q=\det(1,-2z,-2rz)$ (columns)
and $B=\det(1,-2z,rz^2)$.
Cramer's identity gives $B(z)=wQ(z)$. The cubic $B$ is not the zero
polynomial (one coordinate zero and two indeterminates suffice), so it
defines the plane image of $E_I$. Write $q=z/\pi^h$ locally, where $h$
is the local contact with $s$ and $\pi$ a uniformizer. Adjugating the
same system for both $u_i,w$ gives $Q(z)$ of order at least $3h$
when $h>0$, since one of them is a unit. More precisely, each neighbour
$t$ with positive contact $n_t$ gives $q$ congruent to the projected
point $P_t$ modulo $\pi^{n_t}$:

\begin{itemize}
\item For a single flip at $j$ use a pivot $i\ne j$ (a pivot change is an
  invertible constant linear change of the three differences).
  If $h=0$ the direction is the $j$-axis, by the definition of contact.
  If $h>0$, the predicted $j$-root vanishes and all others are units.
  Then $z_j$ has order at least $h$, $2u_i+2r_j w+r_j z_j$
  has order at least $n_t$, hence $b$ has order at least $h+n_t$.
  Both other $z$'s have order at least $h+n_t$ as their complementary
  factors are units. The direction after division is again the $j$-axis.
\item For $t=-s$, all $z_j+2w$ have order at least $n_t$. When $h=0$
  this gives the diagonal direction. When $h>0$, $w$ vanishes and
  $u_i$ is a unit. Subtracting the common-$b$ equations gives
  $2u_i(z_j-z_k)=r_k z_k(z_k+2w)-r_j z_j(z_j+2w)$, hence
  $\operatorname{ord}(z_j-z_k)\ge h+n_t$. This is the same diagonal
  direction, the image at $P_s$ by the first-order expansion of
  the four square roots on $E_I$.
\end{itemize}

Distinct neighbours project to distinct points. To see $Q(z)$ is not
identically zero, work at the generic point. No $z_j$ is zero. Otherwise
two signed roots already force a sign line. If $Q=0$ then $1/z_j$
is affine in $r_j$, say $\alpha+\beta r_j$. By the equations $r_j z_j$
is affine too. Multiplying out at the three distinct $r_j$ forces
$\alpha\beta=0$. For constant $z_j$ the equations give $z_j=-2w$;
for constant $r_j z_j$ they give $r_j z_j=-2u_i$. Both give sign
lines, impossible.

At these directions $Q$ and both cubic Cramer numerators vanish:
for a single flip use the axis in the indicated pivot; for the diagonal
use proportional columns. (For a flip at the pivot the direction is
$z_j\propto1/r_j$, giving the same vanishing.) Thus $Q(z)$ has order
at least $3h+\sum n_t$: when $h>0$ use the cubic numerator of whichever
of $u_i,w$ is a unit and the congruence just proved; when $h=0$ use
$Q(q)$ directly. Its total zero degree is $2d$, so \eqref{eq:four2} makes every bound
exact. Consequently
\[
             \operatorname{ord} B(q)=\operatorname{ord} w+\sum n_t.
\]
At a zero of $w$ with $h=0$ the projected boundary image is immediate.
If also $h>0$, then $z_j+2w$ vanishes for every $j$, so the
neighbour $-s$ has positive contact and the image is the diagonal.
In particular
a simultaneous contribution lands at the same point. The projected
curve is not constant: the computed divisor is nonempty but $B(q)$ is
not identically zero.

Let $D_I$ be the degree-$d$ sum of the boundary images on $E_I$ counted
with orders of $w$. Put $k_0=d-h_s$. Restrict to the cubic
a degree-$k_0$ equation for the image of the normalization under $q$,
counting the mapping degree. The resulting divisor identity is
\begin{equation}\label{eq:four3}
             D_I+\sum_{t\in N(s)} h_t P_t
              \sim (d-h_s)(H-P_s).
\end{equation}

Here is a determinant justification, to make explicit why multiple
branches over the same image contribute additively. Let $\mathcal A$
be the line bundle of the three differences after removal of their
fixed divisor; its degree is $k_0>0$. Choose a basis $q_0,q_1,q_2$ of
the plane coordinates with $q_0,q_1$ having no common zero on the
normalization. Take a line bundle $\mathcal N$ with
$H^0(\mathcal N)=H^1(\mathcal N)=0$. To obtain it, start with a
divisor of sufficiently large degree $m'$ on the normalization of genus
$g$. Its space of sections has dimension $m'+1-g$. As long as a
nonzero section remains, subtract a point where it is nonzero. Each
step lowers the dimension by exactly one; at degree $g-1$ both
vanishings follow by Riemann--Roch.
Multiplication by $q_0,q_1$ identifies two copies of
$H^0(\mathcal N\otimes\mathcal A)$ with
$H^0(\mathcal N\otimes\mathcal A^2)$ by the base-point-free pencil
sequence. The first space has dimension $k_0$ by Riemann--Roch and
$H^1(\mathcal N\otimes\mathcal A)=0$.
Thus multiplication by $q_2$ is represented by two $k_0$-square
matrices $A_0,A_1$. The form
\[
 D(X)=\det(X_2 I-X_0 A_0-X_1 A_1)
\]
is monic in $X_2$. For a general fiber of $[q_0:q_1]$, evaluation at
its $k_0$ points gives an isomorphism on
$H^0(\mathcal N\otimes\mathcal A)$ by the same vanishing for
$\mathcal N$. The corresponding eigenvalues are precisely the values
of $q_2/q_0$ in the chart $X_0=1$. Hence $D$ is the equation of the
image raised to the mapping degree, by comparison on general fibers.
It does not contain the cubic. The local length of its restriction
to the smooth cubic is the sum of the computed intersection orders:
for the reduced image, passing to its normalization preserves the length
because multiplication by the cubic has kernel and cokernel of equal
length on the finite-length normalization quotient; pullback to the
source multiplies by the mapping degree. This proves \eqref{eq:four3},
including coincident images and tangencies.

\paragraph{Three elliptic quotients.}
In the next calculations $k,c,e,T,B,H$ are local symbols, unrelated
to the parameters of Proposition~\ref{shortprop}. Up to translating
or reversing the indices, the four-index sets $0,i,j,b$ ($0<i<j<b$)
give the following table:
\[
\begin{array}{c|rrrrr}
 I & b& k&c&e&l\\ \hline
 0123&3&2&1&4&6\\
 0134&4&3&1&9&12\\
 0124&4&6&2&6&24
\end{array}
\quad
\begin{aligned}
 E&:\ y^2=x(x+c)(x+e),\\
 E_I\longrightarrow E:\quad
 x&=k(y_0/y_b)^2,\qquad y=l y_0 y_i y_j/y_b^3 .
\end{aligned}
\]
The formulas follow from $x+c=(k+c)(y_i/y_b)^2$ and the corresponding
identity for $j,e$. They extend across poles on the smooth curves. The
images of the sign points are $\chi(s)T$ for $T=(k,l)$ and
$\chi(s)=\prod_{i\in I}s_i$. The image of a hyperplane divisor has
group sum zero: take $y_i=y_j$ for two distinct indices, giving the
four sign points with this equality and balanced products.
Pushforward respects linear equivalence by the field norm. Using \eqref{eq:four2}
in \eqref{eq:four3}, the sum of the images in $D_I$ is
\begin{equation}\label{eq:four4}
                      nT,\qquad n=\chi(s)(d-2h_s-2h_{-s}).
\end{equation}
For the first two rows $2T=(0,0)$. For the last row $T$ has infinite
order as proved below. Thus in that row $n$ is independent of $s$, and
using signs of both products gives $-d\le n\le d$.

\paragraph{A small rational height test.}
Write $h(P)=\log\max(|A|,|B|)$ for coprime projective $x=[A:B]$,
including infinity. The duplication pair is
\[
   U=(A^2-ceB^2)^2,\qquad V=4AB(A+cB)(A+eB).
\]
Its common divisor divides $4(ce)^2(e-c)^2\le20736$ by
$\gcd(U,B)=1$ and the identity
\[
\begin{aligned}
 4(ce)^2(e-c)^2 B^7
  &= B(-12A^2-8(c+e)AB+4(e-c)^2B^2)U\\
  &\quad +(3A^3-(c+e)A^2B-5ceAB^2+2ce(c+e)B^3)V .
\end{aligned}
\]
For $x\ge0$ or infinity, writing $H=H(P)=\exp h(P)$,
\[
               H^4/2\le\max(|U|,|V|)\le169 H^4.
\]
For the lower bound use $U$ on $[0,1]$ and $[8,\infty]$, and $V$ on
$[1,8]$. This range is stable under doubling. In general $h(2P)=
4h(P)+O(1)$ follows by compactness since the pair has no common
projective zero. Hence $\lambda(P)=\lim 4^{-n}h(2^n P)$ exists and,
on the nonnegative range,
\[
 h(P)-\tfrac13\log(41472)\le\lambda(P)\le h(P)+\tfrac13\log169 .
\]
Only the quadratic law $\lambda(mP)=m^2\lambda(P)$ is needed. For
completeness, for distinct finite abscissas $u,v$ the abscissas of
$P\pm Q$ are the roots of the binary quadratic with coefficients
\[
 (u-v)^2,\quad -2((u+v)(uv+ce)+2(c+e)uv),\quad(uv-ce)^2 .
\]
This follows by the chord formula. Clearing both denominators gives
a quadratic of coefficient size $O(\exp(2h(P)+2h(Q)))$. Its primitive
integer linear factors have product of max norms at most twice this
bound (Gauss and the middle coefficient in the opposite-dominance case).
Thus $h(P+Q)+h(P-Q)\le2h(P)+2h(Q)+O(1)$; equal abscissas and infinity
follow directly by duplication. Double repeatedly and pass to the limit.
Applying the resulting inequality to $P+Q,P-Q$ and using doubling gives
the reverse inequality. The quadratic law follows by induction.

For the last row $x(2T)=1/4$, $x(4T)=36481/3600$; hence
$0<\lambda(T)<\log 3$ from the estimates at $4T$ divided by 16
($36481^3\cdot169<3^{48}$). In particular $T$ is not torsion. In any
row, if a rational point $P$ with $x(P)\ge0$ is torsion or satisfies $dP=nT$ with
$|n|\le d$, the nonnegative-abscissa estimate gives
$H(P)<3\sqrt[3]{41472}<105$.

Suppose the quartet is projectively rational and its image $P$
satisfies the preceding height bound. Necessarily $y_b\ne0$:
otherwise the squared ratios of the remaining terms include a nonsquare
(e.g. $b/(b-1)$). Write $|y_0/y_b|=a/b'$ in lowest terms.
Then $H(P)=\max(k a^2,b'^2)/\gcd(k,b'^2)$, so $a^2<105$ and
$b'^2<105\gcd(6,b'^2)$. Both
$(k+c)(ka^2+cb'^2)$ and $(k+e)(ka^2+eb'^2)$ are integral squares.
This forces $a=b'$. We give reproducible finite checks for this
assertion and a second test needed below. In the pseudocode
$\operatorname{sq}(n)$ means $\lfloor\sqrt n\rfloor^2=n$
using the integer square root.
\[
\begin{array}{l}
 \text{For each row and every }0\le a\le10,\ 1\le b'\le25:\\
 \quad\text{if } b'^2<105\gcd(6,b'^2)
 \text{ and both square tests hold, record }a-b'.\\
 \quad\text{The set recorded for each row is }\{0\}.\\[2pt]
 \text{For every }0\le a\le10,\ 1\le b'\le10:\\
 \quad\text{if }\operatorname{sq}(a^2+b'^2)\text{ and }
 \operatorname{sq}(a^2+4b'^2),\text{ record }a.\\
 \quad\text{The set recorded is }\{0\}.
\end{array}
\]
The second test implies that a finite rational torsion point on
the first row with $x,x+1,x+4$ all rational squares has $x=0$:
write $x=(a/b')^2$ in lowest terms and use $H(P)<105$.

\paragraph{The trace on consecutive quartets.}
Suppose now that the orbit has size at most two. Its coordinates,
normalized at any nonzero entry, belong to $\Q$ or a quadratic field;
write a bar for the identity or conjugation, respectively.
First suppose the boundary squares have nonzero common difference $v$,
and write $t=u/v$. For a consecutive quartet starting at index
$i=0,1$, set $t'=t+i$. We claim
\[
 \overline{t'}=t'\qquad\text{or}\qquad \overline{t'}=-3-t'.
\]
If $t'+3=0$ this is immediate. Otherwise in the first row of the table
the abscissa of its image $P$ is $x=2t'/(t'+3)$; if $x=\bar x$
the claim follows. Suppose $x\ne\bar x$. Apply conjugation and add in
\eqref{eq:four4}: every boundary branch contributes its multiplicity
times $P+\bar P$, irrespective of which conjugate it maps to.
Consequently $d(P+\bar P)=2nT$, so $P+\bar P$ is rational torsion.

The secant through $P,\bar P$ has rational equation $Y=mX+b$.
With $r=x(P+\bar P)$,
\[
 X(X+1)(X+4)-(mX+b)^2=(X-x)(X-\bar x)(X-r).
\]
For $s=0,1,4$, substituting $X=-s$ gives
$(x+s)(\bar x+s)(r+s)=(b-ms)^2$. The first two factors have
nonzero square product in $\Q$, since $x+s$ is respectively $2,3,6$
times a square in the quadratic field. Thus $r,r+1,r+4$ are rational
squares. The second test forces $r=0$, hence $b=0$; comparing linear
coefficients gives $x\bar x=4$. This is exactly
$\overline{t'}=-3-t'$. The two quartets would require different
reflections $\bar t=-3-t$ and $\bar t=-5-t$ if $t$ were not rational.
It follows that $t\in\Q$.

\paragraph{The two square classes.}
No term is zero: the ratios of differences from a zero index would
require both $\sqrt2,\sqrt3$ or both $\sqrt{-1},\sqrt2$ in a field
of degree at most two. After scaling by one coordinate, each entry has
rational square, hence is rational or a rational multiple of a fixed
quadratic radical. There are at most two exceptions to the majority
class. If at most one, take a quartet in that class. Its coordinates
are projectively rational and all branches give the same image $P$.
By \eqref{eq:four4}, $dP=nT$ with either $T$ torsion or $|n|\le d$.
The first test forces equal outside squares, contradicting $v\ne0$.

With two exceptions choose primitive integer representatives $A+iB$
of the five squares, allowing negative values. Their signed squarefree
parts are two distinct integers, say $b$ occurring three times, $c$ twice.
Make $b$ positive by an overall sign. Each prime in either part divides
the differences of all indices of its class, since $\gcd(A,B)=1$.
Consequently $b=1$ or $2$, and $c\in\{\pm1,\pm2,\pm3\}$.
If $B$ is odd, the odd terms are pairwise distinct modulo 8, and each class
admits just one possible odd residue. Hence there must be exactly two odd
terms and both classes must be odd. But then among the three even terms
one is $2\bmod 4$, impossible for either odd part times a square.
If $B$ is even all terms are odd, so $b=1$. At most two residues occur
modulo 8, whence $B=0$ or $4\bmod 8$. The former forces $c=1$; the latter
forces the exceptional indices to be 1 and 3, so $|c|$ divides 2 but
$c=5\bmod8$. Both are impossible.

\paragraph{A single sign point.}
The remaining case $v=0$ gives just one rational sign point $P_u$
with $u_i=\pm1$. Apply \eqref{eq:four4} to the two asymmetric
quartets, omitting $1$ and $3$. Since $T$ has infinite order,
$n=d\chi(u)$ forces $h_s=h_{-s}=0$ whenever $\chi(s)=\chi(u)$
on that quartet. Every five-sign assignment of positive contact must
therefore have both products opposite to the corresponding products
for $u$. Multiplying forces $s_1s_3=u_1u_3$. This contradicts
\eqref{eq:four1} with the opposite choice of pair product.
Proposition~\ref{prop:fourboundary} follows. \hfill$\square$

Returning to our projection, we have an absolutely irreducible
$F(x,Z)$ of actual degree $a\le B$ satisfying
\eqref{eq:projection-room}, a smooth integral point with
$F_x\ne0$ and $Z\ge H$, and a single orbit of at least three distinct
zeros of the leading form, all with $xZ\ne0$. The next two sections
treat the two possible genera.

%% file: s3.tex
\section{A small parameter on the rational normalization}\label{sec:rational}

Write $u,v$ for the coordinate functions of $F=0$, with values $x,Z$
at the given point, and put $n=\deg F$, $\ell=\cL$. We are left with
a single orbit of at least three points at infinity. In particular
$3\le n\le B$, neither coordinate vanishes at infinity in the
homogeneous model, and $Z\ge H$. Suppose in this section that the
normalization has genus zero.

The smooth rational point gives a parameter, but using that point to
normalize the parameter can introduce the very height we are trying
to bound. Instead we recover a parameter from the multiplication of
sections. Only the \emph{existence} of a rational parameter is needed
to identify the solutions of a small system of equations.

\begin{lemma}[A parameter from the complete linear series]\label{lem:smallparam}
Let $F\in\Z[U,V]$ be absolutely irreducible of degree $3\le n\le B$
with $1+\log\|F\|_\infty\le\ell$. Suppose its normalization has genus
zero, the curve has a smooth rational point, and the top form has no
rational projective zero. There is a generator $\rho$ of
$\Q(u,v)/\Q$ such that each of $u,v$ is a quotient of two integral
polynomials in $\rho$ of degree at most $n$ and log maximum coefficient
at most $B^{35}\ell$. The associated parametrization
$[W:N_u:N_v]$ may be taken to consist of integer binary forms of
degree $n$, without a common geometric zero, of log maximum coefficient
at most $B^{47}\ell$.
\end{lemma}

\begin{proof}
Let $C$ be the smooth projective normalization. By Riemann--Roch a
rational point on $C$ gives a rational function $t$ with a single
simple pole there. Thus $C\simeq\PP^1$ over $\Q$. Equivalently, over
$\overline{\Q}$ prescribe the principal part $1/z$ and constant term
zero in a rational local coordinate $z$ at that point. The function
exists by Riemann--Roch and is fixed by Galois by uniqueness. The
plane parametrization in $t$ has a base-point-free triple $[w:f:g]$
of degree $n$, by pulling back a generic line. No zero of $w$ is
rational and neither $f$ nor $g$ vanishes at such a zero: otherwise
we would obtain a rational point at infinity. In particular $w(t,1)$
has degree $n$ and cuts out the pole divisor $D=(v)_\infty$ with
multiplicities. A basis of $S=L(D)$ over $\Q$ is
\[
 e_i=\frac{t^i}{w(t,1)},\qquad 0\le i\le n.
\]
The coefficients of this basis need not be small.

\paragraph{A second basis with bounded coefficients.}
The top-form assumption gives $c_*=[U^n]F\ne0$. Put $y=c_*u$ and use
the monic equation
\[
 P(v,y)=c_*^{\,n-1}F(y/c_*,v)=0,\qquad
 \log\|P\|_1\le B^2\ell .
\]
Here $\|\cdot\|_1$ denotes the sum of absolute coefficients.
The trace and finite-jet estimates in
Lemmas~\ref{lem:rrmatrix} and~\ref{lem:finitejets} below are independent
of the genus. We spell out the bounds needed here, as the size of
the basis enters two successive linear systems.

Let $\Delta$ be the determinant of the trace pairing of
$1,y,\ldots,y^{n-1}$ over $\Q(v)$. It is nonzero by separability.
Every member of $S$ has the form $N(v,y)/\Delta(v)$, where
\[
 N(v,y)=\sum_{i=0}^{m}\sum_{j=0}^{n-1}a_{ij}v^iy^j,
 \qquad m=4B^2+8.
\]
Indeed, $y$ is integral at finite places of the $v$-line, and $y/v$
is integral above infinity, by the total degree of $P$. For $z\in S$,
$\operatorname{Tr}(zy^j)$ is therefore a polynomial of degree at
most $1+j$, and $\operatorname{Tr}(y^{i+j})$ has degree at most $i+j$.
Cramer's rule gives the stated representation with numerator degree
at most $n(2n+1)$ in $v$ and $\deg\Delta\le 2B^2$. The representation
is unique since $P$ has degree $n$ and is irreducible over $\Q(v)$.

At a finite zero $\alpha$ of $\Delta$, take each branch in the form
$v=\alpha+T^e$, with $1\le e\le n$. Require $N$ to vanish to order
at least $e\ord_\alpha\Delta$. At infinity take $v=T^{-e}$ and put
$Y=T^ey$; after substituting the branch for $Y$, the expression
$T^{e(m+n-1)}N(T^{-e},T^{-e}Y)$ must vanish to order at least
$e(m+n-1-\deg\Delta-1)$. These tests are necessary and sufficient:
everywhere else the denominator is a unit, and the allowance at
infinity is exactly $e$. Each required coefficient has index
$k\le 6B^3$.

Up to sign $\Delta$ is the resultant of $P,P_y$. The Sylvester
determinant bounds its log coefficient sum by
$2B(B^2\ell+\log B)+\log((2B)!)$. Hence each $\alpha$ has absolute
logarithmic height at most $B^5\ell$ by the root bound. Translating
$v$ by $\alpha$ increases the logarithmic coefficient mass by at
most $n(h_{\rm abs}(\alpha)+\log 2)$; reversing at infinity and
substituting $T^e$ costs no more. Explicitly, we use
$P(\alpha+T^e,Y)$ and $T^{en}P(T^{-e},T^{-e}Y)$, respectively.
Both are monic in $Y$, separable over $\overline{\Q}(T)$ by
separability of $P$ and the injective substitution, and of
$T$-degree at most $en\le B^2$. The resulting bound $2B^6\ell$
permits the sharper estimate of Lemma~\ref{lem:finitejets}:
each required coefficient of $y$ (of $Y$ at infinity) has height
at most $1000 B^{10}\ell$.

For a whole row of the tests take the local maximum of the absolute
values of its entries and $1$, and sum the logarithms with the usual
normalized place weights. This gives at most
\[
 \begin{aligned}
 &(k+1)+m(k+1+B^5\ell)\\
 &\qquad +B\bigl(k+1+(k+1)1000B^{10}\ell\bigr)
 \ \le\ 10^5B^{14}\ell .
 \end{aligned}
\]
Indeed, the local maximum for the truncated ordinate series is
bounded by the product of the individual maxima with $1$ adjoined;
each convolution costs at most a factor $k+1$ at archimedean
places and nothing at the others. Monomial shifts at infinity only
change the index. Thus the estimate is simultaneous across the
columns, not a sum of their separate heights.

Include all conjugate rows in a finite Galois field containing
the jets. The row space descends to $\Q$, since its reduced echelon
matrix is Galois invariant. For rank $d$, solve for pivot coordinates
by choosing a nonsingular minor of $d$ original rows and taking the
free coordinates one at a time. The coordinates of each resulting
projective vector are signed minors, so its height is at most
$d\cdot10^5 B^{14}\ell+\log(d!)$, by the same local maxima. As
$d\le (m+1)n\le 6B^3$, a primitive integer representative has log
maximum coefficient at most $B^{18}\ell$. This yields a basis
$h_i=N_i(v,c_*u)/\Delta(v)$, $0\le i\le n$, in which the substituted
numerators, denoted $P_i(u,v)$, have degree at most $B^3$ and
$\log\|P_i\|_1\le B^{19}\ell$.

\paragraph{Recovering the infinitesimal symmetries.}
Consider rational endomorphisms $A$ of $S$ of trace zero for which
\[
 h_i h_j\longmapsto (Ah_i)h_j+h_i(Ah_j)
\]
preserves every linear relation among the products. This is a
basis-independent linear condition. In the $e_i$ basis put
$p_i=(A e_i)/e_i$, a Laurent polynomial supported on $[-i,n-i]$.
The relations $e_i e_1=e_{i+1}e_0$ give $p_i=p_0+i(p_1-p_0)$.
At any exponent outside $[-1,1]$ the coefficient vanishes for at
least two indices and hence for every index. The coefficients at
$-1$ and $1$ vanish for $i=0$ and $i=n$, respectively. Trace zero
now gives exactly
\[
 A e_i=i b e_{i-1}+(i-n/2)a e_i+(n-i)d' e_{i+1}
\]
with zero terms omitted at the endpoints. Conversely these
operators work: $p_i+p_j$ depends only on $i+j$, and products
of distinct total index are independent. The space is thus
three-dimensional, and summing the diagonal of the square gives
\[
 \operatorname{tr}(A^2)=
 \frac{n(n+1)(n+2)}{12}\bigl(a^2+4bd'\bigr).
\]
In particular this ternary form has a nontrivial rational zero.

We compute the size in the $h_i$ basis, without estimating any
change of basis. Make a matrix $M_1$ with columns indexed by ordered
pairs $(i,j)$ by reducing the products $P_iP_j$ modulo the monic
equation in $y$, after the substitution $u=y/c_*$ and clearing
a common power of $c_*$. The columns are coefficient vectors in
$v,y$ of the remainders. The common denominator $\Delta^2$ cancels,
so $\ker M_1$ is exactly the space of product relations. Given a
basis of this kernel over $\Q$ consisting of integral vectors $k$,
impose, for each such $k$,
\[
 M_1(A\otimes 1+1\otimes A)k=0,\qquad \operatorname{tr} A=0 .
\]
The following bounds are for log maximum absolute entry, adjoining
$1$ to the maximum:
\[
\begin{array}{c|cccc}
 &M_1&\text{kernel vectors }k&\text{system on }A&
          \text{three basis matrices }A_i\\ \hline
 \text{bound}/\ell&B^{20}&B^{23}&B^{24}&B^{27}.
\end{array}
\]
In fact reducing a polynomial of degree $D_0$ after multiplying by
$c_*^{D_0}$ and substituting $u=y/c_*$ increases log coefficient
sum by at most $D_0(\ell+B^2\ell)$: at each of at most $D_0$
steps of monic reduction the coefficient sum grows by at most
$\|P\|_1$. Use $D_0=2B^3$ here. Both kernel computations have at
most $(n+1)^2$ columns and cost at most $dL+\log(d!)$ for rank
$d$ and log entry bound $L$. Entries between the two steps sum
at most $2(n+1)^2$ products. This proves the displayed bounds.

\paragraph{A small isotropic operator.}
In the computed basis put $C_{ij}=\operatorname{tr}(A_iA_j)$,
$q(X)=X^{\mathsf T} C X$, $L_0=\max |C_{ij}|$ and $N_0=6(L_0+1)$.
We show that $q$ has a nonzero integral zero of sup norm at most
$N_0^3$. Choose one, $X$, with minimal norm $m_0$; existence follows
from rational isotropy. If $m_0>N_0^3$, partition $[0,m_0)^3$ into
$N_0^3$ equal cubes and consider the residues of $jX$ for
$0\le j\le N_0^3$. Two in one cube give $1\le k\le N_0^3$ and
an integral $Y$ with $\|E\|_\infty<m_0/N_0$, where $E=m_0Y-kX$.
In a coordinate of absolute value $m_0$ the error is zero; hence
$Y\ne0$ and $\|Y\|_\infty<k+1/N_0<m_0$.

Write $b_q$ for the polarization $q(X+Y)-q(X)-q(Y)$. Directly,
\[
 Z'=q(Y)X-b_q(X,Y)Y,\quad q(Z')=0,\quad
 m_0^2 Z'=q(E)X-b_q(X,E)E .
\]
Consequently $\|Z'\|_\infty\le 27L_0m_0/N_0^2<m_0$. If $Z'=0$,
then $q(Y)=0$, since otherwise $X$ and $Y$ would be proportional.
Either case contradicts minimality.

Take $A=\sum X_i A_i$ for the small zero. Then $A\ne0$,
$\operatorname{tr}(A^2)=0$, and $\log\|A\|_\infty\le B^{29}\ell$
by $L_0\le(n+1)^2\exp(2B^{27}\ell)$. Identify $e_i$ with the
binary form $X_1^i X_2^{n-i}$. The formula for $A$ is the derivation
induced by the map on linear forms
\[
 X_1\longmapsto (a/2)X_1+bX_2,\qquad
 X_2\longmapsto d'X_1-(a/2)X_2 .
\]
Its square on linear forms is zero since $a^2+4bd'=0$. Choose a
linear form $M'$ over $\Q$ with $J'=AM'\ne0$. Then $M',J'$ are
independent and $AJ'=0$. On the basis $(M')^i(J')^{n-i}$ the
operator lowers the index with multiplier $i$. Hence one of the
$h_i$ has $A^nh_i\ne0$. If its coefficients at indices $n,n-1$
are $\alpha,\beta$, respectively, then
\[
 \rho=\frac{A^{n-1}h_i}{A^nh_i}
     =\frac{M'}{J'}+\frac{\beta}{n\alpha}
     =\frac{R(u,v)}{T(u,v)} .
\]
The middle expression, evaluated at $(t,1)$, is a fractional linear
transformation over $\Q$. The last uses only the two columns of
matrix powers applied to the $P_i$, since $\Delta$ cancels.
Both polynomials have degree at most $B^3$ and log coefficient
sum at most $B^{31}\ell$: a column of $A^k$ has sum of absolute
values at most $((n+1)\|A\|_\infty)^k$ for $k\le n$.

\paragraph{Recovering the coordinates.}
For $z=u,v$ solve the homogeneous linear system
\[
 \sum_{j=0}^n (p_j-zq_j)R^j T^{n-j}=0
 \qquad\text{in }\Q(u,v).
\]
Solutions other than zero exist since the original parametrization
has degree $n$ and the change is fractional linear. No such solution
has all $q_j=0$, by transcendence of $\rho$. Reduction as above
with $D_0=nB^3+1$ gives an integer matrix of log entry bound
$nB^{31}\ell+D_0(\ell+B^2\ell)\le B^{33}\ell$. Cramer's rule
with $2(n+1)$ columns gives the claimed $B^{35}\ell$ for both
parts of each quotient, with their relative scaling intact.

Homogenize each pair to degree $n$, take the common denominator
and divide out the common primitive homogeneous factor and content.
The new triple has degree exactly $n$ by the generic line argument.
Each entry after dehomogenization divides a product of two of the
preceding polynomials in $\Z[X]$. For an integral factor $G$ of
a nonzero integral polynomial $P_0$,
$\|G\|_\infty\le 2^{\deg P_0}\|P_0\|_1$: use multiplicativity of
Mahler measure, its lower bound $1$ on nonzero integral polynomials,
and the coefficient bound from the product of the linear factors.
This gives $B^{47}\ell$ with room to spare; a discarded power of
the homogenizing variable does not change the coefficients.
\end{proof}

\subsection{A small nonzero value of a binary form}

Apply Lemma~\ref{lem:smallparam} to the projected curve. The smooth
integer point lifts to a rational point $(r:s)$ of the parameter
line; take $\gcd(r,s)=1$. This includes a possible pole of $\rho$.
We have $W(r,s)\ne0$ and
\[
 \begin{gathered}
 N_u(r,s)=xW(r,s),\qquad N_v(r,s)=ZW(r,s),\\
 h\le n\log P_*+B^{47}\ell+\log(n+1),
 \qquad P_*=\max(|r|,|s|),
 \end{gathered}
\]
using $H\le Z$ and $|W(r,s)|\ge1$. Among $\lambda=0,\ldots,n$
choose one such that $W$ and $N_u+\lambda N_v$ have no common
projective zero: each zero of $W$ excludes at most one choice.
Their homogeneous resultant $R_0$ is a nonzero integer with
$\log|R_0|\le B^{49}\ell$, by the determinant of size $2n$ and
entry bound $(n+1)\exp(B^{47}\ell)$. The adjugate of the Sylvester
matrix expresses both $R_0 R^{2n-1}$ and $R_0 S^{2n-1}$ as integral
polynomial combinations of the forms in variables $R,S$.
Evaluation at $(r,s)$ and coprimality thus give $W(r,s)\mid R_0$.

A zero of $W$ maps to a point of degree at least three by the orbit
condition, so its own degree is at least three. Also $W(1,0)\ne0$.
Take a primitive irreducible integral binary factor $J$ corresponding
to such a zero. By the factor bound and the divisibility just proved,
\[
 3\le j=\deg J\le n,\quad
 \log\|J\|_\infty\le B^{48}\ell,\qquad
 0\ne\mu=J(r,s)\in\Z,\quad \log|\mu|\le B^{49}\ell .
\]

\subsection{Degree at least four: sections of a cyclic cover}

For $j\ge4$ consider $J(R,S)=\mu$. Over $\overline{\Q}$, on $S\ne0$
put $t=R/S$, $w=1/S$. The equation becomes
\[
 w^j=p(t),\qquad p(t)=J(t,1)/\mu .
\]
The degree of $p$ is $j$ and all its roots are simple. Eisenstein
at any such root gives degree $j$ over $\overline{\Q}(t)$, and
the original affine curve is geometrically integral, since there is
no component on $S=0$.

Let $D'$ be the pullback of infinity on the $t$-line, of degree $j$.
The space $L(D')$ is stable under $w\mapsto\zeta w$ for
$\zeta^j=1$. Thus, in any member $\sum_{i=0}^{j-1} b_i(t)w^i$,
each summand belongs to $L(D')$, by averaging with weights
$\zeta^{-i}$. Taking its $j$th power gives at every place $P$ of
the base, for $b_i\ne0$,
\[
 j\ord_P b_i+i\ord_P p\ \ge\ -j\,\mathbf 1_{P=\infty}.
\]
At finite places $\ord_Pp\le1$, so $b_i$ is a polynomial; at
infinity $\ord_\infty p=-j$, so $\deg b_i\le1-i$. Only a linear
polynomial and a constant times $w$ can occur. Thus $\dim L(D')\le3$,
and Riemann--Roch gives $g\ge j-2\ge2$.

Apply \eqref{mordell} at $(r,s)$ with $b=B$ and $\eta=B^{49}\ell$.
This bounds $\log P_*$ and hence gives
\[
 h\le (15B)^{2\cdot10^9+100}\ell+(15B)^{4\cdot10^{16}+10}.
\]

\subsection{Cubic factor: explicit covariants}

For $j=3$ write
\[
 \begin{aligned}
 J&=AR^3+bR^2S+CRS^2+ES^3,\qquad \delta=\disc(J)\ne0,\\
 Q&=(b^2-3AC)R^2+(bC-9AE)RS+(C^2-3bE)S^2,\qquad
 G=J_R Q_S-J_S Q_R .
 \end{aligned}
\]
Expansion gives $4Q^3=G^2+27\delta J^2$. Thus $x'=4Q(r,s)$,
$y'=4G(r,s)$ satisfy
\[
 (x')^3-(y')^2=m'=432\delta\mu^2\ne0.
\]
Put $U_*=\max(|x'|^3,|y'|^2,|m'|)$ and $K=T_3(210)$. If a term
vanishes, $U_*=|m'|$. Otherwise divide by the common divisor
$g=\gcd(|x'|^3,|y'|^2)\le |m'|$ and order absolute values to get
a primitive sum of positive integers. The radical of their product
is at most $|x'y'm'|\le U_*^{5/6}|m'|$. The effective rational
$abc$ inequality of \cite{aac11}, at index $10$ and
$\varepsilon=1/11$, gives
\[
 U_*/g\le K(U_*^{5/6}|m'|)^{12/11},\qquad
 U_*\le K^{11}|m'|^{23}.
\]

To recover the parameter, direct multiplication gives
$\delta R^4=L_1J+L_2Q$, where
\[
 \begin{aligned}
 L_1&=(6bCE-27AE^2-C^3)R+3E(C^2-3bE)S,\\
 L_2&=(C^2-4bE)R^2-2CERS-3E^2S^2 .
 \end{aligned}
\]
Reversing the coefficients and interchanging $R,S$ gives the
identity for $\delta S^4$. With $V_*=\|J\|_\infty$ we have
$1\le|\delta|\le54V_*^4$; at $(r,s)$ the two multipliers have
absolute values at most $46V_*^3 P_*$ and $10V_*^2P_*^2$,
respectively, in either identity. Hence
\[
 \begin{aligned}
 P_*&\le 56V_*^3\max(|\mu|,|Q(r,s)|)\\
    &\le56 V_*^3 K^{11}(23328 V_*^4|\mu|^2)^{23}.
 \end{aligned}
\]
It follows that $\log P_*\le 11\log K+B^{52}\ell$ and
$h\le B^{54}\ell+12B\log K$.

Both degree ranges contradict the size assumed for $H$. Indeed,
both coefficients of $\ell$ are at most $2^{K_0}$, and the part of
$2^{K_0}\ell$ proportional to $h$ is $h/128$. Its constant part
and each additive term above are individually smaller than $h/4$
by the bounds on $\log_2 h$ in Section~\ref{short}, using
$\log_2\log K<2^{210}$. This disposes of genus zero.

%% file: s4.tex
\section{Finite jets and a cover in genus one}\label{sec:cover}

We retain the plane curve of Section~\ref{short}, with coordinate
functions $u,v$, degree $n\le B$ and coefficient bound $\ell=\cL$.
Write $C$ for its smooth projective normalization. The marked rational
point $P$ lies over the smooth affine point $(x,Z)$, with $z=v(P)=Z\in\Z$,
$z\ge H$ and $F_u(P)\ne0$. In particular $v-z$ is a uniformizer at
$P$. The point at which we shall construct functions with prescribed
poles is different: it is a geometric point over $v=\infty$, not
necessarily rational.

We first prove the two estimates used also in the rational case.
The distinction between a whole expansion and its initial segment is
useful here. A Riemann--Roch space requires only finitely many
vanishing conditions. We can therefore bound the coefficients one
at a time, without a common denominator theorem for an infinite
algebraic power series.

\subsection{Heights of finite jets by differentiation and elimination}

For a finite coefficient list $\mathbf a$ write
$h^+(\mathbf a)=h(1:\mathbf a)$, the absolute logarithmic projective
height with a coordinate $1$ adjoined. Thus $h^+$ sums the logarithms
of the local maxima with $1$, with the usual local degree weights
divided by the field degree. We use $h^+(G)$ for a polynomial's
coefficient list and $h(\alpha)=h^+(\alpha)=h_{\rm abs}(\alpha)$
for a scalar; the unadorned $h$ without an argument retains its
meaning from Section~\ref{short}.

\begin{lemma}[Finite algebraic jets]\label{lem:finitejets}
Let $G(t,Y)$ over a number field be monic of $Y$-degree
$1\le n\le B$, separable over the rational function field, with
$\deg_tG\le B^2$. Let $\eta(t)\in\overline{\Q}[[t]]$ be any root.
For $\ell\ge1$ and $0\le k\le6B^3$ we have
\[
 h([t^k]\eta)\le
 \begin{cases}
  1000 B^{10}\ell &\text{if }h^+(G)\le 2 B^6\ell,\\
  B^{14}\ell &\text{if }h^+(G)\le B^7\ell.
 \end{cases}
\]
In particular no simplicity condition on the root of $G(0,Y)$ is
needed.
\end{lemma}

\begin{proof}
Put $D=G_Y$ and $\mathcal D_G=D\partial_t-G_t\partial_Y$. Form
polynomials by the recursion
\[
 U_0=Y,\qquad U_{j+1}=D\mathcal D_G U_j-2jU_j\mathcal D_G D,
 \qquad V_j=j!\,D^{2j}.
\]
On substituting $\eta$, the operator $\mathcal D_G$ acts as $D$
times ordinary differentiation, by the chain rule and $G(t,\eta)=0$.
Induction gives $U_j(t,\eta)=D(t,\eta)^{2j}\eta^{(j)}$:
the derivative of the factor $D^{2j}$ cancels the second term in
the recursion. Consequently the series $w=\eta^{(k)}/k!$ satisfies
$V_k(t,\eta)w=U_k(t,\eta)$.

The polynomial
\[
 R(t,T)=\operatorname{Res}_Y(G,V_kT-U_k)
\]
has $T$-degree $n$: its leading coefficient is the product of
$V_k$ at the $n$ roots of $G$, nonzero by separability in
characteristic zero. Also $R(t,w)=0$. Let $R_j(T)$ be the first
nonzero coefficient in the expansion of $R$ in $t$. Dividing this
identity by $t^j$ and taking the constant term gives
$R_j([t^k]\eta)=0$. This is the key specialization step: even if
$D(0,\eta(0))=0$, the coefficient is the root of a nonzero
polynomial obtained without dividing by that value.

Here are explicit bounds. Both $U_k$ and $V_k$ have degrees in
$Y,t$ at most $m=1+2kn$ and $d=(1+2k)B^2$, respectively, by
induction. At a place $\nu$ let $A_\nu$ be the maximum of $1$ and
all absolute values of coefficients of $G$, multiplied at the
archimedean places by $B^6+1$. Then
\[
 \max(\|U_k\|_\nu,\|V_k\|_\nu)\le A_\nu^{12k},
\]
where the norms are coefficient maxima. Indeed all partial degrees
in the recursion are at most $B^6$, since $m\le14B^4$ and
$d\le13B^5$. For coefficient bounds in powers of $A_\nu$,
differentiation increases the exponent by at most one, a product
adds at most two to the sum of the exponents (the two convolution
indices), and addition adds at most one to their maximum.
Thus $\mathcal D_G$ increases an exponent by at most six,
$D$ has exponent at most two, and $\mathcal D_G D$ at most eight.
Including the scalar $2j$ gives an increase of at most twelve in a
recursion step. The bound for $V_k$ follows directly by multiplication.
At finite places the same inequalities hold without any convolution
loss. In the first case of the lemma the weighted sum of $\log A_\nu$
is at most $4B^6\ell$, so each of $h^+(U_k),h^+(V_k)$ is at most
$300B^9\ell$; in the second case the corresponding bounds are
$3B^7\ell$ and $B^{11}\ell$.

Use the Sylvester determinant of size $s=n+m$, padding the second
polynomial if necessary (the first is monic). It has $m$ rows from
$G$ and $n$ rows from $V_kT-U_k$. Expanding and allowing at most
$s!(2(d+1))^s$ contributions per coefficient gives
\[
 h^+(R)\le s(s+1+2+d+1)+m h^+(G)
                 +n\bigl(h^+(U_k)+h^+(V_k)\bigr).
\]
Since $s\le15B^4$, the right side is at most $900B^{10}\ell$
in the first case and $B^{13}\ell$ in the second. Finally a root of
$R_j$ has height at most $h^+(R)+\log(n+1)$: apply the local root
bound with the actual leading coefficient of $R_j$ and sum using
the product formula. This proves both estimates.
\end{proof}

\subsection{An exact matrix for the pole conditions}

The projection was chosen so that
\[
 F(u,v)=c_* u^n+\sum_{j<n}q_j(v)u^j,\qquad
 c_*\in\Z\setminus\{0\},\quad \deg q_j\le n-j .
\]
Set $y=c_*u$ and
\[
 G_0(v,Y)=Y^n+\sum_{j<n}p_j(v)Y^j,\qquad
 p_j=c_*^{\,n-1-j}q_j .
\]
Then $G_0(v,y)=0$, its coefficients are integers and
$h^+(G_0)\le B^2\ell$. We work geometrically over $\overline{\Q}$.
Write $\operatorname{Tr}$ for the trace down to $\overline{\Q}(v)$,
and set
\[
 \Delta(v)=\det\bigl(\operatorname{Tr}(y^{i+j})\bigr)_{0\le i,j<n}
           =\disc_Y G_0(v,Y).
\]
This is nonzero by separability. The Sylvester determinant of
$G_0,\partial_YG_0$ gives $\Delta\in\Z[v]$, $\deg\Delta\le2B^2$,
$h^+(\Delta)\le B^4\ell$: its order is at most $2B$, its entries
have degree at most $B$ and coefficient maximum at most
$B\exp(B^2\ell)$. In particular each root $\gamma$ satisfies
$h(\gamma)\le B^5\ell$.

\begin{lemma}[Trace and jet presentation]\label{lem:rrmatrix}
For an effective divisor $D_0\le3(v)_\infty$ on $C$, the space
$L(D_0)$ consists uniquely of functions
\[
 \frac{N(v,y)}{\Delta(v)},\qquad
 N(v,Y)=\sum_{\substack{0\le i\le J\\0\le j<n}} b_{ij}v^iY^j,
 \qquad J=4B^2+8,
\]
whose coefficient vectors satisfy the homogeneous system below.
There are at most $6B^3$ columns. The rows use only series
coefficients of order at most $6B^3$ and have entries of height at
most $10 B^{18}\ell$. If $D_0$ is defined over a number field
$K_0$, the kernel has a basis over $K_0$ with every coordinate
of height at most $B^{25}\ell$.
\end{lemma}

\begin{proof}
The ordinate $y$ is integral at every finite point of the projection,
and $y/v$ is regular at infinity by the monic equation
$s^n G_0(1/s,Y/s)$, $s=1/v$. For $f\in L(D_0)$, the traces
$\operatorname{Tr}(fy^i)$ are polynomials in $v$ of degree at most
$3+i$. Indeed they have no finite pole, and
$v^{-3-i}fy^i$ is regular above infinity, as is its trace there.
Similarly $\deg\operatorname{Tr}(y^{i+j})\le i+j$. Pair the
power-basis expansion of $f$ with $1,y,\ldots,y^{n-1}$ under trace.
Cramer's rule gives denominator $\Delta$ and numerator coefficients
in $v$ of degree at most $n(n-1)+3\le J$, by summing the row
and column degree bounds in each minor. Independence of the power
basis proves uniqueness.

Write $r_q$ for the multiplicity of $D_0$ at $q$ and $e$ for the
local ramification index of $v$ there. In the completed local ring
choose $t$ with $v-\gamma=t^e$ at a finite point over $\gamma$,
or $1/v=t^e$ at infinity. This just absorbs the $e$-th root of a
unit into an initial parameter: the constant field is algebraically
closed and has characteristic zero. In either case $1\le e\le n$.
The rows, indexed by $q$ and a nonnegative integer $k$, have
the following entries in column $(i,j)$:
\begin{itemize}
\item Above each root $\gamma$ of $\Delta$, use
$[t^k](\gamma+t^e)^i y(t)^j$ for
$0\le k< e\,\ord_\gamma\Delta$.
\item At each pole of $v$, put $\eta(t)=y/v$ and use
$[t^k]t^{e(J+n-i-j)}\eta(t)^j$ for
$0\le k<e(J+n-\deg\Delta)-r_q$.
\end{itemize}
The first condition is precisely regularity of $N/\Delta$.
The second tests the numerator after multiplication by
$v^{-(J+n)}$ and allows pole order $r_q$ in the quotient.
All other points impose no condition. Thus the rows are sufficient
as well as necessary, including over singular fibres. Both cutoffs
and $n(J+1)$ are at most $6B^3$.

In the first set of rows $y(t)$ satisfies $G_0(\gamma+t^e,Y)$;
in the second, $\eta(t)$ satisfies
$t^{en}G_0(t^{-e},t^{-e}Y)$. These are monic, separable and of
$t$-degree at most $B^2$. For the finite translation the binomial
expansion bounds $h^+$ by
\[
 \log(B+1)+B\log 2+B^2\ell+B h(\gamma)\le2B^6\ell;
\]
inversion at infinity only moves coefficients. Every series used
here is defined over a number field: its conjugates over the
coefficient field are among at most $n$ formal roots, so the
degrees of the fields generated by successive initial segments
are bounded by $n$. In particular a single pole of $v$ can be
defined over a field of degree at most $n$ over $\Q$: the
infinite-place series determines the place by taking orders of
rational expressions in $v,y$, and fixing the series fixes the
place. We do not bound the degree of a common field for all rows.

By Lemma~\ref{lem:finitejets}, each ordinate coefficient needed has
height at most $B^{14}\ell$. For a row of order $k$, a local maximum
over these first $k+1$ coefficients costs at most $(k+1)B^{14}\ell$
after summation over places. Multiplying truncated series costs
at most $\log(k+1)$ per convolution at the archimedean places.
The entry height is therefore bounded by
\[
 (k+1)+i(k+1+B^5\ell)+j\bigl(k+1+(k+1)B^{14}\ell\bigr)
 \le 10 B^{18}\ell .
\]
Finally, select independent rows and pivot columns and set the free
coordinates successively equal to the standard basis vectors.
For a determinant of order $a$ with scalar entry heights at most
$U$, a bound is $\log(a!)+a^2 U$, using the product of the local
maxima with $1$ of all the entries. Cramer's rule now gives the
coordinate bound
$2(6B^3)^2(1+10 B^{18}\ell)\le B^{25}\ell$.
Although the row entries need not belong to $K_0$, the kernel is
stable over $K_0$ by its intrinsic description. Each solution with
prescribed free coordinates is unique and hence fixed over $K_0$.
\end{proof}

\subsection{A split cubic with a controlled field of definition}

\begin{proposition}\label{prop:splitframe}
Suppose $C$ has genus one and choose a pole $q$ of $v$.
There is a number field $E$ of degree at most $6B$ over $\Q$,
generated by elements of height at most $B^{75}\ell$, and there
are functions $X,W$ defined over $E$ with pole divisors $2q,3q$
such that
\[
 W^2=X(X-a)(X-b),\qquad
 X=\alpha f+\beta,\qquad f=N(v,y)/\Delta(v).
\]
Here $a,b$ are distinct nonzero algebraic integers in $E$,
$\alpha,\beta\in E$, $\alpha\ne0$, and their four heights are
at most $B^{69}\ell$. The numerator has the degree bounds of
Lemma~\ref{lem:rrmatrix} and scalar coefficient heights at most
$B^{25}\ell$.
\end{proposition}

\begin{proof}
Choose a field of definition of $q$ of degree at most $n$ as in the
preceding proof. Riemann--Roch gives $\dim L(rq)=r$ for $r\ge1$,
since a canonical divisor has degree zero. From the bases in
Lemma~\ref{lem:rrmatrix} for $r=2,3$ choose respectively functions
$f=N_2/\Delta$, $g=N_3/\Delta$ outside the preceding spaces.
Their pole orders are exactly $2,3$. Shrink the field to the field
$E_0$ generated by the coefficients of $N_2,N_3$; this retains
the degree bound and supplies generators of controlled height.

The six functions $f^3,fg,f^2,g,f,1$ have distinct pole orders
$6,5,4,3,2,0$, so they form a basis of $L(6q)$. In particular
\[
 g^2=c_0 f^3+c_1 fg+c_2 f^2+c_3 g+c_4 f+c_5,
 \qquad c_0\ne0.
\]
The coefficients belong to $E_0$ by uniqueness. To bound them,
clear $\Delta^3$ and represent multiplication by $y$ on the power
basis by its companion matrix $M$. Each term is then a product of
three matrices drawn from $N_2(v,M),N_3(v,M),\Delta I$; comparing
entries and powers of $v$ gives a linear system of rank six, since
the multiplication representation is faithful.

For clarity, at each place take $A$ to be the maximum with $1$ of
the absolute values of all coefficients of $G_0,\Delta,N_2,N_3$.
The weighted sum of $\log A$ is at most
$B^2\ell+B^4\ell+12B^3 B^{25}\ell\le B^{30}\ell$.
A coefficient of an entry in any of these triple products has
local bound $A^{3(n+1)}$ times, at archimedean places only,
\[
 n^2\bigl(n(J+1)[n(B+1)]^n\bigr)^3 .
\]
Indeed each matrix power $M^j$ uses at most $j<n$ factors of
degree at most $B$; counting all paths and all coefficient choices
bounds even the sum of the absolute coefficients of an entry.
This gives scalar heights at most $B^{49}\ell$. Solving six
independent equations as above gives $h(c_i)\le B^{54}\ell$.

Choose a common positive integer denominator $d$ for the $c_i$ with
$\log d\le 6B^{55}\ell$. For instance take the product of the
positive leading coefficients of their primitive minimal polynomials;
each logarithm is at most $[E_0:\Q]h(c_i)$ by the height formula.
Putting $V=d(2g-c_1f-c_3)$ gives
\[
 \begin{aligned}
 V^2&=A_0 f^3+A_1 f^2+A_2 f+A_3,\\
 (A_0,A_1,A_2,A_3)
 &=d^2(4c_0,4c_2+c_1^2,4c_4+2c_1c_3,4c_5+c_3^2).
 \end{aligned}
\]
The coefficients are integral, $A_0\ne0$, and the height inequalities
for products and sums give $h(A_i)\le B^{60}\ell$. For $T=A_0f$
and $W=A_0V$ this becomes
\[
 W^2=T^3+A_1 T^2+A_0 A_2 T+A_0^2 A_3.
\]
The cubic has no repeated root: if its factorization were
$(T-r)^2(T-s)$, the square of $W/(T-r)$ would be $T-s$,
yielding a function with only a simple pole at $q$, contrary to
$\dim L(q)=1$. Its roots $r,s,t$ are integral and have heights at
most $B^{68}\ell$ by the monic root bound. Adjoining them to $E_0$
costs degree at most six. In this field take
$X=T-r$, $a=s-r$, $b=t-r$, $\alpha=A_0$, $\beta=-r$.
The asserted estimates and pole orders follow.
\end{proof}

%% file: s4b.tex
\subsection{A two-radical cover through the marked point}

We now increase the genus without losing the rational point or
multiplying the degree by the number of conjugates of a pole.
These requirements pull in opposite directions: adjoining roots at
the point need not preserve rationality, whereas adjoining all
conjugate functions separately can make the degree too large.

\begin{proposition}[Marked two-radical construction]\label{prop:tworadicals}
In the genus-one situation of Proposition~\ref{prop:splitframe}, let
$z=v(P)$ at the marked integral point. There is a geometrically irreducible
$G\in\Q[V,T]$ of total degree at most $32n$, of geometric genus at least
two, with $G(z,w_0)=0$ for some $w_0\in\Q$. After normalizing one
nonzero coefficient to $1$, every coefficient has absolute logarithmic
height at most $B^{93}\cL$.
\end{proposition}

We give the proof in steps. Write $\ell=\cL$. Locally in this
construction put $k=\overline{\Q}$ and $\mathcal F=k(v,y)=k(v,u)$.
The cubic coordinates generate $\mathcal F$: $X$ has degree two
and $W$ has odd pole order at its unique pole, so $W\notin k(X)$.
First arrange
\[
             X(P)\bigl(X(P)-a\bigr)\ne0 .
\]
If $X(P)=a$ interchange $a,b$; if $X(P)=0$ replace $(X,a,b)$ by
$(X-a,b-a,-a)$. The equation $W^2=X(X-a)(X-b)$ is preserved in the
new notation, as is $X=\alpha f+\beta$ after changing the constant
term if necessary. Each of $a,b,\alpha,\beta$ now has height at most
$B^{70}\ell$. This also deals with $W(P)=0$; we do not discard such
points.

Work in $k((\tau))$ with $\tau=v-z$ at $P$. The plane coordinates
have rational power series here by the implicit equation, and $X,W$
are regular there since their only pole $q$ is a pole of $v$. Their
expansions are over $E$; a rational expression regular at the point
can be expanded by Laurent division even when its displayed denominator
vanishes. Now use $r,s$ for two new functions, defined by
\begin{equation}\label{eq:markedroots}
         r^2=aX,\qquad s^2=r-a.
\end{equation}
At $\tau=0$ choose roots $r_0,s_0$ in this order. Neither is zero,
since $r_0=a$ would give $X(P)=a$. With these constant terms both
series are uniquely determined, each new coefficient being obtained
by division by twice the corresponding constant term. Thus
\[
     r,s\in K[[\tau]],\qquad K=E(r_0,s_0),\qquad D=[K:\Q]\le24B .
\]
For every embedding $\sigma:K\hookrightarrow k$, apply $\sigma$
coefficientwise, denoting the resulting data by $r_\sigma,s_\sigma,
X_\sigma,a_\sigma,\ldots$. The pole $q_\sigma$ of $X_\sigma$ is
unambiguous: any extension of $\sigma$ to $k$ transports the original
pole to the unique pole of that function. The absolute Galois group
acts on $k((\tau))$, fixing $v,y$ and preserving $\mathcal F$ as a field.
On series over the normal closure $K^*$ of $K$ the action factors
through $\Gamma=\Gal(K^*/\Q)$.

\begin{lemma}[Bounded geometric degree]\label{lem:boundedcover}
Choose a set $I$ of embeddings containing exactly one representative
for each distinct $q_\sigma$. Put
\[
 \mathcal Z=\mathcal F(r_\sigma:\sigma),\qquad
 \eta=\prod_{\sigma\in I}s_\sigma,\qquad
 \Omega=\mathcal Z(\gamma\eta:\gamma\in\Gamma).
\]
Then $\Omega$ is stable under the coefficientwise Galois action,
$[\mathcal Z:\mathcal F]\le4$, $[\Omega:\mathcal Z]\le8$, and $g(\Omega)\ge2$.
\end{lemma}

\begin{proof}
We record the two geometric facts responsible for the bounds.
For a nontrivial quadratic extension $L'=L(t)$, $t^2=b_0$, put
$J=\lfloor\operatorname{div}(b_0)/2\rfloor$ coefficientwise.
For every divisor $A$ downstairs, the two eigenspaces of conjugation give
\[
  L_{L'}(\pi^*A)=L_L(A)\oplus t L_L(A+J).
\]
Indeed the inequalities for the second summand, divided by the
ramification index, are
$\ord_R(d)+A_R+\ord_R(b_0)/2\ge0$ for $td$; taking the floor is
valid also at negative odd orders. Taking dimensions for $\deg A$
large and using $\deg\pi^*A=2\deg A$ gives
\[
  g(L')=2g(L)-1-\deg J,\qquad
  -2\deg J=\#\{R:\ord_R(b_0)\text{ odd}\}.
\]
In particular an odd order raises genus one to at least two.
At an even order the index is one. To see this, rescale $t$ locally
so $t^2$ is a unit. If the index is $e$, the orders of the two terms
of $c+dt$ are multiples of $e$. If cancellation occurs, $c-dt$ has
the common order, since the residue characteristic is zero. The norm
is downstairs, so the order of the sum is still divisible by $e$.
An upstairs uniformizer now forces $e=1$.

Second, in any geometric genus-one field the square roots of
\emph{all} nonzero functions of even divisor lie in one extension
of degree at most four. Choose a place $O$ and a split cubic
$Y'^2=X'(X'-a')(X'-b')$ with double pole of $X'$ at $O$.
For this qualitative assertion the usual construction suffices:
functions of pole orders $2,3$ exist by Riemann--Roch, and the
relation in $L(6O)$ gives a cubic after completing the square and
rescaling. These functions generate, since the first has degree two
and the second has odd pole order. A repeated root would give a
rational field by division by the repeated linear factor.
For $\operatorname{div}(d)=2A$, take $0\ne t\in L(A+O)$, which
has dimension one. Then $dt^2\in L(2O)=\langle1,X'\rangle$.
If nonconstant it is a scalar multiple of $X'-c'$ with a double
zero. This requires $c'\in\{0,a',b'\}$: at any other value the cubic
has two distinct points above $c'$. Thus the only representatives
needed are $1,X',X'-a',X'-b'$, since constants are squares.
The first two nonconstant square roots suffice to recover the third
using $Y'$.

Apply this fact first to $\mathcal F$. The divisor of $X_\sigma$ has a
double zero at the point with abscissa zero and a double pole at
$q_\sigma$. Thus $[\mathcal Z:\mathcal F]\le4$. In a tower adjoining these first
roots the radicands retain even orders by pullback, so $g(\mathcal Z)=1$
and every index over $\mathcal F$ is one. Hence $r_\sigma$ has simple poles
precisely above $q_\sigma$. Its translate $r_\sigma-a_\sigma$
has the same poles and only even zeros, by
\[
 (r_\sigma-a_\sigma)(r_\sigma+a_\sigma)
       =a_\sigma(X_\sigma-a_\sigma).
\]
Indeed the other factor is a unit at a zero of the first, and
$X_\sigma-a_\sigma$ has a double zero on the cubic.

Consequently the odd orders of $\eta^2$ on $\mathcal Z$ occur precisely above
the nonempty set of distinct $q_\sigma$. Taking one label per pole
prevents cancellation of this parity. All $(\gamma\eta)^2$ have the
same odd locus: Galois conjugation permutes the poles, though it
need not preserve the chosen representatives. Thus $\mathcal Z(\eta)$
has genus at least two, and every product $\eta\,\gamma\eta$ is
a square root of a function on $\mathcal Z$ with even divisor. Applying the
degree-four assertion again, now to $\mathcal Z$, puts all $\gamma\eta$
in the compositum of that extension and $\mathcal Z(\eta)$. This gives
$[\Omega:\mathcal Z]\le8$. Further quadratic steps cannot lower the genus,
and the two generating families are stable under conjugation.
\end{proof}

\subsection{Specialization without excluding discriminant zeros}

We need two different estimates for $X$. At the marked point we
can bound a denominator but not the size of $X(P)$; at small sample
points we can bound both. The following monic relation supplies both
estimates, even in a fibre where $\Delta$ vanishes:
\begin{equation}\label{eq:marknorm}
 f^n+\sum_{j<n}p^*_j(v) f^j=0,\qquad p^*_j\in E[V],\quad
 \deg p^*_j\le B^5,\quad h([V^i]p^*_j)\le B^{60}\ell .
\end{equation}
Indeed $f$ has no poles over the affine $v$-line, hence is integral
over $k[v]$. In the power basis of $y$, write $C_y$ for multiplication
by $y$. Then $M_1=N(v,C_y)$ is multiplication by $\Delta f$.
The characteristic polynomial of multiplication by $f$ has coefficients
in $k[v]$: they are integral over $k[v]$ and lie in $k(v)$.
Consequently $[T^j]\det(T-M_1)=\Delta^{n-j}p^*_j$ with exact
division in $E[v]$ by polynomial division.

Here are details of the height estimate. For a polynomial or a list
of entries use the local maximum of all coefficients and $1$, so its
summed logarithm is the affine height $h^+$. The entries of $C_y$
have degree $\le B$ and are integral with coefficient logs
$\le B^2\ell$. By Lemma~\ref{lem:rrmatrix}, $N$ has degree
$\le4B^2+8$ in $v$, degree $<n$ in $y$, and individual coefficient
heights $\le B^{25}\ell$. Each entry of $M_1$ therefore has degree
$\le B^4$ and coefficient heights $\le B^{40}\ell$. In detail,
take the product of the coefficient maxima for $N$ and $n$ copies
of the maximum for $C_y$. With $N_j=[Y^j]N$, at infinity the expansion of
$\sum_{j<n}N_j(v)C_y^j$ costs at most the additional factor
$n(4B^2+9)(n(B+1))^n$. The summed cost is bounded by
\[
 n(4B^2+9)B^{25}\ell+nB^2\ell+
        \log\bigl(n(4B^2+9)(n(B+1))^n\bigr)< B^{40}\ell.
\]
For the determinant the degree in $v$ is at most $nB^4\le B^5$.
The summed logarithm of the coefficient maximum is at most
\[
 n\cdot n^2(B^4+1)B^{40}\ell+\log(n!)+n\log(B^4+2)
       \le B^{53}\ell .
\]
To divide a nonzero univariate product $A_1A_2$ of degree $\le d$,
one has for each coefficient $c_2$ of $A_2$
\[
 h(c_2)\le h^+(A_1A_2)+d\log2+\log(d+1)+h(\operatorname{lc} A_1).
\]
Indeed the local bound for $\operatorname{lc}(A_1)c_2$ follows at
finite places from multiplicativity of the Gauss norm. At infinity,
bound each coefficient of $A_2$ by $2^d$ times its Mahler measure;
the latter is multiplicative, dominates the absolute leading
coefficient and is bounded by the sum of absolute coefficients.
The zero product with $A_1\ne0$ is immediate. Applying this with
$A_1=\Delta^{n-j}$, whose leading coefficient has height at most
$nB^{40}\ell$, proves \eqref{eq:marknorm}.

An algebraic number of degree $d$ and height $h_0$ has an ordinary
positive integer denominator $\le e^{dh_0}$ making it integral, and
every conjugate has modulus $\le e^{dh_0}$, by the primitive minimal
polynomial formula for height. Put $U=B^{72}\ell$. The coefficients
in \eqref{eq:marknorm} have a \emph{common} denominator of log at
most $U$, since $n(B^5+1)\cdot24B\cdot B^{60}\ell\le U$.
Each of $\alpha,\beta$ separately has such a denominator too. At
any integral $v$ the first denominator makes $f$ integral, by scaling
the monic equation. The product $d_0$ of the three denominators
therefore satisfies
\[
             \log d_0\le3U,\qquad d_0 X(P)\text{ is integral}.
\]
These conclusions hold also for conjugate equations.

\subsection{A small basis for the varying field of constants}

The field $K$ depends on $P$. Its degree bound alone would not
control the height of the descent. We show that $K$ has a
$\Q$-basis of algebraic integers whose conjugates all have modulus
$\le\exp(B^{82}\ell)$. We do not require a basis of the ring of
integers.

For the arithmetic argument only, replace the values
$(X(P),W(P),a,b,r_0,s_0)$ by
\[
 (\widetilde X,\widetilde W,\widetilde a,\widetilde b,
       \widetilde r,\widetilde s)
 =(d_0^2 X(P),d_0^3 W(P),d_0^2 a,d_0^2 b,d_0^2 r_0,d_0s_0).
\]
The cubic and both radical equations still hold and the fields
generated at each step are unchanged. All six values are integral:
use the previous denominator bound and integrality of $a,b$, then
the three square equations. The conjugates of
$\widetilde a,\widetilde b$ have log-plus at most $8U$.

Outside primes dividing
$2\widetilde a\widetilde b(\widetilde a-\widetilde b)$ the three
cubic factors have unit differences. Thus $\widetilde X$ and
$\widetilde X-\widetilde a$, both nonzero, have even orders.
Indeed any nonunit among them must account for the full valuation
of the square; if $\widetilde X=\widetilde b$ both are units.
In particular the first radicand has even order there. In
$E(\widetilde r)$ use
\[
 (\widetilde r-\widetilde a)(\widetilde r+\widetilde a)
       =\widetilde a(\widetilde X-\widetilde a).
\]
The right side has even order and the factors have unit difference,
so the second radicand also has even order. In either base field
the ideal of bad primes, taken without multiplicity, has log norm
at most $24B(24U+2\log2)\le B^{74}\ell$.

We give the lattice estimate that uses this parity. Suppose a
number field $L$ of degree $m$ has a $\Q$-basis of integral elements
bounded under all embeddings by $e^A$. For an integral radicand
$b_0\ne0$, write $(b_0)=\mathfrak j^2\mathfrak r$ with
$\mathfrak r$ squarefree. The lattice of $\mathfrak j^{-1}$ in
real and complex coordinates has covolume at most
$m!\exp(mA)/\mathrm N\mathfrak j$: the given basis spans a
sublattice of the integer ring and its determinant has this bound
before division by $\mathrm N\mathfrak j$. Scale the coordinates at
each embedding $\rho$ by $|\rho b_0|^{1/2}$, counting a complex pair
as two real coordinates. The resulting covolume is at most
\[
              V_0=m!\exp(mA)\sqrt{\mathrm N\mathfrak r}.
\]
Minkowski's convex body theorem applied to the box of half-side
$2V_0^{1/m}$ gives $0\ne d\in\mathfrak j^{-1}$ satisfying
$|\rho d|\sqrt{|\rho b_0|}\le3V_0^{1/m}$ for every embedding.
Now $d\sqrt{b_0}$ is integral since its square is. If the extension
is nontrivial, append to the given basis its products by this
element; otherwise keep the basis. The new log bound is at most
\[
              2A+\log(3m)+\frac{\log\mathrm N\mathfrak r}{2m}.
\]

To start, monomials of length at most $[E:\Q]-1$ in the generators
of Proposition~\ref{prop:splitframe} span $E$: whenever the span
stops growing it is stable under multiplication by every generator.
Select a basis and clear each element by its own minimal-polynomial
denominator. The resulting log bound is at most
$2(6B)^2 B^{75}\ell\le B^{80}\ell$. Applying the lattice estimate
twice with $m\le24B$ and $\log\mathrm N\mathfrak r\le B^{74}\ell$
gives the asserted $B^{82}\ell$ bound for $K$.
Finally, products of one basis element from each embedded copy of
$K$ span $K^*$: their span is a finite-dimensional domain containing
all the copies. Select a basis $\mathcal B$ of such products.
Its elements are integral and their conjugates have log-plus at most
$D B^{82}\ell\le24 B^{83}\ell$, independently of $z$.

\subsection{Rational descent with the exact degree}

Return to the unscaled functions. Set
$\nu=[\Omega:k(v)]\le32n$ and $A=(v)_\infty$ on $\Omega$.
For each
\[
    g\in\{y\}\cup\{r_\sigma:\sigma\}\cup\{\gamma\eta:\gamma\in\Gamma\},
    \qquad b_1\in\mathcal B,
\]
form the functions
\[
             w_{b_1,g}=\sum_{\gamma\in\Gamma}\gamma(b_1 g).
\]
These are rational power series at the mark and belong to $\Omega$.
For fixed $g$, the matrix $(\gamma b_1)_{\gamma,b_1}$ is invertible
by nondegeneracy of the trace pairing. Thus the $k$-span of the
traces contains $g$, and collectively they generate $\Omega$ over
$k(v)$. The action here is on series coefficients; one must conjugate
the function as well as the multiplier.

All the traces lie in $L_\Omega(A)$. Indeed, the total-degree
condition $\deg p_j\le n-j$ in the monic relation for $y$ forces
its pole order to be at most that of $v$, since otherwise the
leading term alone would have lowest order. On $\mathcal Z$ each $r_\sigma$
has simple poles only over $q_\sigma$, where $v$ has a pole.
For each $\gamma\eta$ its square has at most simple poles on $\mathcal Z$,
again only over these poles of $v$, because its labels have distinct
poles. Pulling back these inequalities to $\Omega$ and dividing
orders by two for the last family proves the assertion.

Fix one embedding of $\Omega$ over $k(v)$ into an algebraic closure.
For each of the other $\nu-1$ embeddings retain a trace separating
it from the fixed one. We can combine these traces with integer
weights in $\{1,\ldots,\nu\}$ to give one $w$ still separating the
fixed embedding from all the others. Indeed, assign the weights
successively, preserving each separation as soon as at least one
distinguishing term has appeared. Each difference forbids at most
one value of the next weight. Separability now gives
$k(v,w)=\Omega$, since exactly one embedding fixes the chosen image
of $w$. Also $w\in L_\Omega(A)$ and $w\in\Q[[\tau]]$.

Let $G(V,T)$ generate the prime ideal of relations of $v,w$ over
$k$, normalized at one nonzero coefficient. Since both series are
rational, every automorphism of $k/\Q$ preserves the ideal and fixes
this normalized generator. Thus $G$ is rational, geometrically
irreducible, and $G(z,w_0)=0$ for the rational constant term $w_0$ of
$w$. The equality $\deg_TG=\nu$ follows by generation. In fact
$\deg G=\nu$. If $\delta=\deg G$, take $c_1\in\Q$ with
$G_\delta(1,-c_1)\ne0$ for the highest homogeneous part of $G$.
Then $w'=w+c_1v$ cannot be constant, since the resulting linear
relation would contradict the choice of $c_1$.
The invertible substitution $G(V,T-c_1V)$ preserves irreducibility
and gives degree $\delta$ in $V$. By Gauss's lemma
\[
            \delta=[\Omega:k(w')]=\deg(w')_\infty
                    \le\deg A=\nu .
\]
Together with $\deg_TG=\nu$ this is the desired equality.

\subsection{One sample per fibre}

For each integer $0\le m\le\nu^2$, choose a place of $\Omega$
above $v=m$. It exists since $v-m$ has a pole and its divisor
has degree zero. Denote residues there by a subscript $m$.
All the functions used to form $w$ are regular at this place.

By \eqref{eq:marknorm}, $h(f_{\sigma,m})\le 2U$:
the coefficient denominators have common log bound $U$, and
at every archimedean embedding the monic root estimate gives
log-plus at most
\[
  24B\cdot B^{60}\ell+\log(2(B^5+1))+B^5\log(m+2)\le U .
\]
Here $f_\sigma$ is obtained by conjugating the formula for $f$.
The same argument using $G_0$ applies to $y_m$. Thus, putting
$Y_*=B^{73}\ell$, we have
\[
      h(y_m),\ h(a_\sigma),\ h(X_{\sigma,m})\le Y_*,
      \qquad h(r_{\sigma,m})\le Y_* ,
\]
using first the affine expression for $X$ and then its radical
equation. In particular $h(r_{\sigma,m}-a_\sigma)\le3Y_*$.

Take a common number field for the finitely many sample values and
basis elements. At each place bound all the conjugate products
$(\gamma\eta)_m$ by the product of the local maxima with $1$ of
$r_{\sigma,m}-a_\sigma$ over all $\sigma$, using their square
equations. This uses each label at most once. Multiply this bound
by the analogous maxima for $y_m$ and all $r_{\sigma,m}$, and at
infinity also by $\exp(24B^{83}\ell)$ for the basis. This gives
one local majorant for \emph{every} summand in every trace.
Its summed logarithm is at most
\[
       24B^{83}\ell+(1+5D)Y_*\le B^{84}\ell .
\]
The trace costs an additional $\log|\Gamma|\le\log(D!)\le B^4$
only at infinity; the weighted sum adds at most $2\log(\nu+1)$.
Hence $h(w_m)\le B^{86}\ell$ and $h(1:m:w_m)\le B^{88}\ell$.
The factorial degree of the normal closure never multiplies the
logarithmic height estimate.

Evaluate all monomials of total degree at most $\nu$ on the
$\nu^2+1$ pairs $(m,w_m)$. The kernel is exactly the coefficient
line of $G$: any relation on the samples gives a function in
$L_\Omega(\nu A)$ with more than $\deg(\nu A)=\nu^2$ distinct
zeros, so vanishes identically. The equality $\deg G=\nu$ then
forces a scalar multiple. This argument requires neither unramified
fibres nor smooth image points.

There are $b_*=\binom{\nu+2}{2}\le(\nu+1)^2\le B^3$ columns.
Select $b_*-1$ independent rows. The signed maximal minors give
a coefficient vector, and each normalized coefficient is a ratio
of two such minors with nonzero denominator. At every place bound
both minors by the product of the row maxima, with an additional
factor $b_*!$ at infinity only. The product formula bounds the
height of each ratio by
\[
     \log(b_* !)+b_*\nu B^{88}\ell\le B^{93}\ell.
\]
This proves Proposition~\ref{prop:tworadicals}.

\subsection{Conclusion of the height reduction}

Apply the Project~11 plane-curve theorem over $\Q$ to this
normalized equation, with degree bound $32B$ and coefficient
height bound $B^{93}\ell$. The geometric field is $\Omega$,
generated by $v,w$, with $v$ transcendental and genus at least
two by Lemma~\ref{lem:boundedcover}. Since $z\ge H$, we obtain
\[
 h=\log H\le h(z)\le
 (480B)^{2\cdot10^9}(1+B^{93}\cL)+(480B)^{4\cdot10^{16}}.
\]
Together with the preceding cases this gives the common bound
\[
 h\le 2^{K_0}\cL+(24000B)^{4\cdot10^{16}}
          +(15B)^{4\cdot10^{16}+10}+12B\log T_3(210).
\]
Indeed $1+B^{93}\cL\le B^{252}\cL$.
The first term is at most $2^{K_0+780}+h/128$ by the definition
of $\cL$ and $32 B_s^4c\,2^{K_0}=1/128$. The four constant terms
are each at most $2^{2^{215}}$, since $24000B\le2^{213}$ and
$\log T_3(210)=2^{2^{210}}\log2$. Their sum plus $h/128$
is strictly less than $h$ for $h\ge2^{2^{216}-1}$. This
contradiction proves Proposition~\ref{shortprop}.

%% file: s5.tex
\section{Arithmetic data and one prime}\label{prime}
The prime used in all three steps must be chosen only once. In particular,
we cannot choose auxiliary divisors after seeing a component in characteristic
$p$. We prepare a shift and a nonsingular Hankel matrix over $\Z$ that will
work for every such component of bounded degree in the second coordinate.

\subsection{Pair divisors}
Reverse the window so $Y_4=H$, using convexity. The identity
\[Y_i^2=(1-i/4)Y_0^2+(i/4)H^2-i(4-i)\]
gives $Y_i\ge H/3$ for $i=1,\ldots,4$. If $Y_0=0$, then $H$ is even and $(H/2)^2-Y_1^2=3$, impossible at this height. Let $x=(T,S)$, $r=\log Y_0/h$ and $w_z=\log\max(1,|z|)/h$. Then $0\le r\le1$, $w_T=2r$, $w_S\le 2$ by $4S=H^2-T-16$.

Assign each prime dividing $\prod_i Y_i$ to the unordered pair $\nu$ of indices with the two largest root valuations, breaking ties by index. For each $i\in\nu$ include that prime to its full valuation in $Y_i$ in the integer $d_{\nu i}$. Take empty products equal to one. The products $u_\nu=\prod_{i\in\nu}d_{\nu i}$ are coprime across distinct pairs. Within a pair the two factors need not be coprime. Write
\[
 M_i(x)=T+iS+i^2=Y_i^2,\qquad Y_i=d_{\nu i}h_{\nu i}\quad(i\in\nu).
\]
If the third largest valuation is $v$, taking the determinant of the
columns $1,t,Y_t^2$ at the top three indices $i,j,l$ shows that the
prime to the power $2v$ divides
$|(j-i)(l-i)(l-j)|\in\{2,6,12,16\}$. Thus only the prime 2 can
contribute to the three omitted valuations, and their sum is at most six.
Consequently
\[
 4+r-12/h\le\sum_\nu w_{u_\nu}\le5,
\]
where $4\log 3+6\log 2<12$. By Proposition~\ref{shortprop} we have
$T\ne4$. Factoring $H^2-4Y_1^2=12-3T\ne0$ gives $T\ge H/4$.
If $|S|<H/4$, then $Y_0>H/2$ and
$|Y_1^2-Y_0^2|=|S+1|<H/2$, forcing $S=-1$. But then
$Y_2^2-Y_0^2=2$, which is impossible.

\subsection{A shift in the first coordinate}
Fix $D=3002700430423764826139892154305384059<M/4$.
Section~\ref{nef} will explain why a bound on the degree in $S$ alone
suffices. Put $n'=24M$, $d'=4M$ and $E=\exp(4ch)$. We claim that
for some $1\le i\le n'$,
\[
 t_0=T-i>H^{8/9},\qquad
 t_0\nmid P(S)\quad
 (0\ne P\in\Z[Y],\ \deg P\le 2D,\ \|P\|_\infty\le E),
\]
where the norm is the largest absolute coefficient. The size inequality
holds for every shift, since $T\ge H/4$ and $8n'\le h$.
Otherwise choose an offending polynomial $P_i$ at each shift. Impose
\[
 Q(i,Y)=P_i(Y)U_i(Y),\qquad
 \deg_X Q,\deg_Y Q\le d',\qquad \deg U_i\le d'-2D .
\]
These are linear equations in a rectangular array of coefficients for
$Q$ and the coefficients of the $U_i$. The numbers of rows and columns are
\[
 r'=n'(d'+1),\qquad s'=(d'+1)^2+n'(d'-2D+1).
\]
Here $s'-r'=(4M+1)^2-48MD>0$, and the entries have absolute value
at most $\max((n')^{d'},E)$. Take a maximal nonsingular minor and one
more column, using the signed maximal minors of this enlarged block for
a kernel vector. This works on all rows by maximal rank; at rank zero
take a coordinate vector. The resulting nonzero integral solution has
$Q\ne0$, since $Q=0$ would force all $U_i=0$. By the determinant expansion,
\[
 \log\|Q\|_\infty\le r'(\log s'+d'\log n'+4ch)
 \le L:=B_s^4(1+4ch),
\]
using $r'(s'+d'n')\le B_s^4$.

Now every $T-i$ divides $Z=Q(T,S)$. In fact the product of $n'$
consecutive factors divides $(n'-1)!\,Z$: induct on the length, use the
two intervals omitting respectively the first and last factor, multiply
each divisibility by its missing endpoint, and subtract. If $Z\ne0$, then
\[
 \tfrac89 n'h-\binom{n'}2\log n'
 \le \log |Z|\le 16Mh+L+2\log(d'+1).
\]
This is impossible: $\binom{n'}2\log n'\le h$, $2\log(d'+1)\le h$
and $L\le2h$. Thus $Q(T,S)=0$, contradicting
Proposition~\ref{shortprop} since $\deg Q\le2d'=8M$.

\subsection{Univariate moments}
We give a finite Fourier argument for the simultaneous approximation
needed here. It avoids any lattice transference theorem.

\begin{lemma}[Simultaneous approximation on a cyclic group]\label{lem:cyclic}
Let $l,t,s$ be positive integers and $z\in\Z^l$. Suppose that
$t\mid b\cdot z$ and $\|b\|_\infty\le 2s$ imply $b=0$ for $b\in\Z^l$.
For any $a\in\Z^l$ there are $u\in\Z$, $w\in\Z^l$ with
\[
 \|uz+tw-a\|_\infty\le 4lt/s.
\]
\end{lemma}
\begin{proof}
Put $\chi(v)=\exp(2\pi\mathrm i v/t)$ and
$W(v)=\sum_{j=0}^{2s}c_j\chi(jv)$, where $c_j=\min(j+1,2s-j)$.
The coefficients of $(1-\chi(v))W(v)$ are
$b_j=c_j-c_{j-1}$ in the same index range, since $c_{2s}=0$ and
we set $c_{-1}=0$. We have $\sum b_j^2\le3s$ and $\sum c_j^2\ge s^3/8$.
Write $v_i=uz_i-a_i$.
In the mean of $\prod_i|W(v_i)|^2$ over $u\bmod t$, only terms
with identical multi-indices survive: their difference has sup norm
at most $2s$, so this follows by character orthogonality and the
hypothesis. The mean is $(\sum c_j^2)^l$. Inserting the factor
$|1-\chi(v_i)|^2$ replaces one $\sum c_j^2$ by $\sum b_j^2$.
Summing over $i$ and taking a weighted average therefore gives some
$u$ with $\sum_i |1-\chi(v_i)|^2\le24l/s^2$.
For the centered representative $v_i^*$ we have
$4|v_i^*|/t\le |1-\chi(v_i)|$ by concavity of sine on $[0,\pi/2]$.
This proves the asserted bound.
\end{proof}

Apply the lemma to $t=t_0$, $y=S$, $l=2D+1$ and
$z=(1,y,\ldots,y^{2D})$ with $s=\lfloor E/2\rfloor$.
The shift condition gives the hypothesis and also $E<t$ by considering
the constant polynomial $t$. Thus $1\le s<t$ and $E\le4s$. Put
$\rho=4lt/s$. For each coordinate $j$ take target
$(\lfloor(l+1)\rho\rfloor+1)e_j$. The resulting vectors in
$\Z z+t\Z^l$ form the rows of a strictly diagonally dominant matrix,
hence are independent. Their entries have absolute value at most
$(l+2)\rho+1\le l^l t/E$, since $4(4l(l+2)+1)\le l^l$ for this $l$.

The polynomial $\det(v_{i+j})_{0\le i,j\le D}$ is nonzero since setting $v_D=1$ and all other entries zero gives an anti-diagonal permutation matrix. After the independent change of variables it is still nonzero and has degree $D+1$. By univariate interpolation in succession there is a combination of the independent vectors with coefficients in $\{0,\ldots,D+1\}$ giving a nonzero determinant $\Delta$. Therefore one obtains integers
\[
 v_j=u y^j+t w_j\quad(0\le j\le2D),\qquad
 0\le u<t,\quad |v_j|\le t\exp(-2ch),\quad |w_j|\le1+|y|^j,
\]
after reducing $u$ modulo $t$ and adjusting $w_j$ accordingly. Indeed
the sup norm is at most $l^{l+1}(D+1)t/E$, and
\[
 \log(l^{l+1}(D+1))\le(2D+2)(2D+1)+D+1\le 2^{250}<2ch .
\]
The prime will be chosen to preserve $\Delta\ne0$.

\subsection{Integer prime vanishing}
We use the integer prime vanishing criterion
(\texttt{cardConditionArithmetic\_2} in \cite{aac11}).
Here $a$ bounds the numbers of labels, equations and divisor positions;
$M$ denotes an exclusion integer only in this statement.
For finite index sets $\iota,\kappa,\phi$ each of cardinality at most $a$,
$0<a\le k$, $0<n\le k$, $s\le k$, put $J_0=Q=F(a,s,n,k)$.
Take real $J\ge J_0$, integers $z_l$ for $l\in\iota$, integral
polynomials $\rho_i$ for $i\in\kappa$, $u_{jf}$ for $0\le j<s$ and
$f\in\phi$, natural exponents $g_{jf}$ and real weights
$\tau_l,\gamma_j$. Write $\lambda(b)=\log\max(1,|b|)$.
The hypotheses are:
\par\smallskip\noindent$\bullet$ For all $l$, $\lambda(z_l)\le\tau_lJ$ and $\tau_l\le1/4$.
\par\smallskip\noindent$\bullet$ Every $\rho_i$ has degree at most $k$, every coefficient $b$ satisfies $Q\lambda(b)\le J$, and $\rho_i(z)=0$.
\par\smallskip\noindent$\bullet$ For each $0\le j<s$, every $u_{jf}$ satisfies the same degree and coefficient bounds, $g_{jf}\le k$, $u_{jf}(z)>0$ and $\lambda(u_{jf}(z))\le J/4$. The values at each fixed $j$ are pairwise coprime as $f$ varies. The inequalities are $0\le\gamma_j$ and $\gamma_j+1/k\le\sum_f g_{jf}\lambda(u_{jf}(z))/J$.
\par\smallskip\noindent$\bullet$ $M\ne0$ and $\lambda(M)\le kJ$.

Then there is one prime $p>k$ not dividing $M$ such that every member
of the depth-$s$ null space defined below vanishes at the Witt evaluation
of $z$. For $s=3$, $n=22$, the constant in this criterion is
\[
\begin{aligned}
k'&=1000k^8,\quad c'=126a,\quad d=c'n,\qquad Z=2k'+2,\\
U&=Z^{26d+50},\qquad E=Z^{24},\\
v&=2\left\lfloor\sqrt{\lfloor\log_2(6d)\rfloor+1}\right\rfloor+3,\\
W&=4\cdot2^{c'(\lfloor\log_2 n\rfloor+2)n^2v^2}
       (128n^3v^2d^4E^4)^d,\\
m&=(U+1)W^2,\\
L&=\left((100m^3)^{200}3^{100n^2}\right)^{530(84n+94+2000)},\\
F(a,3,n,k)&=\left(10^4k^8\left((L+1)U+1\right)\right)^2.
\end{aligned}
\]
Here $126=(4s+2)(2s+3)$, $26d+50=(4s+14)d+10(s+2)$,
$24=4s+12$, and $\max(n,10,2000)=2000$.

\subsection{The spaces in the criterion}
Work over $\overline{\F}_p$ with Witt vectors of length $n$ and put
$P=p^{n-1}$. The ambient scalar polynomial ring has slot variables
$Z_{lj}$, $0\le j<n$. A monomial of exponent array $I$ has normalized
degree $\sum_{lj}p^jI_{lj}/P$, and its $\tau$-weight inserts
the factor $\tau_l$ into each summand. Bounds on polynomials apply
monomial by monomial. Write $\cD_u$ for the space of normalized
degree at most $u$. Evaluate $\rho_i$ by Witt operations to get vectors
$r_i$. The discrepancy space $\cA$ is the span of the products of their
slots whose degree \emph{before} substitution, with each discrepancy slot
$j$ assigned degree $p^j/P$, lies in $[1,k]$. In particular
$r_{i0}^P\in\cA$. It need not be an ideal.

The scalar representative of an integral polynomial $u$ in the
criterion is $u(Z_0^P)$, with coefficients reduced modulo $p$ and
ordinary operations on powered base slots. We call such coordinates
ordinary. At the evaluation given by the integer homomorphism to Witt
vectors, the base slots reduce modulo $p$ and their $P$th powers have
the same values.

Start with the zero space. At step $j+1$ add to the previous space
$N_j$ the subspace of $F\in\cD_k$ of $\tau$-weight at most
$\gamma_j$ satisfying, separately for every $f$,
\[
 F\in\big(\langle U_{jf}\rangle+\cA+N_j\big)\cD_k,\qquad
 U_{jf}=u_{jf}(Z_0^P)^{g_{jf}}.
\]
Products of spaces mean linear spans of products. In particular, a
multiplier must obey its own degree bound. We use $N_0$ also for a
numerical exponent below; the initial space will always be written
as $0$.

\subsection{The three tests}
Take $n=22$, $s=3$, $A=2^{200}$, $\sigma=0.801880$ and
$b=\lfloor\sigma A\rfloor-24$. The labels are
\[
 T,S,t_0,u;\quad Y_i;\quad d_{\nu i},h_{\nu i}\ (i\in\nu);
 \quad v_j,w_j\ (0\le j\le2D).
\]
There are $51+4D$ labels and $27+2D$ equations: the shift, the five
square equations, the twenty factorizations of roots, and the
$2D+1$ moment equations. We retain the convenient common upper bound
$a=71+4D$. The subscripted moment quotients $w_j$ do not denote costs.

Set $M_1=8(D+2)^2$ and $J=16M_1h$. Take $\tau_z=w_zh/J$.
We measure cost in units of $h/J$, so each label contributes its
normalized degree times $w_z$ and a cap $C'$ means $\gamma=C'h/J$.
Use the exclusion integer
\[
 TS t_0\Delta\prod_i Y_i\ne0 .
\]
Its log absolute value is at most
$(12+3(D+1))h+\log((D+1)!)<kJ$, by expanding the determinant.
All label weights $w_z$ are at most $4M_1$ by the moment estimates,
so $\tau_z\le1/4$. The equation degrees are at most $2D+1$ and
the log-plus of every coefficient is at most $\log(24M)<16M_1$.
Thus $h>F_{\rm AAC}:=F(71+4D,3,22,k)$, verified in
Section~\ref{last}, suffices for both the threshold and coefficient
conditions.

Use ten positions, padding the last two tests by units.
\begin{enumerate}
\item Take the ten pair divisors $u_\nu$, each to exponent $b$.
The cap is $b\sum_\nu w_{u_\nu}-1$.
\item Use $t_0$ to exponent $g_0=N_0-2R^2+1$, where
\[
 N_0=R^4/c,\quad w=\log(t_0)/h,\quad
 \text{cap}=N_0(w-c)+4R^2 .
\]
Since $8/9<w\le2$, the difference between $g_0w$ and this cap
is at least $R^4-10R^2>1$.
\item Choose the sign of $TS$ giving positive value. Use this divisor
to exponent $K=R^{80}/c$ with cap $K(w_T+w_S)-1$.
\end{enumerate}
All caps are nonnegative, all exponents are below $k$, and the
positive divisor values have log at most $4h\le J/4$.
The pair products are coprime across positions by construction.
One unit of slack suffices since $16M_1<k$. Fix the resulting
prime $p>k$ for all three tests and put $P=p^{21}$.

%% file: s6.tex
\section{Five square contacts}\label{contact}
The point of the construction is to impose contact at all five marks on a single polynomial. Counting the five sets of conditions separately loses too much. We recover dimensions twice, first from low-degree conditions shared by two marks, and then from contacts already imposed at earlier marks.

In this section only, $D=AP$ denotes a degree in raw units and $b=\sigma q$ denotes a contact length, not the integer exponent in Section~\ref{prime}. All degrees in a specified Witt vector are weighted slot degrees.
Set
\[
 n=22,\quad m=2n-1,\quad A=2^{200},\quad
 q=27,\quad C=2q,\quad L=10.83,\quad \sigma=.801880,\quad b=\sigma q .
\]
For any prime $p>4$ write $P=p^{n-1}$, $D=AP$, $d=D/q$. Work over any field $\Bbbk$ of characteristic $p$. All finite decimals denote exact rationals. On two Witt vectors of length $n$ each slot $j$ has degree $p^j$ and energy $jp^j$ for $0\le j<n$. These quantities are added over the factors of a monomial. Write $M_i=T+iS+i^2$ for the five Witt affine forms, with $i=0,\ldots,4$.

\begin{proposition}[Five simultaneous square contacts]\label{prop:five-contacts}
There is a nonzero polynomial $f(T,S)$ over $\Bbbk$ in the $44$ slots. Every monomial has degree $\le Cd=2D$, energy $\le md$, and energy in the $S$ slots alone $\le .824\,md$. Moreover, for every $0\le i\le4$:

\par\smallskip\noindent$\bullet$ In coordinates $U=M_i,V=S$ every monomial has degree at least $Ld$ in $U$. In particular its $T$ degree in the original coordinates is at least $(L/q)D$.
\par\smallskip\noindent$\bullet$ In each such coordinate system, after substituting $U=G^2$ by Witt operations, all terms are divisible by $G_0^{\lceil bd\rceil}=G_0^{\lceil .801880D\rceil}$.

\end{proposition}

The last two assertions remain true with complement $V=M_j$ for any $j\ne i$. Changing a complement while fixing $U$ cannot lower the $U$ degree of an existing factor, or remove a power of $G_0$ after substitution. Consequently in pair coordinates $U=M_i,V=M_j$ one may substitute both squares independently, obtaining divisibility by the product of the two powers of the respective base slots.

The second-vector energy cut, by contrast, refers only to the original $(T,S)$ and will be imposed last. Affine changes with constant Witt coefficients and their affine inverses preserve the upper bounds on total degree and total energy. Substituting $G^2$ doubles the degree of the affected Witt variable term by term and does not increase energy. To see the latter, addition is homogeneous in the slot degrees and a slot $j$ uses only slots $\le j$. In characteristic $p$ split each vector into a sum of shifted Teichmüller vectors. The product of summands at slots $a_1,a_2$ has a single entry $x^{p^{a_2}}y^{p^{a_1}}$ at slot $a_1+a_2$ if this is below $n$, and is zero otherwise. Its energy is $(a_1+a_2)p^{a_1+a_2}$. Addition then gives the asserted energy bound. Multiplication by constants is covered by assigning their variables degree and energy zero after specialization.

\subsection{The shared low-degree conditions}

Let $\mathcal V$ be the full space cut out by the total degree and total energy bounds alone. In the dual space let $B_i$ be the span of the coefficient functionals in the first bullet that must vanish, indexed by degrees $<Ld$ in $M_i$. This span is independent of the choice of complementary affine form, since its annihilator is independent of that choice. Every pair of distinct marks gives an invertible affine transformation since $p>4$.

Impose $B_0,\ldots,B_4$ in order. The total codimension is the sum of their dimensions minus
\[
 \sum_{i=1}^4 \dim\left(B_i\cap\sum_{j<i}B_j\right). \tag{6.1}
\]
For each $j<i$, all coefficient functionals in coordinates $(M_i,M_j)$ having both degrees $<Ld$ lie in $B_i\cap B_j$. We lower-bound the rank of these combined lists as $j$ varies.

Fix $i$ and write $U=M_i,V=S$, $V^{(j)}=M_j=U+(j-i)V+(j^2-i^2)$. Group monomials in the source by their entire $U$ monomial and the exponent vector of their positive $V$ slots, leaving the base exponent in $V_0$ free. Group target monomials in the same way with $V^{(j)}$ replacing $V$. For each group write $u$ for the entire $U$ degree divided by $d$, and $v$ for the positive $V$ degree divided by $d$. Use only groups satisfying the energy bound and $u<L,v<L$. For a group the number of source columns is
\[
 a_0=\lfloor(C-u-v)d\rfloor+1,
\]
and for each of the $i$ target lists there are $a_1=\lceil(L-v)d\rceil$ rows. All these rows are allowed since $2L<C$.

In the inverse transformation every slot of $V$ is a nonzero constant times the same slot of $V^{(j)}$, plus an expression involving lower $V^{(j)}$ slots and $U$. Order first by the positive $V$ exponents lexicographically starting at the highest slot. A coefficient with unchanged positive exponents can arise only from taking every diagonal term on those slots. For this diagonal part the positive $U$ exponents stay unchanged. The base transformation
\[
 V_0=\frac{(V^{(j)})_0-U_0-(j^2-i^2)}{j-i}
\]
can only increase the $U_0$ exponent. Thus the grouped matrix is block triangular, ordering the $U_0$ exponents in the appropriate direction after the positive exponents.

In each diagonal block the map on polynomials in $V_0$ of degree $<a_0$ extracts the first $a_1$ coefficients of the formal expansion in powers of $V_0-(-i-j)$ at each point $-i-j$ with $j<i$, up to nonzero scalar factors. These centers are distinct modulo $p$. Its kernel consists exactly of the polynomials divisible by $\prod_{j<i}(V_0+i+j)^{a_1}$. Its rank is $\min(a_0,i a_1)$ in every characteristic here. Choosing a full-rank square minor in each diagonal block and taking their union proves the rank lower bound obtained by adding the block ranks. This reasoning does not require any independence assumption about three different coefficient systems.

Write $X,Y$ for the normalized \textbf{positive-slot} degrees of $U,V$ respectively. For fixed positive exponents with $Y<L$ there are at least $(L-X)_+d$ choices of the $U_0$ exponent in the groups above, where $x_+=\max(x,0)$. For each such choice the rank is at least $d\,b_i(Y)$, with
\[
 b_i(Y)=\min\{i(L-Y)_+,(C-L-Y)_+\}.
\]
When $Y\ge L$ this bound is simply zero. Thus (6.1) saves at least $d^2 S(X,Y)$ per positive exponent array, where
\[
 S(X,Y)=(L-X)_+\sum_{i=1}^4 b_i(Y). \tag{6.2}
\]

\subsection{Dimension and the other constraints}

Let $\mathcal I$ consist of all nonnegative integral arrays $I=(I_{\ell j})$ with $\ell=1,2$, $1\le j\le21$ and
\[
 \sum_{\ell,j}jp^j I_{\ell j}\le N:=\lfloor md\rfloor,\qquad
 X=\frac1d\sum_jp^jI_{1j},\quad Y=\frac1d\sum_jp^jI_{2j}.
\]
Here the equalities define $X,Y$ for each array; in particular $X+Y\le43<C$. Normalize dimensions by $|\mathcal I|d^2$, and write $\mathbb E$ for the uniform mean on $\mathcal I$. The complete dimension is bounded below by the expectation of
\[
 D_0(X,Y)=\tfrac12(C-X-Y)_+^2
\]
by counting base exponents in a right triangle. For each mark the low-degree cost is bounded above, up to lattice rounding, by the expectation of
\[
 D_1(X,Y)=\int_0^L {\bf1}_{X\le t}(C-t-Y)_+\,dt .
\]
Here $t$ is total degree in $U$ divided by $d$.

After imposing all the low-degree conditions, put $U=G^2$ in a single mark system. In this new expansion use $X,Y$ for the normalized positive-slot degrees of $G,V$. If $t$ is half the normalized total degree of $G$, then $t\ge L$, and $V$ has normalized degree at most $C-t$. An offending term has base-slot exponent in $G$ strictly below $bd$. Thus $2t-X<b$.

\paragraph{A second interpolation after squaring}

Work modulo $G_0^{\lceil bd\rceil}$. Let $\mathcal W$ be the space of possible offending monomials subject to these bounds, energy $\le md$ and even total $G$ degree. The four changes of complementary variable
\[
 V^{(j)}=G^2+(j-i)V+(j^2-i^2),\qquad j\ne i,
\]
act invertibly on this space of residue classes. Indeed they preserve the ideal defining the quotient, cannot lower the $G$ degree, and preserve its parity. They cannot increase the degree bound when the $G$ degrees are counted with factor $1/2$, or the energy bound with the ordinary energy weights. The same applies to their inverses. These assertions follow by expressing each change as a Witt affine operation on $(U,V)$ followed by $U=G^2$, leaving existing $G$ factors unchanged.

In each of these four systems all the coefficients with total $V^{(j)}$ degree $<Ld$ are already zero on the actual image. Before squaring this is the low condition for mark $j$ in coordinates $(M_i,M_j)$. Substituting for $M_i$ and reducing modulo a power of $G_0$ preserve it. Thus the rank of the remaining contact conditions at $i$ is bounded by the dimension of the common kernel of the four new low-degree coefficient maps on $\mathcal W$.

\paragraph{Earlier contacts supply additional rows}

Impose the five square-contact conditions successively in order $i=0,\ldots,4$, always restricting the source to the common kernel of the preceding conditions. In addition to the four low-degree maps just described, the current image in $\mathcal W$ is killed by the following maps for $j<i$. Change from $V$ to $V^{(j)}$, then substitute $V^{(j)}=B^2$ with an independent Witt variable $B$, and reduce modulo $B_0^{\lceil bd\rceil}$. Indeed the resulting residue, already taken modulo $G_0^{\lceil bd\rceil}$, can equally be formed in coordinates $(M_i,M_j)$ by first substituting $M_j=B^2$ and reducing, and only then substituting $M_i=G^2$ and reducing. The first of these operations gives zero by the preceding contact at $j$. The two substitutions commute in the two independent coordinates.

Group the source columns by a fixed entire $G$ monomial of normalized half-degree $t$ and fixed positive exponents of $V$ with normalized degree $Y$. For $Y\le C-t$ there are $a_0=\lfloor(C-t-Y)d\rfloor+1$ columns. For all four $j\ne i$ there are ordinary target rows with the same $G$ and positive exponents, and base exponent $r$ in $V^{(j)}$ satisfying $0\le r<a_0$ and $r<(L-Y)d$. For each $j<i$ add rows for the contact map to the residue in $B$, with the same $G$ and positive exponents, and exponent $2r+Yd$ in $B_0$, for
\[
 0\le r<a_0,\qquad (L-Y)d\le r<(b-Y)d/2.
\]
Such a row survives since $2r+Yd<bd$. The inputs with lower $r$ are already covered by the ordinary rows.

The selected maps together are block triangular by the preceding argument. In a positive slot $u$ the square of $B$ has the form $2B_0^{p^u}B_u$ plus terms in lower slots, as follows by the shifted Teichmüller product formula. Thus the positive exponent vector can only decrease lexicographically starting at the highest slot, both during the complement change and in squaring. To keep it unchanged, every positive factor must use the diagonal term at each operation, including the second squaring for the contact rows. For the unchanged positive vector, the $G$ monomial remains fixed except that the $G_0$ exponent can increase when expanding the base change with $G_0^2$. The base power $r$ of $V^{(j)}$ maps in the diagonal part of squaring to base exponent $2r+Yd$, with a nonzero constant factor. Reduction merely deletes terms with excessive base exponents. Selected rows from distinct groups are distinct since their positive exponents and entire $G$ monomials label them. Consequently the diagonal block for each group again extracts initial Taylor coefficients (no division by factorials) of the free base polynomial at the distinct centers $-i-j$, up to nonzero scalars. The initial segment lengths may differ by center.

Let
\[
 A_*(Y)=\big((Y+b)/2-\max(Y,L)\big)_+,\qquad
 H_i(Y)=Y+4(L-Y)_++i A_*(Y).
\]
At each of the $4-i$ ordinary centers the number of initial orders before capping at $a_0$ is at least $d(L-Y)_+$. At each of the $i$ remaining centers it is at least $d\max((L-Y)_+,(b-Y)/2)$. These assertions follow by counting all integers from 0 below the respective real thresholds. By Hermite interpolation the rank in the group is at least the minimum of $a_0$ and the sum of these lower bounds. Therefore the number of remaining columns is at most
\[
 d(C-t-H_i(Y))_++1.
\]
This gives the following upper bound on the normalized dimension cost of contact $i$, up to rounding, by taking expectations over the positive exponent arrays.
\[
 D_{2,i}(X,Y)=\int_L^C {\bf1}_{2t<X+b}(C-t-H_i(Y))_+\,dt.
\]
The admissible half-degrees $t$ have mesh $1/d$ because the full degree in $G$ is even. We have dropped $2t\ge X$, which only increases the upper count. The argument never assumes surjectivity onto $\mathcal W$.

We must estimate the mean of
\[
 W(X,Y)=D_0-5D_1+S-\sum_{i=0}^4D_{2,i}.\tag{6.3}
\]
For each of the ten upper counts, fix $X,Y$ and count in rows with mesh $1/d$ in $t$. On the allowed interval the section length is nonincreasing and at most $C$. Charge the first row at most $Cd$ for its length; each later length times $d$ is bounded by $d^2$ times the integral over the preceding mesh interval. Rounding the number of columns costs at most one extra point on each of at most $Cd+1$ rows. Thus all ten errors together cost at most $1090/d$ after normalization. The lower counts require no deduction.

Let $\rho$ be the proportion of arrays violating the $S$-energy cut in the original coordinates. Setting all their coefficients to zero costs at most $1460\rho$: per array the number of possible base monomials is at most $(54d+1)(54d+2)/2\le1460d^2$. The normalized dimension of the final kernel is therefore at least
\[
 \mathbb E W-\frac{1090}{d}-1460\rho . \tag{6.4}
\]
We estimate both terms involving the lattice directly. In particular, the final cut is not treated as independent of the contact conditions.

\subsection{Two lattice injections and the joint distribution}

Put $F_*(x,y)=\Pr_{\mathcal I}(X\le x,Y\le y)$ and $c_i=(-1)^i\binom{21}{i}$. We claim that, uniformly for $x,y\ge0$,
\[
 |F_*(x,y)-F(x,y)|\le10^{-16},\qquad
 F(x,y)=\sum_{i,j=0}^{21}c_i c_j
 \left(1-\frac{ix+jy}{43}\right)_+^{42}. \tag{6.5}
\]

Let $B(r;u,v)$ count the ordinary nonnegative integer vectors in two blocks of $21$ entries with total sum at most $r$ and block maxima at most $u,v$, respectively. The unrestricted count is $B(r)=\binom{r+42}{42}$. Write $\mathcal I(u,v)$ for the arrays with $dX\le u,dY\le v$. For nonnegative integer caps,
\[
 B(N;u,v)\le K|\mathcal I(u,v)|
       \le B(N+882P;u+42P,v+42P),
 \qquad K=(21!)^2\prod_{j=1}^{21}p^{2j}.
\]
The inequalities hold also with both caps omitted. To see the first, sort each block in decreasing order $s_1\ge\cdots\ge s_{21}\ge s_{22}=0$, fixing a rule for ties and recording the sorting permutation. Its gaps $a_j=s_j-s_{j+1}$ satisfy
\[
 \max s_j=\sum_j a_j,\qquad \sum_j s_j=\sum_j j a_j .
\]
Divide $a_j$ by $p^j$ with remainder. The quotients give the array, and the remainders and permutations give one of $K$ labels. These data recover the original vector.

In the other direction, take the array and an arbitrary label, and use gaps $p^j I_{\ell j}+r_{\ell j}+1$ with $0\le r_{\ell j}<p^j$. Form the partial sums from the right and permute as prescribed. The strict positivity of the gaps now lets us recover the permutations uniquely. Subtracting one from each recovered gap before division recovers the array and remainders. The increase over the array totals is at most $42\cdot21P$ in the sum and $42P$ in either maximum. This proves both injections without treating ties as negligible.

Inclusion--exclusion by translating the coordinates that exceed a cap gives
\[
 B(r;u,v)=\sum_{i,j=0}^{21} c_i c_j
 \binom{r+42-\ell_{ij}}{42},\qquad
 \ell_{ij}=i(u+1)+j(v+1),
\]
where a top entry below $42$ gives zero. Take $u=\lfloor dx\rfloor$, $v=\lfloor dy\rfloor$ in the lower count and increase both by $42P$ in the upper. For the corresponding radii and caps,
\[
 |r-43d|\le10^{-48}d,\qquad
 |\ell_{ij}-(ix+jy)d|\le42\cdot10^{-48}d,
\]
since $882P+1\le10^{-48}d$. The binomial ratio for $\ell=\ell_{ij}$ lies between
\[
 \left(\frac{(r-\ell)_+}{r+42}\right)^{42}
 \quad\text{and}\quad
 \left(\min\left\{1,\frac{(r+42-\ell)_+}{r}\right\}\right)^{42},
\]
by the product formula after division by $B(r)$. Both bases differ from $(43-ix-jy)_+/43$ by less than $10^{-40}$: taking the positive part cannot increase the numerator error, the reference numerator is at most $43d$ before rescaling, and $r>42d$. Taking powers costs a factor at most $42$ on $[0,1]$. Since $\sum_{i,j}|c_i c_j|=2^{42}$, each ordinary box probability differs from $F$ by less than $10^{-18}$. Finally,
\[
 \frac{B(N+882P)}{B(N)}\le(1+882P/N)^{42}\le1+10^{-20}.
\]
The two injections bound $F_*$ below by the lower box count divided by $B(N+882P)$ and above by the upper count divided by $B(N)$. This proves (6.5).

\subsection{Evaluating the signed mean by rational strips}

Put $z_0=(5L-C)/3=.05$. For a function $J$ of two variables write
\[
 R_J(z)=\int_0^L\int_0^z J(x,y)\,dy\,dx,\qquad
 \Omega_k=\{(t,y):y\ge0,\ L\le t\le C-H_k(y)\}.
\]
The following are identities for the \emph{finite} distribution:
\[
\begin{aligned}
 \mathbb E D_0&=\int_0^C\int_0^{C-x} F_*(x,y)\,dy\,dx,\\
 \mathbb E D_1&=\int_0^L\int_0^{C-x} F_*(x,y)\,dy\,dx,\\
 \mathbb E S&=10 R_{F_*}(L)-3 R_{F_*}(z_0),\\
 \mathbb E D_{2,k}&=\int_{\Omega_k}H_k'(y)
      \big(F_*(C,y)-F_*(2t-b,y)\big)\,dt\,dy .
\end{aligned}\tag{6.6}
\]
The first two identities integrate indicators. In (6.2), $b_i(Y)=i(L-Y)_+$ for $i<4$, and $b_4(Y)=4(L-Y)_+-3(z_0-Y)_+$. For the last identity integrate the derivative of the continuous piecewise linear function $(C-t-H_k(y))_+$ from $Y$ to infinity:
\[
 (C-t-H_k(Y))_+=\int_Y^\infty H_k'(y){\bf1}_{t+H_k(y)<C}\,dy .
\]
There is no monotonicity assumption on $H_k$. Since $X\le C$, the difference in (6.6) counts $Y\le y$ and \emph{strictly} $X>2t-b$. The argument $2t-b$ is nonnegative.

Let $W_{\rm ref}$ denote the expression for $\mathbb E W$ from (6.3), (6.6) with $F_*$ replaced by $F$. In the last row the error of the difference is at most $10^{-15}$ by (6.5); elsewhere the error of each distribution function is at most $10^{-16}$. All domains lie in $[0,C]^2$ and $|H_k'|\le 3$ wherever defined, so
\[
 |\mathbb E W-W_{\rm ref}|\le10^6(10^{-16}+10^{-15}).
\]

We evaluate $W_{\rm ref}$ by rational arithmetic. For the kernel indexed by $i>0,j\ge0$ in (6.5), consider a strip
\[
 \alpha\le y\le\beta,\qquad a\le x\le g(y),
 \qquad g\text{ affine},\quad (g(\alpha),g(\beta))=(u,v).
\]
Put $h=\beta-\alpha$, $P_l(r)=(43-r)_+^l$ and
\[
 J_h(r,s)=
 \begin{cases}
 hP_{43}(r),&r=s,\\
 h(P_{44}(r)-P_{44}(s))/(44(s-r)),&r\ne s.
 \end{cases}
\]
Integrating first in $x$ and then along the two boundary lines gives the strip integral
\[
 \frac{J_h(ia+j\alpha,ia+j\beta)-J_h(iu+j\alpha,iv+j\beta)}
      {43i\cdot43^{42}}. \tag{6.7}
\]
This primitive also applies across the cutoff $ix+jy=43$. For $D_0$ take the full triangle $x+y\le C$ in the first quadrant; for $D_1$ subtract from it the triangle with $x\ge L$. The two savings terms are rectangles. For $i=0,j>0$ exchange the axes (so $D_1$ uses $0\le y\le L$, $0\le x\le C-y$); for $i=j=0$ use areas.

For the \emph{negative} of the last row of (6.6), $F(C,y)$ cancels exactly the $i=0$ terms. For $i>0$ set $x=2t-b$ and $e=2L-b$. The left boundary is $a=e$, the right boundary $g(y)=2(C-H_k(y))-b$, and the weight is $H_k'(y)/2$. On $[0,e]$ one has $H_k=4L-3y>C-L$. The nonempty strips are precisely
\[
\begin{array}{c|cc|c}
 [\alpha,\beta]&u&v&4\,\text{weight}\\\hline
 {[w_k,L]}& e&T_k&k-6\\
 {[L,b]}& T_k&M&2-k\\
 {[b,C-L]}& M&e&2
\end{array}
\quad
\begin{aligned}
 w_k&=(10L-2C-ke)/(6-k),\\
 T_k&=2(C-L)-k(b-L)-b,\\
 M&=2C-3b .
\end{aligned}
\]
Indeed $w_k$ is the first intersection with the left boundary. Sum over $0\le k\le4$, applying these signed weights, and combine with the first three rows with coefficients $1,-5,1$. Finally multiply each kernel contribution by $c_i c_j$ and sum over $0\le i,j\le21$. The result satisfies
\[
 \lfloor10^9 W_{\rm ref}\rfloor=2762969 .
\]
For an integer check, all endpoints become integers under scaling by $U=250000$. The slopes of $ia+jy$ and $ig(y)+jy$ are integers of absolute value at most $147$, so the nonzero divisors from the secants in (6.7) divide $147!$ after canceling $h$. Thus
\[
 4\cdot21!\cdot147!\cdot43\cdot44\cdot U^2(43U)^{42}
\]
is a common denominator for the weighted strips. The lower inequality alone is checked by \texttt{Buchi.S6.Strips.mean}. With the distribution error included we only need, and obtain,
\[
 \mathbb E W\ge 488/10^6 .
\]

\subsection{The second-vector energy cut}

Place the $21$ positive slots of the second vector first, followed by those of the first vector, with indices $i=0,\ldots,41$ and corresponding energy weights $w_i=jp^j$ in slot $j$ of each block. Put
\[
 B=\lfloor .824 N\rfloor,\qquad M=N+\sum_iw_i+42 .
\]
Each discarded array has weighted sum strictly greater than $B$ in its first block. Replace each array $v$ by the box of ordinary integer vectors
\[
 x_i=w_i v_i+r_i,\qquad 0\le r_i<w_i.
\]
All boxes have equal size and are disjoint. Their union covers every nonnegative integer vector with sum at most $N$, by division with remainder. The boxes of discarded arrays lie in the simplex of radius $M-42$ with first block sum $>B$.

The divider positions $d_i=i+\sum_{\ell\le i}x_\ell$ are strictly increasing integers in $[0,M)$ and recover $x$ by differencing. For a discarded box $d_{20}\ge B$, so at most $20$ dividers lie below $B$. Consequently
\[
\begin{aligned}
 \rho &\le
 \frac{\sum_{j=0}^{20}\binom{B}{j}\binom{M-B}{42-j}}{\binom{N+42}{42}}\\
 &\le\sum_{j=0}^{20}\binom{42}{j}
       \frac{8240^j 1761^{42-j}}{10000^{42}}
 \le \frac{334}{10^9}.
\end{aligned}
\]
For the second inequality, use falling factorials and $B\le .824N$, $M-B\le .1761N$; the latter follows from $\sum_i w_i+43\le882P+43\le .0001N$. The last inequality is an integer comparison after clearing the denominator.

Inserting both estimates into (6.4) leaves at least
\[
 \frac{488}{10^6}-1460\frac{334}{10^9}-\frac{1090}{d}
 =\frac{360}{10^9}-\frac{1090}{d}>0 .
\]
Thus a nonzero polynomial satisfies all the conditions simultaneously. This proves Proposition~\ref{prop:five-contacts} (\texttt{Buchi.S6.contact\_actual}).

%% file: s7.tex
\section{Nilpotent flow and first-step membership}
Apply Proposition~\ref{prop:five-contacts} over $\overline{\F}_p$ at the prime chosen in Section~\ref{prime}, and fix the resulting $f$. Return to the integer divisor exponent $b$ of that section. Retain $L=10.83$, $q=27$ and $\sigma=.801880$. Take
\[
 a=\lfloor 5\cdot1880 A/(6\cdot10^6)\rfloor-100,\qquad
 b=\lfloor\sigma A\rfloor-24.
\]
For the Witt translation coefficients $D_I f=[U^I]f((T,S)\oplus U)$, put $L_3=\omega/2$, where
\[
 \omega(I)=6\sum_{j=0}^{21}p^j I_{T,j}+6I_{S,0}
                    +2\sum_{j=1}^{21}p^j I_{S,j}.
\]
We will prove that there is a single ordinary polynomial $\mathcal U_0$ on the two powered base slots of degree below $2^{50}A$, nonzero at evaluation, such that
\[
 \mathcal U_0D_I f\in (N_1+\mathcal A)\mathcal D_{2^{50}A}
                     \qquad(\omega(I)\le6aP).                    \tag{7.1}
\]
In particular all mixed derivatives through ordinary raw order $aP$ are covered. Pure positive-slot increments of $S$ are covered through raw order $3aP$. The profile is subadditive under iteration of translation coefficients. In Witt addition, a slot $j$ uses only slots with indices at most $j$, with ordinary raw weight exactly $p^j$ in each monomial. The cost per unit raw weight in $\omega$ is nonincreasing along either vector. Thus a coefficient of a double translation can only involve single-translation coefficients with $\omega$ at most the sum of the two costs. This observation will be used on the unmodified derivative identities, before multiplying by $\mathcal U_0$.

\subsection{An exact flow preserving the square equations}

On the polynomial ring in $T,S,Y_0,\ldots,Y_4$ over $\mathbb Z[1/21!]$ define the derivation $\mathscr D$ by
\[
 \mathscr D T=\mathscr D Y_0=0,\quad \mathscr D S=B=\prod_{i=1}^4Y_i,\quad
 \mathscr D Y_i=\frac i2\prod_{\substack{1\le j\le4\\j\ne i}}Y_j
 \quad(1\le i\le4).
\]
It annihilates each $M_i-Y_i^2$ by differentiation. Let $\xi$ be the Witt vector with zero base and independent positive slots. Then $\xi^{22}=0$ over every characteristic-$p$ coefficient algebra in use, and $21!$ is a Witt unit. Evaluate the substitutions
\[
 S^*=\sum_{l=0}^{21}\frac{\mathscr D^l S}{l!}\xi^l,\qquad
 Y_i^*=\sum_{l=0}^{21}\frac{\mathscr D^l Y_i}{l!}\xi^l
\]
by Witt operations. The higher Leibniz formula modulo $\xi^{22}$ gives
\[
 T+iS^*+i^2=(Y_i^*)^2+(M_i-Y_i^2),\qquad (Y_i^*)_0=(Y_i)_0 .
\]
The variables $Y_i$ here are independent Witt labels, so these are polynomial identities before imposing any discrepancies.

Use $W_t(T,S^*)=\prod_{i\ne t}(T+iS^*+i^2)$ for $t=0,1$, a free Witt increment $\eta$, and an ordinary scalar increment $\lambda$ with Teichmüller representative $[\lambda]$. Set
\[
 T'=T-W_1(T,S^*)\,\eta,\qquad
 S'=S^*+W_1(T,S^*)\,\eta+W_0(T,S^*)[\lambda].
\]
By expansion, $M_i(T',S')$ is a multiple of $T+iS^*+i^2$, since the increment has coefficients $i-1$ and $i$ respectively. The order of the substitutions matters.

\subsection{Coefficients in the first null space}

Assign the increments $\eta_j,\lambda,\xi_j$ the respective costs $6p^j,6,2p^j$ in raw units. Every coefficient of $f(T',S')$ in these increments of cost $\le6aP$ belongs to $N_1$.

For the height check, first treat $S^*$ as an independent variable. By homogeneity, each coefficient at ordinary raw weight $w$ in $(\eta,\lambda)$ has raw degree at most $2AP+3w$, and minimum $T$-degree at least $(L/q)AP$. Indeed $W_1$ contains $T$, so the substitution for $T$ retains this minimum. The original variables in this estimate are assigned raw weight 1 at base and $p^j$ in slot $j$. The expression for $S^*$ is independent of $T$. Moreover $\mathscr D^l S$ has weighted degree at most $2+2l$ on assigning weight 2 to $S$ and 1 to each root. Each differentiation replaces a variable by a polynomial of weight at most 2 more than that variable. After Witt evaluation slot $j$ respects these same upper bounds multiplied by $p^j$, by homogeneity of Witt addition and multiplication. Equivalently, assigning $\xi_j$ negative weight $-2p^j$ bounds the weight of $(S^*)_j$ by $2p^j$. Thus a further coefficient of ordinary raw weight $w'$ in $\xi$ has cost at most
\[
 4A-2(1-r)(L/q)A+(6w+2w')/P .
\]
Write $W=\sum_\nu w_{u_\nu}$ for the total divisor weight of the first test.
Since $W\ge4+r-12/h$, $12b/h\le1$, $r\le1$ and $2(L/q)A\ge b$, the gap from the cap $bW-1$ is at least
\[
 5b-4A-6a-2=479.
\]
The normalized degree is at most $4A+6a<5A$ by the same argument with both $T,S$ assigned weight 2 and all roots weight 1.

\paragraph{Free cofactors in the square test.}
The square contact in the preceding section remains true when $M_l$ is replaced by $G^2Q$ for a free Witt vector $Q$: the result is divisible by $G_0^{c_*}$, $c_*=\lceil\sigma AP\rceil$.
Indeed, substitute $Q=H^2$ for a new free vector $H$ and apply the square test to $GH$. This substitution is injective even modulo $G_0^{c_*}$. The base maps to $H_0^2$ and at each level $j>0$ the new slot is
\[
  2H_0^{p^j}H_j+\text{a polynomial in lower slots}.
\]
This is the top-slot formula for Witt multiplication in characteristic $p$. Induct on the highest slot, taking leading coefficients in $H_j$: the displayed coefficient is a non-zero-divisor even over the indicated quotient. This proves injectivity and hence the assertion before substitution.

\paragraph{The two discrepancies at each mark.}
Fix a pair $\nu=\{i,j\}$. For $l=i,j$ introduce free labels $G_l,h_{\nu l}$ and discrepancy variables $\Lambda_l,\Theta_l$ by setting
\[
 Y_l=G_l h_{\nu l}+\Lambda_l,\qquad M_l=Y_l^2+\Theta_l.
\]
The two marks determine $T,S$ by an affine Witt change since $i-j$ is a unit; all other roots remain free. Fix $l$, abbreviate $g=(G_l)_0$, and multiply both $\Lambda_l$ and $\Theta_l$ by $[g]^{24}$. After this scaling, the base of $Y_l^*$ is $gu$, where
\[
 u=(h_{\nu l})_0+g^{23}(\Lambda_l)_0.
\]
For any Witt vector $H=[H_0]+V$, the identity
\[
 H^2\sum_{d=0}^{21}(-1)^d(d+1)V^d[H_0]^{22-d}=[H_0]^{24}
\]
follows by multiplication and $V^{22}=0$. Apply it to $Y_l^*$ in the polynomial ring localized at $u$. Since $[u]$ is a unit there, $(Y_l^*)^2$ divides $[g]^{24}$, hence also
\[
 T+lS^*+l^2=(Y_l^*)^2+[g]^{24}\Theta_l.
\]
It therefore divides the final translated mark. By the free-cofactor test $g^{c_*}$ divides the translated polynomial in this localization. It divides it before localization as well: $g$ is prime and does not divide $u$, because the quotient label is free.

For a discrepancy monomial with raw weight $w_l$ in the two variables at $l$, the scaling multiplies its coefficient by $g^{24w_l}$. When the combined weight at the two marks is below $P$, unscaling leaves at least $c_*-24P\ge bP$ powers of $g$. Apply the argument separately to each mark; the two base variables are independent. Thus the low-weight coefficients have the common factor $((G_i)_0(G_j)_0)^{bP}$.

Restore $G_l=d_{\nu l}$ and the discrepancies to their original Witt expressions. The common factor gives exactly the first-test divisor power for this pair. For each term of weight at least $P$ keep its \emph{pure discrepancy monomial} in $\cA$ and its coefficient as a multiplier; $\cA$ need not be an ideal. In the unscaled substitution each slot of a root has degree at most twice its raw weight and each solved mark at most four times its raw weight. Thus the degree before restoration is at most $20AP$, bounding also the raw discrepancy weight. Restoration of the degree-two equations costs at most a further factor two, so $40A$ suffices in normalized units. All these bounds fit the first test. This proves $H_\beta\in N_1$ for all coefficients $H_\beta$ of $f(T',S')$ of charge at most $6aP$.

\subsection{Finite triangular transfer with bounded multipliers}

The task is to recover the ordinary translation coefficients from the $H_\beta$. It is important to control the degrees of the multipliers, not just the ideal they generate. We use the following finite observation.

\begin{lemma}[Filtered triangular transfer]\label{lem:finite-transfer}
Let $\mathcal B$ be a polynomial ring over a field, with a weighted degree, and $N$ a vector subspace. Give finitely many input variables $x_i$ two positive integer weights $\omega_i,q'_i$, extended additively to monomials. Suppose $\deg\Pi\le C$ in $\mathcal B$ and
\[
 \Phi_i\big((\Pi^{q'_j}x_j)_j\big)=d_i\Pi^{q'_i}\Psi_i(x).
\]
Assume $\Psi_i=x_i+$ terms $c x^\beta$ with
$\omega(\beta)\ge\omega_i$, $q'(\beta)>q'_i$ and
$\deg c\le C(q'(\beta)-q'_i)$. If
\[
 H(x)=\sum_\alpha F_\alpha\Phi(x)^\alpha,\qquad
 [x^\beta]H\in N\quad\text{for }\omega(\beta)\le m,
\]
where the sum is finite, then for every such $\beta$,
$\Pi^{q'(\beta)}d^\beta F_\beta$ is a sum of elements of $N$ multiplied by polynomials of degree at most $Cq'(\beta)$.
\end{lemma}
\begin{proof}
Set $E_\alpha=\Pi^{q'(\alpha)}d^\alpha F_\alpha$. Scaling the inputs gives
\[
  \Pi^{q'(\beta)}[x^\beta]H
    =E_\beta+\sum_{\alpha\ne\beta}([x^\beta]\Psi^\alpha)E_\alpha.
\]
Each nonzero off-diagonal coefficient requires $\omega(\alpha)\le\omega(\beta)$ and $q'(\alpha)<q'(\beta)$. Its degree is at most $C(q'(\beta)-q'(\alpha))$ by adding the bounds in the product. Induction on $q'(\beta)$ now gives the claim by subtraction.
\end{proof}

Identify the slots of the Witt differences $(U,V)=(T'-T,S'-S)$ with the inputs $x=(\eta,\lambda,\xi)$ by pairing $U_j$ with $\eta_j$, $V_0$ with $\lambda$ and $V_j$ with $\xi_j$ for $j>0$. Let $\Phi$ be the forward slot map. Take the auxiliary weights
\[
 q'(U_j)=(23-j)p^j,\qquad q'(V_j)=(22-j)p^j.
\]
Put $w_t=(W_t(T,S))_0$, and write $B_0$ here for the base of $\prod_{i=1}^4Y_i$. The diagonal coefficients of $\Phi$ are
\[
 d_{U_j}=-w_1^{p^j},\qquad d_{V_0}=w_0,\qquad d_{V_j}=B_0^{p^j}\quad(j>0).
\]
Indeed multiplication by a fixed Witt vector contributes its base raised to $p^j$ on the top slot, and the flow starts with $B\xi$. The $\eta_j$ term in the $V_j$ equation is off-diagonal.

Every nondiagonal monomial $x^\beta$ of an output slot $i$ at level $j$ satisfies
\[
 \omega(\beta)\ge\omega_i,\qquad q'(\beta)-q'_i\ge p^j .
\]
For $U_j$ the raw weight in $\eta$ alone is $p^j$ by separate homogeneity. The only occurrence of $\eta_j$ is diagonal since $(S^*)_0=S_0$; lower $\eta$ slots give the asserted gain. For $V_j$, all inputs have level at most $j$, and raw increment weight is at least $p^j$. Indeed expand the Witt expressions as sums of monomials in $\eta,[\lambda],\xi$ of positive degree. A monomial of Witt degree $d$ has increment weight $dp^j$ in its $j$th slot. Carries in Witt addition use only lower levels and preserve the lower bound. Thus any term involving level $j$ and another increment has weight at least $2p^j$. At weight $p^j$, a top-level input is either diagonal or $\eta_j$, the latter gaining $p^j$ in $q'$. Lower-level inputs alone give the same gain or more. The charge bound follows since all increments cost at least twice their raw weight, and at base all cost six times that weight.

Set
\[
 \Pi_M=\prod_{i=0}^4(T_0+iS_0+i^2),\qquad
 \Pi_Y=\prod_{i=0}^4(Y_i)_0,\qquad \Pi=\Pi_M\Pi_Y .
\]
In the original slots $\deg\Pi\le10$ and the coefficients of $\Phi_i$ have raw degree at most $1000p^j$: the flow coefficients have degree at most $2+2\cdot21=44$, the products $W_t$ have four factors, and the Witt operations respect the corresponding slot bounds. Since $d_i\mid\Pi^{p^j}$, scaling as in Lemma~\ref{lem:finite-transfer} gives polynomial $\Psi_i$. For a nondiagonal term the gap $g=q'(\beta)-q'_i\ge p^j$ gives the coefficient degree bound $1000p^j+10g\le1010g$ after division by $d_i$.

Apply the lemma with $C=1010$, $N=N_1$ and $F_\beta=D_\beta f$. For charge at most $6aP$, raw weight is at most $3aP$ and $q'(\beta)\le69aP$. Because $d^\beta\mid\Pi^{|\beta|_{\rm raw}}$, multiplication by the complementary factor gives
\[
 \Pi^{120aP}D_\beta f\in N_1\cD_{2^{48}A},
 \qquad (1010\cdot69+1200)a<2^{48}A .
\]
Finally $\Pi^{120aP}-\Pi_M^{180aP}$ is a sum of multiples of the five powers $((Y_i)_0^2-(M_i)_0)^P\in\cA$: telescope the product and use Frobenius, then the difference of $60a$th powers. Each multiplier has raw degree at most $1200aP$ before multiplying by $D_\beta f$, which adds at most $2AP$. Thus (7.1) follows with $\mathcal U_0=\Pi_M^{180aP}$. This is a polynomial in the two powered base slots, of ordinary degree at most $900a$, and is nonzero at evaluation by exclusion of the root divisors.

%% file: s8.tex
\section{Eliminating positive slots}\label{slotelim}

Let $K=\overline{\mathbb F}_p$. For vectors of length $n$ write $J_c(F)$ for the ideal generated by the Witt translation coefficients $D_I F$ with $|I|_{\rm raw}\le c p^{n-1}$. The length is $22$ unless specified otherwise. A support is a set of allowed slots, downward closed in each vector. A polynomial is supported there if it belongs to the polynomial subring in the allowed slots.

\subsection{Three support results and their parameters}

We use the following results from the derivative-ideal elimination part of \cite{aac11}, over any algebraically closed field of characteristic $p$. The names below identify the statements; the proofs are instantiated as \texttt{removeSlot}, \texttt{supportedPower} and \texttt{contraction}, respectively. In the first two, let $F$ have normalized degree at most $\gamma$, let $d$ be the number of slots outside the support, and suppose $J_c(F)$ contains a nonzero polynomial on this support. The natural numbers $\gamma,\delta,e$ satisfy
\[
 0<\delta\le\gamma,\qquad \gamma+1\le e\delta .
\]
\begin{enumerate}
\item \emph{Removal} (\texttt{PrimeIsAlgClosedCondition\_5}). If $d!e^{d+1}\le p$, after dropping a positive slot while preserving downward closure, the smaller support carries a nonzero polynomial in $J_{c+2\delta}(F)$.
\item \emph{Supported power} (\texttt{PrimeInfiniteCondition\_4}). For some integer $\rho>0$, the same support carries a nonzero polynomial in $J_{c+\delta}(F)^\rho$ of normalized degree at most $\gamma d!e^d\rho$.
\item \emph{Contraction} (\texttt{PrimeIsAlgClosedCondition\_6}). In a polynomial ring in $m$ variables with positive integral weights, suppose a nonzero supported polynomial of weighted degree at most $b'\rho$ belongs to $I^\rho$, where $I$ is an ideal and $\rho>0$. Then a nonzero polynomial on the same support of weighted degree at most $(m+2)b'$ belongs to $I$.
\end{enumerate}
The second assertion uses the support already obtained, not the parameters used in obtaining it. We exploit this distinction by taking
\[
 \Gamma=4A,\quad \Delta_0=A/2^{40},\quad \Delta_1=A/2^{15},
 \quad e_0=2^{43},\quad e_1=2^{18}.
\]
For $\gamma=\Gamma$ both pairs satisfy the size conditions, since $e_i\Delta_i=8A$. For each of the first $42$ removals with the first pair,
$d!e_0^{d+1}\le41!e_0^{42}<R<p$.
Set
\[
 \lambda=84\Delta_0+\Delta_1,\qquad
 \kappa=68\Gamma\,42!\,e_1^{42},\qquad
 E_*=\kappa+\lambda+2A+2<R/2 .
\]
For example $42!<2^{210}$ and $e_1^{42}=2^{756}$, whereas $R=2^{2048}$.

\subsection{A polynomial homogenization}

We add a third Witt vector $Z$ so that degree bounds on the resulting ideal element also control a representation by derivatives. Let $t=Z_0$, $h_j=(j+1)p^j$, and use the Witt polynomials
\[
 A_j(Z)=\sum_{a=0}^j ([t]-Z)^a[t]^{j-a},\qquad
 L_j(X,Z)=(A_j(Z)X)_j.
\]
Through level $j$, $ZA_j(Z)=[t]^{j+1}$, since the omitted term $([t]-Z)^{j+1}$ is zero at this truncation. In particular
\[
 L_j(ZX,Z)=t^{h_j}X_j .
\]
Simultaneous multiplication of $X,Z$ by a Teichm\"uller scalar shows that $L_j$ is weighted homogeneous of raw degree $h_j$.

Extend $h_j$ additively to a weight $h(m)$ in the slots of $T,S$, and write $L=(L(T,Z),L(S,Z))$. With $N=\Gamma P$ take
\[
 F(T,S,Z)=\sum_m f_m t^{N-h(m)}L^m,\qquad f=\sum_m f_m\, (T,S)^m .
\]
Here $h(m)$ is raw degree plus energy. Hence $h(m)\le (2+43/27)AP<N$ on the support of $f$. The polynomial $F$ is homogeneous of weight $N$ and $F(T,S,1)=f(T,S)\ne0$.

Starting with $F=D_0F$ on the full support, remove the positive slots of $T,S$ in decreasing order in each vector while retaining all of $Z$. The order cost is $42\cdot2\Delta_0$. Apply the supported-power result with the second pair of parameters and $d=42$. Contract with $m=66$ and $b'=\Gamma\,42!\,e_1^{42}P$. This gives a nonzero element of $J_\lambda(F)$ on the prescribed support of raw degree at most $\kappa P$.

Each nonzero $D_J F$ is homogeneous of raw degree $N-|J|_{\rm raw}$ by the homogeneity of Witt translation. Take any nonzero homogeneous component of the element just obtained, and the corresponding components of its multipliers. We have
\[
 0\ne G(T_0,S_0,Z)=\sum_J A'_J D_J F,\qquad |J|_{\rm raw}\le\lambda P ,
\]
where both multipliers and individual products have raw degree at most $\kappa P$. Since $K$ is infinite, choose a Witt vector $z$ over $K$ with $z_0\ne0$ and $G(T_0,S_0,z)\ne0$: multiply one nonzero coefficient in $K[Z]$ by $Z_0$ and avoid its zero locus. The substitution $(zT,zS,z)$ preserves nonvanishing of $G$ and does not increase the raw degree of any term, by separate homogeneity of Witt multiplication.

\subsection{Transferring derivatives without power series}

For three Witt increments $U,V,W$, set
\[
 Z'=z+W,\qquad t'=Z'_0,\qquad
 \mathcal B=\big(L(U-TW,Z'),L(V-SW,Z')\big).
\]
The subtractions, products and additions of vectors here are Witt operations. We have the polynomial identity
\[
 F(zT+U,zS+V,z+W)
   =\sum_{I:D_I f\ne0} (t')^{N-h(I)}\mathcal B^I D_I f(T,S).
\]
Indeed, $h(I)\le N$ because translating a slot of level $j$ uses only levels $k\le j$, with raw weight $p^j$ in each term and hence combined weight at most $(j+1)p^j$. Invert $t'$ temporarily. Then $Z'$ is a Witt unit by the same finite geometric sum as above. The first quotient is
\[
 (zT+U)/Z'=T+(U-TW)/Z',
\]
and similarly for the second. Apply the defining homogenization and expand $f$ by Witt translation. The $j$th slot of each displacement is its corresponding numerator divided by $(t')^{h_j}$. This proves the formula in the localization, and all powers on the right are nonnegative, so it holds in the polynomial ring.

In each slot $j$ of $\mathcal B$ the raw increment order is at least $p^j$ and the degree in $T,S$ at most $p^j$. These bounds hold first for $U-TW,V-SW$ by separate homogeneity of products and joint homogeneity of addition. They persist on multiplication by $A_j(Z')$, which is independent of $T,S$ and polynomial in the increments. Thus the coefficient of increment monomial $J$ uses only $D_I f$ with $|I|_{\rm raw}\le |J|_{\rm raw}$, and the corresponding multiplier has degree at most $|I|_{\rm raw}$. Applying this to the representation of $G$ gives
\[
 0\ne G_0(T_0,S_0)=G(z_0T_0,z_0S_0,z)
    =\sum_{|I|_{\rm raw}\le\lambda P} C_I D_I f.
\]
The multipliers have raw degree at most $(\kappa+\lambda)P$, and each product has degree at most $(\kappa+\lambda+2A)P$.

\subsection{Projection onto powered bases}

For any polynomial $H(y)=\sum_{j<P} y^j H_j(y^P)$, the identity
\[
 [u^{P-1}]\big((y+u)^{P-1-j} H(y+u)\big)=H_j(y^P)
 \qquad(0\le j<P)
\]
is valid in characteristic $p$. Indeed $(y+u)^P=y^P+u^P$; among the remaining exponents from $0$ to $2P-2$ only $P-1$ contributes, by the same identity. Choose a nonzero residue block first in $S_0$, then in $T_0$, and apply this projection twice to $G_0$. The output is a nonzero ordinary polynomial $B_{\rm old}(T_0^P,S_0^P)$.

On the right of the representation, use actual Witt translations by base increments with the other increment slots zero. These act by ordinary addition on the base slots on the left. Each padding factor adds less than $P$ to the raw degree, and extraction cannot increase it. By the product rule and the iteration bound of the preceding section, the resulting derivatives have charge $L_3=\omega/2\le3(\lambda+2)P$, with normalized multiplier and product degrees at most $E_*$. In particular $\deg B_{\rm old}\le E_*$. Since $\lambda+3\le a$, applying (7.1) \emph{after} the projections gives
\[
 0\ne B_0=\mathcal U_0 B_{\rm old}\in (N_1+\cA)\cD_R,\qquad \deg B_0<R,
\]
using $E_*+2^{50}A<R$ and the fact that the polynomial ring is a domain.

We also need a one-sided version. Start afresh with $f$ on the full two-vector support and remove only the $21$ positive slots of $S$ in descending order, using $(\Delta_0,e_0)$. The result is a nonzero polynomial in $J_{42\Delta_0}(f)$ in the slots of $T$ and the base of $S$ alone. No clearing factor is used here.

%% file: s9.tex
\section{Lifting a common component}\label{sec:component-lift}

Work over $K=\overline{\F}_p$. Write $x=T_0$, $y=S_0$, let $Z,W$ be
the respective lists of positive slots, and put $X=x^P$, $Y=y^P$,
where $P=p^{21}$. Call a nonconstant irreducible $C(X,Y)$ a
\emph{survivor} if it vanishes at the evaluation point and divides
every nonzero ordinary polynomial $V(X,Y)$ satisfying
\[
  \deg V\le R^{28},\qquad
  V(x^P,y^P)\in (N_1+\cA)\cD_{R^{27}+2^{50}A}.
  \tag{9.1}
\]
Here and below, membership in the null-space construction is understood
after the prescribed substitution of the slots. In particular $C\mid B_0$
by Section~\ref{slotelim}, and $C\mid B_{\rm old}$ because $\mathcal U_0$
is nonzero at the point. Thus $d=\deg C<R<p$. Write
\[
 F(x,y)^P=C(x^P,y^P).
\]
The inverse coefficient Frobenius gives an irreducible $F$ of degree $d$.
If $\deg_Y C>0$, then $F_y\ne0$ and $F\nmid F_y$.

In this section let $J_z$ be the ideal generated by the coefficients
$D_I f$ with \emph{charge} $L_3(I)\le zP$, before the clearing in
Section~7. Write
\[
 r=A/2^{32},\qquad a_1=3(a-r-100),\qquad s=a_1-3\cdot42\Delta_0.
\]
\begin{proposition}[Generic lift]\label{prop:generic-lift}
For every survivor of positive $Y$-degree, all the generators of
$J_{a_1}$ have a common zero in the variables $W$ over an algebraic
closure of $\operatorname{Frac}(K[x,y,Z]/(F))$.
\end{proposition}

In particular \emph{all} the first positive slots $Z$ remain free.
No characteristic-zero lift is asserted. The issue is that a failed
lift first gives an identity only modulo $F$, whereas the base
equation in (9.1) pulls back to $F^P$. We first give the elimination
argument used on either side of this change of multiplicity.

\subsection{A degree bound for elimination over a hypersurface}

Give the retained variables $B$ positive integer weights and the
variables $D_1,\ldots,D_m$ to be eliminated weights $w_i=p^i$.
Use a fresh Witt increment $\xi$ in these $m$ positive slots, with
zero base increment. Write $D'=D\oplus\xi$ for the resulting slots.
Each $D'_i$ is homogeneous of weight $w_i$ in $(D,\xi)$, and
$D'_i-\xi_i$ has strictly smaller weight in $\xi$ alone. These are
the only features of the translation needed in the next lemma.
For a polynomial list, a representation of bound $E$ means an ideal
representation in which the weight of each multiplier plus that of
its generator is at most $E$.

\begin{lemma}[Elimination by low rows]\label{lem:low-rows}
Let $H(B)$ be irreducible of weight $c$, and let $U=(U_j)_{1\le j\le n}$
be polynomials in $K[B,D]$ of weight at most $d_0$. Suppose $U$ generates
the unit ideal in $L[D]$, where $L=\operatorname{Frac}(K[B]/(H))$.
Let $G_0>d_0$ be a multiple of every $w_i$, and $0<l<G_0$, with
$d_0,G_0,l$ integers. Set
\[
 h_i=G_0/w_i,\quad N=\prod_i h_i,\quad
 \rho=\#\{\alpha\in\mathbb N^m:\textstyle\sum_i w_i\alpha_i\le l\}.
\]
There is a $Q(B)$ not divisible by $H$ represented by $H$ and the
coefficients $[\xi^\alpha]U_j(B,D')$ with $\wt\alpha\le l$, of bound
\[
     (s_0+2)d_0 N/\rho+c,\qquad
     N/\rho\le m!(G_0/l)^m,
\]
where $s_0$ counts all retained and eliminated variables and one
homogenizing variable.
\end{lemma}

\begin{proof}
The ratio bound follows by rounding down each coordinate in the simplex
$\sum w_i t_i\le l$, $t_i\ge0$: its volume is at most $\rho$.
All counted exponents lie in the box $0\le\alpha_i<h_i$.

\paragraph{The determinant.}
Take an $(m+1)\times n$ matrix $M$ of independent indeterminates,
rows numbered from $0$, and put $H_i=(MU)_i$. Use the perfect
coefficient field $K'=\overline{K(M)}$ for the construction; $H$
stays prime since $K$ is algebraically closed. We will descend the
identity at the end. Over $K'[B,D,t]$ reduce in $\xi$ by
\[
           \xi_i^{h_i}+tH_i(B,D'),\qquad 1\le i\le m .
\]
The leading powers for a weight order are monic and pairwise coprime;
all replacement terms have increment weight $\le d_0<G_0$. Thus the
box monomials form a free basis: division terminates, and overlapping
reductions agree by reducing the product of two leading powers in
either order. Let $\mathcal E(t,D)$ be the determinant of multiplication
by $H_0(B,D')$ in this basis.

Over the generic point, all matrix entries of multiplication are
already defined over $L(M)[D,t]$. We show that over $L(M)$ the
determinant is nonzero and its leading
coefficient in $t$ is independent of $D$. Put $u=1/t$ and extend the
$u$-adic valuation to an algebraic closure of $L(M)(u)$. It is trivial
on $L(M)$, so the entries of $M$ remain algebraically independent
over $L$ in the residue field. We claim that for bounded $D$ there
is no solution of
\[
       H_0(B,D')=0,\qquad H_i(B,D')=-u\xi_i^{h_i}\quad(1\le i\le m).
\]
If $\xi$ is bounded, reduction gives $M U(B,\overline{D'})=0$ with
$U(B,\overline{D'})\ne0$, by the unit ideal hypothesis.
Using one nonzero component, we recover one entry of each row from
the remaining entries and the $m$ coordinates of $\overline{D'}$.
This contradicts independence.

Otherwise choose $k$ maximizing $|\xi_i|^{h_i}$, and call this
maximum $T>1$. Strict triangularity gives
$|D'_i-\xi_i|<T^{1/h_i}$, whence
$|(D'_i)^{h_i}-\xi_i^{h_i}|<T$. In particular $|D'_k|>1$.
Choose a largest component $U_j(B,D')$ in absolute value, necessarily
nonzero, and form residues
\[
 z_i=\overline{(D'_i)^{h_i}/(D'_k)^{h_k}}
     =\overline{\xi_i^{h_i}/\xi_k^{h_k}},\qquad
 b_a=\overline{U_a(B,D')/U_j(B,D')}.
\]
Then $z_k=b_j=1$, $(Mb)_0=0$, and $(Mb)_i=z_i(Mb)_k$ for
$1\le i\le m$, $i\ne k$. For the latter equalities, divide the
equations by $U_j$ and compare with row $k$ \emph{before} reduction;
we do not assume $(Mb)_k\ne0$.

The residues $z,b$ have transcendence degree at most $m-1$ over $L$.
Indeed, lift an independent subfamily by the bounded ratios in
$L(D')$ above. These lifts together with $1/D'_k$ are algebraically
independent: in a putative relation divide by the lowest power of
$1/D'_k$ and reduce. Yet $L(D')$ is generated by $m$ elements.
Now the row identities recover the $m$ entries $M_{ij}$ with $i\ne k$
from all remaining entries and $z,b$. This loses at least one
transcendence degree, again impossible.

If the determinant vanished identically, take $D=0$. If the leading
coefficient were nonconstant in $D$, specialize all but one coordinate
to constants retaining nonconstancy. After substitution $t=1/u$,
multiply by $u$ to the actual $t$-degree. The resulting univariate
polynomial has bounded coefficients and nonconstant reduction, hence
a bounded root. Indeed, in the absence of such a root it is its
constant term times a product of factors $1-X/r_i$ with
$|1/r_i|<1$, a contradiction. In either case multiplication in the
specialized box algebra is singular. A maximal ideal containing the
nonunit gives a common zero over the algebraically closed field,
contradicting the claim.

\paragraph{Low rows and homogenization.}
Assign every coefficient $[\xi^\alpha]U_j(B,D')$ the available
weight $d_0-\wt\alpha$, discarding zeros. Let $I$ be generated by
the coefficients with $\wt\alpha\le l$. Every entry of row $\alpha$ with
$\wt\alpha\le l$ contains such a factor in each term: the increment
monomial chosen in the last replacement divides the final monomial,
or, in the absence of replacement, the same holds for the initial
$H_0$ term. In row $\alpha$, column $\beta$, the sum of the assigned
weights of all factors is at most
$d_0+\wt\beta-\wt\alpha$, since each replacement of a leading power
cannot increase weight. Thus each coefficient of the determinant
in $t$ belongs to $I^\rho$ with product bound $d_0 N$.

Take the coefficient of the power of $t$ leading \emph{after}
passage to $L(M)$. Its $D$-constant term $Q'(B)$ agrees with that
coefficient modulo $H$ and is nonzero there: before scalar extension
we have the injection $(K[B]/(H))[M]\hookrightarrow L(M)$.
Homogenize $Q'$ to weight $d_0 N$ using a variable $z$ of weight one,
the low generators to their assigned weights, and $H$ to its actual
weight $c$. The respective homogenizations satisfy
\[
      (Q')^h\in (I^h)^\rho+(H^h),\qquad H^h\nmid (Q')^h .
\]
Indeed the difference just discarded is a multiple of $H$ and its
quotient has weight at most $d_0 N-c$ if nonzero. The polynomial
$H^h$ is prime by dehomogenization and $z\nmid H^h$.

\paragraph{Contraction.}
There exist $s_0+1$ elements of $I^h$ generating an ideal $I_0$
and a fixed $b_0$ such that $(I^h)^{b_0+j}\subset I_0^j$ for all $j$.
To see this, adjoin a new variable $T'$ and consider the generators
$T' r_i$ with $r_i$ the homogeneous generators of $I^h$. If their
number exceeds $s_0+1$, they satisfy a nonzero relation by counting
monomials through degree $n'$: the ambient degree is $O(n')$ in
$s_0+1$ variables. Take a nonzero component homogeneous in $T'$.
An invertible linear change over the infinite field $K$ makes its
last pure power coefficient nonzero. The resulting monic relation
of degree $d'$ reduces the last exponent to at most $d'-1$ without
changing total exponent. Repeat on the remaining generators.
The sum of these $d'-1$ bounds gives $b_0$ after setting $T'=1$.
This argument does not require equal weights among the $r_i$.

For $q$ an arbitrarily large power of $p$ put
$a'=\lceil(b_0+(s_0+1)q)/\rho\rceil$. By the preceding inclusion
and pigeonholing powers among the $s_0+1$ generators,
\[
        ((Q')^h)^{a'}(H^h)^{q-1}
          \in (I^h)^{[q]}+((H^h)^q),
\]
where $[q]$ means the ideal generated by $q$-th powers.
Expand the left side uniquely as $\sum_\nu X_{\rm all}^{\nu}Q_\nu^q$
with every exponent $<q$ in the $s_0$ variables, using perfection.
Freeness over the ring of $q$-th powers puts each $Q_\nu$ in
$I^h+(H^h)$. Some $Q_\nu$ is not divisible by $H^h$, since the
left side has multiplicity exactly $q-1$ there. The $Q_\nu$ depend
only on $B,z$ and are homogeneous of weight at most
\[
     (a' d_0 N+(q-1)c)/q\le (s_0+2)d_0 N/\rho+c
\]
for sufficiently large $q$. Keep the corresponding homogeneous
part of the representation. Project the coefficients in this identity
by a single $K$-linear coordinate map $K'\to K$ for which the selected
$Q_\nu$ remains nonzero modulo $H^h$. Such a coordinate exists by
expanding in a basis: if each component were divisible by $H^h$,
so would be $Q_\nu$. The generators are defined over $K$, so the
projection preserves the identity and its bounds.
Setting $z=1$ gives the asserted
bound, and the selected polynomial remains nonzero modulo $H$:
otherwise $H^h$ would divide it after rehomogenization, up to a
power of $z$ prime to $H^h$.
\end{proof}

\subsection{First elimination and a single coefficient}

Suppose the lift in Proposition~\ref{prop:generic-lift} fails.
By the Nullstellensatz the charged list generates the unit ideal
over the indicated function field in $W$. Apply
Lemma~\ref{lem:low-rows} with $B=(x,y,Z)$, $D=W$, $H=F$, using
\emph{raw} weights throughout. The derivatives have weight at most
$2AP$; take $d_0=44AP$, $l=rP$, $G_0=gP$, where $g$ is the least
multiple of $232792560$ strictly above $44A$. Here $g\le45A$,
$s_0=45$ and
\[
             50\cdot44 A\,21!\,g^{21}<R r^{21}.
\]
The representation bound is at most $2RP$. Each low coefficient
is a scalar combination of derivatives of charge $\le(a_1+r)P$,
by composition of Witt translations: in a positive slot of the
second vector one unit of raw order costs just one unit of charge.
We obtain
\[
 Q_0(x,y,Z)=L_0+FV_0,\qquad F\nmid Q_0,\qquad L_0\in J_{a_1+r}.
 \tag{9.2}
\]
The right side may involve $W$. Allowing another $2RP$ for
re-expanding the low generators gives a product bound $4RP$.

\begin{lemma}[One-coefficient thickening]\label{lem:one-coefficient}
Put $v=y^P$, of weight $P$, and $C_*=C(x^P,v)$. Let $\tau_y$
translate the second Witt vector by $(t,0,\ldots,0)$.
The polynomial
\[
       G=[t^{P-1}](\tau_y F)^{P-1}\tau_y Q_0
\]
belongs to $K[x,v,Z]$ and is nonzero modulo $F$ after $v=y^P$.
With the same substitution it satisfies
\[
 G(x,v,Z)=L_2+C_* V_2,\qquad L_2\in J_{a_1+r+3},
 \tag{9.3}
\]
using a representation by shifted generators of bound $5RP$.
\end{lemma}

\begin{proof}
On polynomials free of $W$ the shift simply replaces $y$ by $y+t$.
For $0\le j<P$, the coefficient of $t^{P-1}$ in
$(y+t)^{aP+j}=(y^P+t^P)^a(y+t)^j$ vanishes unless $j=P-1$,
when it is $y^{aP}$. Apply this to $F^{P-1}Q_0$. Modulo $F$,
$\tau_y F\equiv tF_y+O(t^2)$, so
$G\equiv F_y^{P-1}Q_0\not\equiv0$. On the right of (9.2) the error
contributes exactly $F^P[t^{P-1}]\tau_y V_0$, because $(\tau_y F)^P$
has no intermediate powers of $t$. In the remaining terms the product
rule uses shifted generators of base order at most $P-1$; this costs
$3(P-1)$ in charge. Raw homogeneity bounds the products by
$4RP+(P-1)d\le5RP$.
\end{proof}

We also have $(F)\cap K[x,v]=(C_*)$. Indeed if $F$ divides
$B(x,y^P)$, write $B(x,y^P)=F^j D$ for $1\le j<P$. Its order-$j$
Hasse coefficient in $y$ vanishes; modulo $F$ this coefficient is
$F_y^jD$. Thus $F\mid D$, and induction gives divisibility by $F^P$.
Grouping the quotient by exponents of $y$ modulo $P$ proves the
claimed contraction. In particular $C_*$ is prime, and $G$ has
nonzero image in $L[Z]$ for $L=\operatorname{Frac}(K[x,v]/(C_*))$.

\subsection{Vertical derivatives and the second elimination}

Take $e=100R$. First translate $Z$ vertically, meaning that the
first base increment is zero. This is Witt addition of length 21,
by additivity of Verschiebung and the decomposition $[x]+V(Z)$.
Use all coefficients of $G$ through raw order $41P$ in this translation.
Their ideal over $L$ contains a nonzero $g_1(Z_1)$ with
\[
         \deg g_1\le24e\,20!(e+1)^{20}P/p<P .
\]
Indeed, divide weights by $p$, giving top weight $P/p$, and use the
three support results of Section~\ref{slotelim} over $\overline L$
with degree parameter $e$, step $1$ and auxiliary parameter $e+1$.
Removing $Z_{21},\ldots,Z_2$ costs $40$ units, the supported power
one more, and contraction in 21 variables costs at most $24$.
The size tests follow from
$19!(e+1)^{20}<24e\,20!(e+1)^{20}<R^{22}<p$.
Project the coefficients of the identity onto an $L$-linear component
on which $g_1$ is nonzero to descend it to $L$.

Let $U$ consist of these vertical derivatives of $G$ followed by
all first-vector base derivatives of orders $0\le j<P$. The latter
translation acts modulo $t^P$ on $L$ by $x\mapsto x+t$, $v\mapsto v$:
it preserves $C_*$ and sends each inverted denominator to a unit.
The product rule therefore puts the same base coefficients of $g_1$
in $(U)$ over $L$. On $L[Z_1]$ the linear term is the derivation
\[
          \partial=\partial_x-x^{p-1}\partial_{Z_1},
          \qquad \partial_x(v)=0.
\]
Indeed the first carry has linear term $-x^{p-1}t$.
Now $L/K(x)$ is separable since $C_*$ is irreducible of positive
$v$-degree $<p$. Thus $L=L^p(x)$, the remaining extension being
both separable and purely inseparable. Since $\partial_x x=1$,
$x\notin L^p$ and the powers through $x^{p-1}$ form a basis over
$L^p$. Consequently $\ker\partial_x=L^p$ and $\partial_x^p=0$.
The derivation $\partial^p$ equals $\partial_{Z_1}$, by its action
on $L$ and $Z_1$ and the identity $-(p-1)!=1$ in characteristic $p$.

For each monic irreducible factor $h$ of $g_1$ over $L$,
$\partial h$ has smaller $Z_1$-degree and is nonzero: otherwise
$\partial_{Z_1}h=0$ and all its coefficients belong to $L^p$,
making $h$ a $p$-th power. Thus at any root of $h$ the translated
$h$ has order one. The first nonzero translated coefficient of $g_1$
at that root has order exactly the exponent of $h$ in $g_1$, strictly
below $P$, even for inseparable $h$. This proves $(U)=L[Z]$.

Apply Lemma~\ref{lem:low-rows} to the polynomial list $U$ before
reduction, now retaining $x,v$, eliminating $Z$, and taking
$H=C_*$, $d_0=eP$, $l=P$, $G_0=(e+1)P$. We have $s_0=24$ and
$c=Pd$. Hence the bound is at most
\[
           P\big(26e\,21!(e+1)^{21}+R\big)<R^{23}P .
\]
Return to (9.3) with $v=y^P$. Both vertical shifts fix $C_*$, and
the intervening base shift fixes it through order $P-1$. Thus every
low coefficient has, modulo $C_*$, a representation by iterated
derivatives of the original list. Its product bound is at most
$5RP\le R^{23}P$ by the product rule and raw homogeneity. In
particular the order of operations on the original generators is
second base, first vertical, first base, first vertical. Substitution
in the second representation gives
\[
       Q_*(x,v)=L_*+C_* W_*,\qquad C_*\nmid Q_* .
\]
The product bound for $L_*$ and the weights of $Q_*,W_*$ are at
most $R^{24}P$, using additivity of weight for the quotient term.

\subsection{Restoring the old multiplicity and returning to the plane}

Write $B_{\rm old}=C^b V$ with $1\le b\le R$ and $C\nmid V$.
Read ordinary polynomials here at $(x^P,v)$. Then
\[
      V Q_*^b =
        V L_*\sum_{i=0}^{b-1} Q_*^{b-1-i}(C_*W_*)^i
        + B_{\rm old} W_*^b .
\]
The left side is independent of all positive slots and nonzero
modulo $C_*$: $V(x^P,v)$ is not divisible by $C_*$, by grouping
powers of $x$ modulo $P$. The right side has no quotient error.
Use the representation of $B_{\rm old}$ by iterated derivatives of
charge at most $3(\lambda+2)P$ from Section~\ref{slotelim}. Its bound fits
$R^{24}P$, as does the weight of $C_*W_*=Q_*-L_*$. Consequently
the displayed representation has product bound
$(b+1)R^{24}P\le R^{26}P$.

Write the left side as $\sum_{i<P} x^i A_i(x^P,v)$. Some $A_i$
is not divisible by $C$. To recover it use just
\[
       A_i(x^P,v)=[t^{P-1}]\tau_x\big(x^{P-1-i}VQ_*^b\big),
\]
where $\tau_x$ translates the first vector by $(t,0,\ldots,0)$.
This follows from the monomial computation in
Lemma~\ref{lem:one-coefficient}. On the right, apply the product rule,
then re-expand iterated Witt derivatives as scalar combinations of
single derivatives. Even allowing the full generator weight again
gives a bound $(R^{26}+1+2R)P\le R^{27}P$. The normalized charge
on the new terms is at most
\[
    a_1+r+3+3(41+1+1+1)=3a-2r-165<3a .
\]
The four first-vector costs are the vertical derivatives, the
truncated base translation, the low rows and the last extraction.
The old terms cost at most $3(\lambda+3)\le3a$. Hence (7.1) applies
to every generator. Multiplying by $\mathcal U_0$ gives (9.1) with
$V$ there replaced by $\mathcal U_0 A_i$: the multiplier bound is
$R^{27}+2^{50}A$, and the ordinary degree is at most this number,
hence at most $R^{28}$. Neither factor is divisible by $C$.
This contradiction proves Proposition~\ref{prop:generic-lift}.

%% file: s10.tex
\section{A weighted bound in one coordinate}\label{nef}

We need to bound the number of distinct values of one coordinate, even
when a single value occurs on a whole family of common zeros.  Choosing
one point in each fibre turns this into an interpolation problem.  The
key is to separate the points \emph{modulo the given equations}: the
same separating polynomials then work at every order of contact.

\subsection{Simultaneous interpolation of weighted jets}

Let $\mathcal R=k[v_0,\ldots,v_{n-1}]$ over a field $k$, with $n\ge1$.
Fix positive integer weights $b_i,c_i$.  Write $B(t)$ for the span of
the monomials $v^\alpha$ with $b\cdot\alpha\le t$.  At each of $N$
distinct $k$-points $Q$, choose polynomial coordinates $\xi_{Q,i}$
centred at $Q$: the substitution $v_i\mapsto\xi_{Q,i}$ must be a
$k$-algebra automorphism of $\mathcal R$, and $\xi_{Q,i}(Q)=0$.
For a positive integer $s_0$ put
\[
 J_Q(m)=\operatorname{span}_k\{\xi_Q^\alpha:c\cdot\alpha\ge m s_0\}
 \qquad(m=0,1,\ldots).
\]
These are ideals.  The jet of a polynomial modulo $J_Q(m)$ consists of
its coefficients of weight strictly less than $m s_0$ in the chosen
coordinates.

\begin{theorem}[Simultaneous interpolation of weighted jets]\label{thm:weighted-jets}
Suppose $\xi_{Q,i}\in B(b_i)$ and $s_0 b_i\le D_0 c_i$ for all $Q,i$,
where $D_0$ is a positive integer.  Let $I=(f_1,\ldots,f_r)$ with
$f_j\in B(D_0)\cap J_Q(1)$ for every $j,Q$.  Suppose some
$u\in B(t)$ takes distinct values $a_Q=u(Q)$ at the selected points
and $g(u)\in I$ for a nonzero polynomial $g\in k[U]$ of degree $d$.
Set $H_0=(d-1)t$ if $N\ge2$ and $H_0=0$ otherwise. The natural map
\[
 B(mD_0+H_0)\longrightarrow\bigoplus_Q\mathcal R/J_Q(m)
\]
is surjective for every $m\ge0$.  In particular,
\begin{equation}\tag{10.1}\label{eq:weighted-jets}
 N\le \left(\frac{D_0}{s_0}\right)^n\prod_{i=0}^{n-1}\frac{c_i}{b_i}.
\end{equation}
\end{theorem}

\begin{proof}
Assume $N>0$. Since the $f_j$ vanish at $Q$, each $a_Q$ is a root
of $g$. Write $g(U)=(U-a_Q)^{e_Q}h_Q(U)$ with $h_Q(a_Q)\ne0$.
For $m\ge1$, every monomial of $(u-a_Q)^{m s_0}$ in the local
coordinates has weight at least $m s_0$. Thus $u-a_Q$ is nilpotent
modulo $J_Q(m)$ and $h_Q(u)$ is a unit there. Since $g(u)\in I$,
we have $(u-a_Q)^{e_Q}\in I+J_Q(m)$ uniformly in $m$.

The powers $(U-a_Q)^{e_Q}$ are pairwise coprime and their product
divides $g$. By the Chinese remainder theorem, for each $P$ there is
a polynomial $F_P\in k[U]$ such that
\[
 F_P\equiv\delta_{PQ}\pmod{(U-a_Q)^{e_Q}}\quad\text{for all }Q,
 \qquad \deg F_P<\sum_Q e_Q\le d .
\]
Indeed, take the remainder modulo the product. For $N=1$ take $F_P=1$.
Then $E_P=F_P(u)\in B(H_0)$ and $E_P-\delta_{PQ}\in I+J_Q(m)$
simultaneously for all $m\ge1$.

We prove surjectivity by induction.  The assertion at $m=0$ is empty.
For $m\ge1$, represent the prescribed jets by polynomials $A_Q$ and
truncate each in its own coordinates to weight $<m s_0$, obtaining $T_Q$.
Each retained monomial has global $b$-degree at most
$b\cdot\alpha\le(D_0/s_0)c\cdot\alpha<mD_0$.  Hence
$U_0=\sum_P T_P E_P$ belongs to $B(mD_0+H_0)$, and we can write
\[
        A_Q-U_0\equiv\sum_j A_{Qj} f_j\pmod{J_Q(m)} .
\]
For each $j$ the induction hypothesis supplies a single
$V_j\in B((m-1)D_0+H_0)$ agreeing with $A_{Qj}$ modulo $J_Q(m-1)$
at every $Q$.  Since $f_j J_Q(m-1)\subseteq J_Q(m)$, the polynomial
$U_0+\sum_j V_j f_j$ has the required jets.  Both summands belong to
$B(mD_0+H_0)$, so the extra degree $H_0$ is incurred only once.

Counting monomials in the source and target now gives
\[
 N\,\#\{\alpha\in\mathbb Z_{\ge0}^n:c\cdot\alpha<m s_0\}
 \le \#\{\alpha\in\mathbb Z_{\ge0}^n:b\cdot\alpha\le mD_0+H_0\}.
\]
For $m\ge1$ divide each exponent of an ordinary monomial of degree
$\le m s_0-1$ by the corresponding $c_i$, rounding down.  The quotient
vector is counted on the left, with at most $\prod_i c_i$ preimages.
Conversely, each vector on the right gives $\prod_i b_i$ distinct
ordinary vectors $(b_i\alpha_i+r_i)_i$, $0\le r_i<b_i$, and the sets
so obtained are disjoint.  Their degrees are at most
$mD_0+H_0+\sum_i(b_i-1)$.  Putting $H=H_0+\sum_i b_i$,
$X_*=N\prod_i b_i$ and $Y_*=\prod_i c_i$, we obtain
\[
 X_*\binom{m s_0-1+n}{n}\le Y_*\binom{mD_0+H}{n},
 \qquad X_*(m s_0)^n\le Y_*(mD_0+H)^n.
\]
In the binomial expansion on the right, the terms other than the
leading term sum to at most $Y_*m^{n-1}(D_0+H)^n$.  Taking
$m=Y_*(D_0+H)^n+1$ yields $X_*s_0^n<Y_*D_0^n+1$.
Integrality proves \eqref{eq:weighted-jets}.
\end{proof}

Over an algebraically closed field it suffices that $u$ take finitely
many values on the common zero set: a power of the product of $U-a$
over these values works by the Nullstellensatz.  Neither finite fibres
nor simple roots of the eliminant are required.  In our application the
ideal membership is available directly.

\subsection{Application to the first null space}

Fix the prime and a single contact polynomial $f$ as above.  Write
$T=(x,Z)$, $S=(y,W)$, where $Z,W$ are the two lists of positive slots,
$n=22$ and $P=p^{21}$.  With $K=\overline{\mathbb F}_p$, work over
$L=\overline{K(x,Z)}$ in the variables $v=(y,W)$.  Take as $f_j$
all coefficients of the Witt translation of $f$ in both vectors of raw
increment weight at most $42\Delta_0 P$.  The one-sided elimination
of the $21$ positive slots of $S$ at cost $2\Delta_0$ each gives a
nonzero $G(x,Z,y)$ in their ideal.  The inclusion $K[x,Z]\hookrightarrow L$
makes this a nonzero eliminant in $L[y]$ for $u=y$.  Here it is essential
to use the coefficients of $f$ itself, before multiplying by any
clearing factor.

Take any finite collection of pairwise nonassociate through-point
survivors $C(X,Y)$ of positive $Y$-degree for this same contact and prime.
For each $C$, take the unique $P$th root of each coefficient to obtain
$F(x,y)^P=C(x^P,y^P)$.  Thus $F$ is irreducible and has $y$-degree
$\deg_Y C<R<p$.  Adjoining the indeterminates $Z$ and passing to
$K(x,Z)[y]$ preserves irreducibility and nonassociation by Gauss's
lemma.  Since $F_y\ne0$, there are exactly $\deg_Y C$ distinct roots
in $L$, and different factors have disjoint root sets.  Each root
defines an embedding of the function field of $F=0$ with $Z$ free
into $L$ over $K(x,Z)$.  Extending this embedding to an algebraic
closure transports the generic lift of the preceding section to a
choice of $W$ at this root.  Thus at each of
\[
                         N=\sum_C\deg_Y C
\]
points $Q=(y,W)$ with distinct $y$, all translation coefficients of $f$
of charge at most $a_1P$ vanish.  This count includes linear survivors
of positive $Y$-degree.

Use the weights and thresholds
\[
\begin{gathered}
 w_i=1+30i,\qquad b_i=w_i p^i,\qquad c_0=3,\qquad c_i=p^i\quad(i>0),\\
 d_0=\left\lceil\left(2+\frac{30\cdot824\cdot43}{1000\cdot27}\right)A
       \right\rceil,\qquad s=a_1-3\cdot42\Delta_0,\\
 D_0=d_0P,\qquad s_0=sP .
\end{gathered}
\]
The $b$-degree in the second vector is its raw degree plus $30$ times
its energy, monomial by monomial.  The bounds $2AP$ on raw degree and
$824\cdot43 AP/(1000\cdot27)$ on second-vector energy therefore give
degree $\le D_0$.  The same holds for every $f_j$: Witt addition in
slot $i$ is raw homogeneous of weight $p^i$ and uses only slots
$j\le i$, where $w_j\le w_i$.  Consequently translation cannot raise
the $b$-degree, even before extracting the increment coefficients.
For the same reason the polynomial coordinates
$\xi_Q=v\ominus Q$, with inverse $v=Q\oplus\xi_Q$, have
$\deg_b\xi_{Q,i}\le b_i$.

It remains to check the local order of each $f_j$.  Charge is three
times raw weight on $T$ and on $S_0$, and raw weight on the positive
$S$ slots.  Extracting $f_j$ costs at most $3\cdot42\Delta_0 P$ in
charge.  A further monomial of $c$-weight $<sP$ in the local coordinates
would have combined charge $<a_1P$.  By associativity the two
translations are a single translation at the lift with the increments
added in the Witt group.  In this addition each monomial in a slot has
charge at least that of the slot: raw weight is preserved, and on the
second vector the base slot has the higher charge per unit of raw weight.
Hence only original coefficients of charge $<a_1P$ can contribute to the
specified monomial.  They all vanish, proving $f_j\in J_Q(1)$.

Substitution of $a=\lfloor 5\cdot1880 A/(6\cdot10^6)\rfloor-100$,
$a_1=3(a-A/2^{32}-100)$, $\Delta_0=A/2^{40}$ and $A=2^{200}$
gives $s>0$ and $631s\le d_0$.  Thus $s_0 b_i\le D_0 c_i$ for all $i$.
The factors $P$ and the powers $p^i$ cancel in \eqref{eq:weighted-jets},
giving by integer division
\[
 \sum_C\deg_Y C\le
 D=\left\lfloor\frac{3d_0^{22}}{s^{22}\prod_{i=1}^{21}(1+30i)}
       \right\rfloor
 =3002700430423764826139892154305384059 .
\]
This is a bound in the $Y$-coordinate alone.  It gives the individual
degree bound needed below, also for factors independent of $Y$, but
does not replace the ambient total-degree bound $R$.

%% file: s11.tex
\section{The second and third null spaces}\label{last}
\subsection{Localization and the moment test}
We now use the data of Section~\ref{prime}. Write $X,Y$ for the
powered base slots of $T,S$, respectively, and denote the evaluation
by $\epsilon$. Both $\cA$ and $N_2$ vanish there, the former by
the equations and the latter because $N_2\subseteq N_3$. Hence so does
every polynomial in $(N_2+\cA)\cD_d$, for any $d$.

Let $\mathcal Q$ consist of the nonzero ordinary polynomials
$Q(X,Y)$ of total degree at most $R^{28}$ for which some
$U_Q\in\cD_{N_0}$ satisfies
\[
  \epsilon(U_Q)\ne0,\qquad U_QQ\in(N_2+\cA)\cD_{k/2}.
\]
A witness $U_Q$ may use all slots. Recall the initial relation from
Section~\ref{slotelim}:
\[
 0\ne B_0(X,Y)=\mathcal U_0 B_{\rm old}\in (N_1+\cA)\cD_R,
 \qquad \deg B_0<R .
\]
Thus $B_0\in\mathcal Q$ with
witness $1$. More generally this witness works for the ordinary
relations tested in Section~\ref{sec:component-lift} since
$R^{27}+2^{50}A<k/2$.

Suppose that an irreducible $C$ through the evaluation point divides
every member of $\mathcal Q$. It is then a surviving component, so
Section~\ref{nef} gives $\deg_Y C\le D$. Write $B_0=C^m B'$ with
$m\ge1$ maximal. We have $m<R$ and $\deg C<R$.
For the shift $i$ of Section~\ref{prime}, $C(i,Y)$ cannot vanish
identically: otherwise $C$ is associated to $X-i$, whereas
$\epsilon(X-i)\ne0$ since $p\nmid t_0$. Write
\[
 C(X,Y)=\sum_{j=0}^D\lambda_jY^j+(X-i)A_C(X,Y),\qquad \deg A_C<R .
\]
Use $\mathsf U,\mathsf T_0,\mathsf V_j,\mathsf W_j$ for the powered
base slots belonging to $u,t_0,v_j,w_j$. Since $p\nmid\Delta$ and
$\lambda\ne0$, some $0\le r'\le D$ gives
$L=\sum_{j=0}^D\lambda_j\mathsf V_{r'+j}$ with $\epsilon(L)\ne0$.
The moment and shift equations give
\[
 L=\mathsf UY^{r'} C+
 \mathsf T_0\left(\sum_{j=0}^D\lambda_j\mathsf W_{r'+j}
                       -\mathsf UY^{r'}A_C\right)+E .
\]
Here $E$ is a linear combination of the powered base discrepancies
of the moment equations and the shift equation: the latter, with sign
chosen as $X-i-\mathsf T_0$, has multiplier
$-\mathsf UY^{r'}A_C$. This is an identity of polynomials, not
merely an equality of values.

We claim $B'L^{N_0}\in N_2$. For the membership test expand the
displayed identity to the power $N_0$.
A term containing a discrepancy can reserve one such factor for
$\cA$. Otherwise, $m$ or more copies of $C$ restore $B_0$ with its
first-step representation; fewer than $m$ leave at least
$N_0-m+1\ge g_0$ copies of $\mathsf T_0$.
In normalized degrees each expanded copy costs at most $2R+1$:
$r'+D\le 2D<R$, $\deg C,\deg A_C<R$, and the shift discrepancy
has degree one. The cofactor and the representation of $B_0$ cost
at most $R$ each. Thus all remaining multipliers fit
\[
 5R^2+(2R+1)N_0<k/2 .
\]
For the degree and cost tests use the \emph{unexpanded} product:
its degree is at most $R+N_0<k/2$, and its cost is at most
\[
 2R+N_0(w-2c)\le N_0(w-c)+4R^2 .
\]
This also takes care of the unit positions. Consequently $B'$ belongs
to $\mathcal Q$ with witness $L^{N_0}$. But $C\nmid B'$, a
contradiction. No irreducible through the point divides the whole family.

\subsection{Projection with multiplicities}
Interchange the names $X,Y$ if necessary, putting the heavier coordinate
first. Its weight $w_X$ is at least one, since
$H^2=T+4S+16$ implies $\max(T,|S|)\ge H^2/6$. All relations in the
family are simply rewritten in the chosen order. Factor
\[
 B_0=G\prod_{i=1}^r C_i,\qquad \epsilon(G)\ne0 ,
\]
listing each irreducible through the point with its full multiplicity;
$r<R$. For each occurrence choose $Q_i\in\mathcal Q$ not divisible by
$C_i$ and let $U_i$ be its witness. We do not divide a relation in a
null space by any of its factors.

Put $d=R^{29}$ and $d'=4d^2$. For each $i$ there is an identity
\[
 0\ne A_i(X)=a_i(X,Y)C_i+b_i(X,Y)Q_i
\]
with all three degrees $\deg A_i,\deg a_i,\deg b_i$ at most $d'$.
Indeed put $m=\deg_Y C_i$ and $n'=\deg_Y Q_i$. Form the square matrix
over $\overline{\F}_p[X]$ with columns the coefficients in $Y$ of
$Y^j C_i$ for $0\le j\le n'$ and of $Y^j Q_i$ for $0\le j<m$,
in rows $0,\ldots,m+n'$. A kernel relation $aC_i+bQ_i=0$ forces
$C_i\mid b$, hence $b=0$ by the degree restriction, and then $a=0$.
Clearing denominators gives the same conclusion over the fraction
field. This argument also covers $m=0$ (no second block).
Multiplying the constant target vector by the adjugate now gives
the identity with $A_i$ the determinant. Each entry has degree at
most $d$ in $X$, so even after restoring the powers of $Y$ the
bound is $(2d+1)d+d\le d'$.

Let $A_1^*=\prod_i A_i$ and $L_0=G\prod_i U_i$. Then
\[
 \epsilon(L_0)\ne0,\qquad L_0 A_1^*\in(N_2+\cA)\cD_{d_0},\qquad
 d_0=k/2+(R+1)N_0+2R^{64}.
\]
In fact expand $G\prod_i (U_i a_i C_i+U_i b_i Q_i)$.
The all-first term contains $B_0$; every other term contains some
$U_iQ_i$. The multiplier bound is therefore at most
$k/2+r(N_0+d'+R)+R\le d_0$. Moreover $A_1^*\ne0$ has degree
$\le rd'\le R^{64}$, while $L_0$ has degree $\le RN_0+R<K$ and
cost $\le4M_1(RN_0+R)<R^9/c$.

\subsection{The last sign}
Normalize $A_1^*$ to be monic and call the result $B_1=X^e+Z(X)$.
Since $\epsilon(L_0B_1)=0$ and $\epsilon(L_0)\ne0$, we have $e>0$.
Every term of $Z$ has cost at most $e w_X-1$. Put $j_*=R^{14}/c$;
then $j_*>R^9/c+1$ and $j_*e\le j_*R^{64}<K$. The polynomial
\[
 Q=X^{K-ej_*}Y^K\sum_{i=0}^{j_*-1}X^{e(j_*-1-i)}(-Z)^i
\]
has degree at most $3K$ and yields the two representations
\[
 L_0(XY)^K-Q(L_0B_1)
    =L_0 X^{K-ej_*}Y^K(-Z)^{j_*}.
\]
On the left, the first term uses the signed divisor power up to a
unit, and the second uses the representation just proved, with
$d_0+4K<k$. The right side has degree at most $\deg L_0+2K<k$
and cost at most
\[
 R^9/c+K(w_T+w_S)-j_*\le K(w_T+w_S)-1 .
\]
Hence the polynomial belongs to $N_3$, including the unit tests.
But its evaluation is $\epsilon(L_0(XY)^K)\ne0$ since $p\nmid TS$,
contradicting the prime criterion.

\subsection{Closing the numerical bound}
The following rounding details complete Theorem~\ref{thm}. With $s=3$, $n=22$, $a'=71+4D$ and $z=\log_2 k=426000255484$, use the formula of Section~\ref{prime} with $a=a'$. Write $\ell(t)=1+\lfloor\log_2 t\rfloor$ for positive integers. Successive upper bounds for binary logarithms are
\[
\begin{aligned}
 z_0&=12+8z,\quad u=(26d+50)z_0,\quad e=24z_0,\\
 w&=2+c'(\ell(n)+1)n^2v^2+d(\ell(128n^3v^2d^4)+4e),\\
 m_0&=u+1+2w,\\
 l_0&=(200(7+3m_0)+200n^2)\,530(84n+94+2000).
\end{aligned}
\]
Thus $\log_2 F_{\rm AAC}+2\le 2(14+8z+l_0+2+u)+2$, whose right side equals
\[
62014793139954824403370953521489442054759807969763547248536452050.
\]
This lies strictly between $2^{215}$ and $2^{216}$. Thus $\log_2 h>2^{216}-1$ supplies the requisite strict inequality. All uses of the prime criterion were consequently valid. \hfill$\square$

%% file: xiao.tex
\clearpage
\appendix
\section[Gaps in the Proof of B\"uchi's Problem in Xiao's Preprint (v3)]{Gaps in the Proof of B\"uchi's Problem\\in Xiao's Preprint (v3)}\label{xia}
Ryan \cite[p.~11, Remark]{ryan} already identified the sign discrepancy in row eight of (7.6), the interchange of $\beta_1$ and $\beta_3$ between (6.41) and (7.1), and the possible drop in rank from five to four in the argument for Proposition~7.4. Xiao \cite{xiaomo} reports that a submitted revision includes an alternative proof of that proposition by Adam Logan. We have not examined that proof.

We restrict attention to the displayed equations in \cite{xiao}, version~3, whose numbering we use below. We first examine the earlier cofactor argument for Proposition~7.2, before any assumption that $\beta_1=\beta_3$. We then grant that equality and examine the distinct argument for Proposition~7.4, including the two minors leading to (8.2). We claim no priority for these observations. The calculations concern the proofs, not the truth of either proposition.

\subsection{Reconstruction of the bilinear relations}
Index the five marks by $0,\ldots,4$. On the ordered positive branch write
$x_i+y_i=m+i$, $x_iy_i=N>0$, $x_0<\cdots<x_4$.
For $i<j$ let $q_{ij}=U_{ji}-U_{ij}$. The adjacent values are one and
\[
(q_{02},q_{13},q_{24},q_{03},q_{14},q_{04})
=(\beta_1,\beta_2,\beta_3,3/\delta_1,3/\delta_2,4/\gamma).
\]
The four products for the two bits are
\[
 V_{ij}=(x_j-x_i)/q_{ij},\quad W_{ij}=NV_{ij}/(x_ix_j),
 \quad U_{ij}=x_i/V_{ij},\quad U_{ji}=x_j/V_{ij}.
\]
Indeed $V_{ij}-W_{ij}=(j-i)/q_{ij}$. Extend $q,V,W$ symmetrically.
Write $s[E]$ for the atom with zero set $E$; the products over $E\supseteq A$ are $N,x_i,V_{ij}$ for $A=\varnothing,\{i\},\{i,j\}$ respectively. Over positive rationals, choose the sixteen atoms with $|E|\ge3$ freely and recover the rest by dividing each specified product by the atoms on strict supersets in descending order. The other cells follow by division. Thus these product equations alone impose no integer gcd conditions.

Put $t_A=s[A]s[A^c]$, so the choice of zero or one sets is immaterial. For a quartet $I$ omitting $o$, put $P_i=t_{\{i\}}t_{\{i,o\}}$ for $i\in I$.
For $i\in I$ the expression
\[
 \frac{P_i}{x_i}\prod_{k\in I\setminus\{i\}} V_{ik}
\]
is independent of $i$. Indeed put $r=|E\cap I|$. For $i\in E$ the
exponent of $s[E]$ is $r-2+\mathbf 1_{r=1}$, and for $i\notin E$ it
is $\mathbf 1_{r=3}$. In either case the exponent is $\max(0,r-2)$.
This proves the proportionality without extracting roots.
Put $Q_i=\prod_{k\in I\setminus\{i\}}q_{ik}$ and
$\Delta_i=\prod_{k\in I\setminus\{i\}}(x_i-x_k)$. Then $(-1)^{\mathrm{pos}(i,I)}P_i/Q_i$ is proportional to $x_i/\Delta_i$. Comparing cubic coefficients in Lagrange interpolation for $X$ and $X^2-mX+N$ gives
\[
 \sum_{i\in I}(-1)^{\mathrm{pos}(i,I)}i^d P_i/Q_i=0
 \qquad(d=0,1),
\]
since $ix_i=x_i^2-mx_i+N$. Here the weight for $d=0$ is one.
A row with coefficients $c_i$ belongs to this span precisely when
$(-1)^{\mathrm{pos}(i,I)}Q_i c_i$ is affine in $i$.
Applying this test to (7.1) gives a mismatch in rows seven and eight when $\beta_1\ne\beta_3$. For $o=1$ the corrected rows are
\[
 \gamma P_0=-\beta_1P_3+\frac{6}{\delta_1\beta_3}P_2,\qquad
 \gamma P_4=\beta_3\delta_1P_3-\frac{2}{\beta_1}P_2.
\]
These exchange $\beta_1,\beta_3$ in those rows.

\subsection{Failure of the cofactor argument in Proposition 7.2}
Fix the five singleton variables. Let $M$ denote the $10\times10$ coefficient matrix of (7.1) in the ten pair variables, with rows seven and eight as derived above, not the matrix as printed. Retain the row order of (7.1) and the column order
\[
 t_3,t_5,t_6,t_7,t_9,t_{10},t_{11},t_{12},t_{13},t_{14}
\]
in numerical word labels. Write $M_{ij}$ for the submatrix obtained by deleting row $i$ and column $j$, numbered from one.

\begin{proposition}[Constant rank and vanishing cofactors]\label{prop:xiao-rank}
For every choice of positive singleton variables and positive parameters
$\beta_1,\beta_2,\beta_3,\delta_1,\delta_2,\gamma$, including $\beta_1\ne\beta_3$,
\[
 \operatorname{rank}M=7,\qquad
 \det M_{11}\equiv\det M_{12}\equiv0.
\]
In fact every minor of order greater than seven vanishes identically.
\end{proposition}
\begin{proof}
Set $h_i=t_{\{i\}}/\prod_{k\ne i}q_{ik}$, $\widehat h_i=(-1)^ih_i$,
$J=\diag(0,1,2,3,4)$ and let $K$ be skew with $K_{ij}=q_{ij}t_{\{i,j\}}$ for $i<j$.
This is an invertible linear change of the ten unknowns; the pair variables may now have either sign.

The successive row pairs omit $o=4,0,3,1,2$, respectively. For each quartet the two rows span the two interpolation relations above: their rescaled coefficients are affine in $i$, and they are independent since the omitted terms within the quartet differ. Number positions from zero. Then
$\mathrm{pos}(i,I)=i-\mathbf{1}_{i>o}$ and $P_i/Q_i=h_iq_{io}t_{\{i,o\}}$. Thus for $d=0,1$ the corresponding relation is
\[
 \sum_{i\ne o}(-1)^{\mathrm{pos}(i,I)} i^d P_i/Q_i
 =\sum_{i\ne o}i^d\widehat h_i K_{io}
 =-(KJ^d\widehat h)_o=0 .
\]
In particular these equations describe the whole kernel, not just the vectors arising from positive factor data.

Let $V=\mathbb R^5$ and $U=\operatorname{span}\{\widehat h,J\widehat h\}$. The coordinates at marks zero and one show that $\dim U=2$. The equations say precisely that the alternating form represented by $K$ vanishes whenever one argument belongs to $U$. It therefore descends uniquely to $V/U$, and conversely every alternating form on $V/U$ pulls back to a solution. Hence
\[
 \dim\ker M=\binom{5-2}{2}=3,\qquad \operatorname{rank}M=10-3=7.
\]
All $9\times9$ determinants, in particular $\det M_{12}$, vanish. Clearing the nonzero denominators gives polynomials vanishing on the entire positive orthant, hence polynomial identities.
\end{proof}

The cofactor comparison in Xiao's Proposition~7.2 needs $\det M_{11}=0$ but $\det M_{12}\ne0$ when $\beta_1\ne\beta_3$. Proposition~\ref{prop:xiao-rank} shows why that comparison cannot force equality. It does not rule out an arithmetic argument using additional constraints.

\paragraph{A strictly positive integral kernel vector.}
Suppose all six parameters and the five singleton variables are positive
rationals. In the notation of Proposition~\ref{prop:xiao-rank}, put
\[
 p_i=\frac{\binom4i}{h_i},\qquad K_{ij}=p_i p_j(j-i),\qquad
 t_{\{i,j\}}=\frac{K_{ij}}{q_{ij}}\quad(i<j).
\]
All ten pair coordinates are strictly positive. For $d=0,1$ we have
\[
 (KJ^d\widehat h)_i
 =p_i\sum_{j=0}^4(-1)^j\binom4j (j-i)j^d=0,
\]
since the sum is the fourth forward difference at zero of a polynomial
of degree at most two (with $j^0=1$). Multiplying the ten pair
coordinates by their common denominator gives a strictly positive
integer vector in $\ker M$, leaving the singleton variables fixed.
Thus even this integrality and positivity requirement does not force
$\beta_1=\beta_3$. We have not imposed the original factorization
and coprimality constraints, so this construction is not a
counterexample to the five-squares conjecture.

\subsection{Failure of the determinant argument in Proposition 7.4}
We now fix the pair variables instead. This is the five-column problem discussed by Ryan \cite[p.~11]{ryan}, not the ten-column problem of Proposition~\ref{prop:xiao-rank}. In the equal-parameter specialization the last entry of row eight of (7.6) must be $+\gamma t_{13}$ in the printed row convention.

On actual positive factor data the proportionality above gives
$|K_{io}|=c_o p_i|x_i-x_o|$, with
$p_i=x_i/(h_i\prod_{k\ne i}|x_i-x_k|)$. Symmetry gives $c_o=c p_o$ for a common $c>0$. Thus
$K_{ij}=c p_i p_j(x_j-x_i)$.
The stacked rows of $K,KJ$, after column scaling, span the evaluations of $1,x,1/x,x^2$ since $i=x_i+N/x_i-m$. Multiplication by $x$ and Vandermonde give rank four.

Even granting $\beta_1=\beta_3=\beta$, write in the numerical word labels of \cite{xiao}
\[
 A_\pm=\beta\beta_2t_{10}t_{11}-t_6t_7\pm(3/\delta_2)t_{12}t_{13}.
\]
For clarity, the following is the corrected coefficient matrix in singleton variables $t_1,t_2,t_4,t_8,t_{15}$, with $b=\beta$, $d=\beta_2$, $e=\delta_1$, $f=\delta_2$, $g=\gamma$.
\[
\begin{pmatrix}
-e t_{14}&2b t_{13}/d&-t_{11}&0&0\\
0&t_{13}&-2d t_{11}/b&e t_7&0\\
0&-f t_3&2d t_5/b&-t_9&0\\
0&0&t_5&-2b t_9/d&f t_{14}\\
g t_9&-bf t_{10}&2t_{12}/b&0&0\\
0&b t_{10}&-6t_{12}/(fb)&0&g t_7\\
g t_3&0&-6t_6/(eb)&b t_{10}&0\\
0&0&2t_6/b&-be t_{10}&g t_{13}\\
-dg t_5&3f t_6/e&0&-t_{12}&0\\
0&t_6&0&-3e t_{12}/f&dg t_{11}
\end{pmatrix}.
\]
With zero-based row sets and $\doteq$ denoting equality up to a nonzero monomial factor, expansion gives
\[
\begin{aligned}
D_{01579}&\doteq A_-^2,\\
D_{45679}&\doteq(\delta_1t_3t_{12}-t_6t_9)A_-,\\
D_{03579}&\doteq(\beta\beta_2\delta_1t_5t_{10}-4t_6t_9)A_-.
\end{aligned}
\]
The first forces $A_-=0$ (Type I). Both remaining minors then vanish automatically. One cannot cancel $A_-$ to deduce (8.2).

\subsection{The missing positive terms in equation (8.2)}
For $I=\{i<j<k<l\}$ omitting $o$, set $Q_I=\prod_{a<b\in I}q_{ab}$. In set notation, the correct identity is
\[
 E_I:=(k-j)(l-i)K_{ij}K_{kl}-(j-i)(l-k)K_{il}K_{jk}
 = Q_I t_{\varnothing} t_{\{o\}}>0.
\]
Indeed substitute the formula for $K$ and $b-a=(x_b-x_a)(1-N/(x_ax_b))$. Dividing by $K_{ik}K_{jl}$ and expanding yields
\[
 \frac{E_I}{K_{ik}K_{jl}}=
 \frac{N(x_j-x_i)(x_k-x_j)(x_l-x_k)(x_l-x_i)}{x_ix_jx_kx_l}.
\]
Replace each difference by $q_{ab}V_{ab}$. For a word whose zero set on $I$ is $Z$, its exponent in $N\prod_{\rm cycle}V_{ab}/\prod_{a\in I}x_a$ is one plus the number of cycle edges contained in $Z$ minus $|Z|$. This is $1$ for empty and full sets, $-1$ for the two opposite pairs and zero otherwise. Including the two choices for the omitted bit gives
$t_{\varnothing}t_{\{o\}}/(t_{\{i,k\}}t_{\{j,l\}})$, as required.

For $0123$, returning to numerical labels and using
$K_{02}K_{13}=K_{01}K_{23}+K_{03}K_{12}$ gives
\[
 \delta_1t_3t_{12}-t_6t_9=\beta_1\beta_2t_0t_{15},\qquad
 \delta_1t_5t_{10}-\frac4{\beta_1\beta_2}t_6t_9=t_0t_{15}.
\]
Here $t_0=s_0s_{31}$ is absent from the fifteen columns of (7.3). The later coprimality argument starts after (8.2); the calculation above concerns the algebraic implication used to reach it, not the possibility of a different arithmetic proof.

%% file: verification.tex
\clearpage
\section*{Formal verification and reproducibility}\label{repro}
\addcontentsline{toc}{section}{Formal verification and reproducibility}
\paragraph{What was checked.}
In the companion Lean source, \texttt{project11/Project11Audit.lean}
spells out the signed statement using $z:\operatorname{Fin}(5)\to\Z$,
three equations, and the negation of a single existential translation.
The conclusion is the strict triple-exponential bound on each absolute
value. The other two statements identify a finite set by a biconditional
and give the sufficient length $2T_3(216)+1$. The following are the
matching names in the namespaces \texttt{Buchi} and \texttt{Buchi.Audit}.
\begin{center}
\begin{tabular}{@{}lll@{}}\toprule
Statement & Linked proof & Expanded statement\\\midrule
Theorem~\ref{thm} & \texttt{integer\_height} & \texttt{signed\_height}\\
Finite search & \texttt{effective\_finiteness} & \texttt{finite\_exceptions}\\
Sufficient length & \texttt{effective\_length} & \texttt{length\_bound}\\\bottomrule
\end{tabular}
\end{center}
The linked proof in \texttt{Project11Buchi.lean} applies
\texttt{BuchiReduction} using \texttt{Project11Prime} and
\texttt{Project11Linked}. The proof does not enumerate the finite set.
The sharpness argument using \eqref{hensley} and the separate polynomial
result (Theorem~\ref{thm:poly}) are proved on paper and are not targets
of this audit. Appendix~\ref{xia} has its own
algebraic checks in \texttt{s12/XiaoCheck.lean}; these do not certify
the interpretation of any unpublished revision.

In \texttt{s10/FixedSelectors.lean}, powers of Lagrange polynomials
provide the uniform degree bound needed for \eqref{eq:weighted-jets}.
The sharper bound $H_0=(d-1)t$ for $N\ge2$ in
Theorem~\ref{thm:weighted-jets} is proved on paper only.

\paragraph{How to reproduce the build.}
The \href{https://github.com/Zhaorui-Wu/buchi-five-squares/tree/58fff7483d929c93237007d250a62405af099713/lean}{Lean sources},
\href{https://github.com/Zhaorui-Wu/buchi-five-squares/blob/58fff7483d929c93237007d250a62405af099713/lean/REPRODUCE.md}{build instructions}
and \href{https://github.com/Zhaorui-Wu/buchi-five-squares/blob/58fff7483d929c93237007d250a62405af099713/verification/lean-4.35.0.txt}{clean build and axiom audit}
are available in the GitHub repository
\href{https://github.com/Zhaorui-Wu/buchi-five-squares/tree/58fff7483d929c93237007d250a62405af099713}{\texttt{Zhaorui-Wu/buchi-five-squares}}
at revision \texttt{58fff74}.
On Linux, use Lean 4.35.0 and the Project~11 sources in
Section~\ref{inputs}. Prepare the following
\href{https://github.com/leanprover-community/mathlib4/tree/56a005855ea17e0b0958f73ec801ae140b0a1679}{Mathlib revision}:
\begin{center}\small\texttt{56a005855ea17e0b0958f73ec801ae140b0a1679}.\end{center}
From the Lean source directory, run the following command with absolute paths:
\begin{quote}\small
\verb|bash verify.sh /path/to/mathlib4 /path/to/project11/src 2|
\end{quote}
The script applies eight compatibility patches to a copy of the
upstream source. The clean build used prepared Mathlib objects,
rebuilt the required 2,698 upstream modules and checked the local
proofs and final imports. All 27 axiom queries (six above and 21
for Appendix~\ref{xia}) reported only \texttt{propext},
\texttt{Classical.choice} and \texttt{Quot.sound}.
This was a Lean build and axiom audit, not a replay by an independent
kernel. It checks the formal statements, not every line of the exposition.

\section*{Contribution statement}
\ai